\documentclass{article}
\usepackage{graphicx}
\usepackage{float}
\usepackage{bm}
\usepackage{amsthm}
\usepackage{amsmath}
\usepackage{amssymb}
\usepackage{mathrsfs}
\usepackage{bbm}
\usepackage[all]{xy}
\usepackage{tikz-cd}
\usetikzlibrary{decorations.pathreplacing} 
\usepackage{stmaryrd}
\usepackage{enumitem}
\usepackage{hyperref}

\title{Planar Delannoy Categories}
\author{Thibault Décoppet and Noah Snyder}
\date{December 2026}

\tikzstyle{densely dotted}=[dash pattern=on \pgflinewidth off .5pt]
\tikzset{anchorbase/.style={baseline={([yshift=-0.5ex]current bounding box.center)}},
tinynodes/.style={font=\tiny, text height=0.25ex, text depth=0.05ex},
smallnodes/.style={font=\scriptsize, text height=0.75ex, text depth=0.15ex},
crossline/.style={preaction={draw=white,line width=5.0pt,-},preaction={draw=black,line width=0.9pt,-}},
usual/.style={line width=1.0,color=black},
}

\newcommand{\Int}[2]{
\node[circle, inner sep=0pt, fill=white!100, minimum size=0.17cm] at (#1,#2) {};
\draw[usual] (#1,#2)node{} circle [radius = 0.2cm];
}

\newcommand{\smallInt}[2]{
\node[circle, inner sep=0pt, fill=white!100, minimum size=0.12cm] at (#1,#2) {};
\draw[usual] (#1,#2)node{} circle [radius = 0.12cm];
}

\theoremstyle{definition}
\newtheorem{Definition}{Definition}[section]

\theoremstyle{plain}
\newtheorem{Theorem}[Definition]{Theorem}

\newcounter{mainthm}

\newtheorem{maintheorem}[mainthm]{Theorem}

\theoremstyle{plain}
\newtheorem{Proposition}[Definition]{Proposition}

\theoremstyle{plain}
\newtheorem{Lemma}[Definition]{Lemma}

\theoremstyle{plain}
\newtheorem{Corollary}[Definition]{Corollary}

\theoremstyle{plain}

\theoremstyle{plain}

\theoremstyle{plain}
\newtheorem{Question}[Definition]{Question}

\theoremstyle{plain}

\theoremstyle{definition}
\newtheorem{Construction}[Definition]{Construction}

\theoremstyle{definition}
\newtheorem{Example}[Definition]{Example}

\theoremstyle{definition}
\newtheorem{Notation}[Definition]{Notation}

\theoremstyle{remark}
\newtheorem{Remark}[Definition]{Remark}

\newcommand{\Perm}{\underline{\mathrm{Perm}}}
\newcommand{\Rep}{\underline{\mathrm{Rep}}}

\newcommand{\kar}{\mathrm{kar}}

\begin{document}

\maketitle

\begin{abstract}
We introduce four novel \emph{non-symmetric} monoidal categories which are `non-commutative' or `planar' analogs of the four Delannoy categories defined by Harman--Snowden. Our construction is motivated by the relationship between the `quantum' automorphism group $S_n^+$ and the ordinary group $S_n$. Specifically, we introduce non-commutative analogues of Coulembier--Harman--Snowden's Delannic algebras, show that they also come in exactly four types, and define the four planar Delannoy categories by a universal property parallel to the universal property for the (symmetric) Delannoy categories. We also give a characterization analogous to Kriz's universal property for the first Delannoy category.

We then show that our categories are non-trivial (and indeed have $\mathrm{Hom}$-space dimensions indexed by OEIS A064062) by exhibiting faithful monoidal functors to the symmetric Delannoy categories. In terms of Khovanov--Snyder's diagrammatic description of the first Delannoy category, the image of this functor consists of the planar diagrams. Finally, we show that the \emph{fourth} planar Delannoy category has a number of interesting (non-faithful) fiber functors to the category of vector spaces, but the others do not. 

\end{abstract}

\section*{Introduction}
Harman and Snowden have introduced a new class of symmetric rigid monoidal categories built from an oligomorphic group equipped with a measure satisfying certain conditions \cite{HS:oligomorphic}.
Taking as input the infinite symmetric group with a suitable measure, their construction recovers the interpolation categories of the symmetric group $\Rep(S_t)$ considered by Deligne \cite{Del:St}.
There are however many other examples.
Most relevant to our discussion is the oligomorphic group $H$ of orientation preserving homeomorphisms of the real line $\mathbb{R}$, which admits exactly four measures $\mu_i$, $i\in\{1,2,3,4\}$.
Associated to the group $H$ and the measure $\mu_i$, there is a symmetric rigid monoidal category $\Perm(H,\mu_i)$, dubbed the $i$-th \emph{Delannoy category}.
The first Delannoy category has many remarkable properties \cite{HSS:Delannoy}.
For instance, it is semisimple in all characteristics.
Moreover, its simple objects are in bijective correspondence with words in the alphabet $\{\circ,\bullet\}$, and their fusion rules are described by an explicit combinatorial formula. Additionally, a universal property for the first Delannoy category was obtained in \cite{Kriz:quantum}, see also \cite{KS:diagram}.

Recently, there has also been significant interest in studying all four Delannoy categories and the relations between one another.
For instance, Coulembier, Harman, and Snowden obtained universal properties for the Delannoy categories \cite{CHS:universal}.
Their approach is different from that of \cite{Kriz:quantum} and is based on the notion of a (commutative) \emph{Delannic algebra}, which are, roughly speaking, étale algebras equipped with an ordered structure and satisfying a uniformity constraint.
In particular, Delannic algebras come in exactly four types, corresponding to the four Delannoy categories.
One notable application of their universal property is that the second Delannoy category does not admit a so-called abelian envelope \cite{CHS:universal}.
In other words, there is no universal way of embedding $\Perm(H,\mu_2)$ into an abelian symmetric tensor category.
Nevertheless, the second Delannoy category was used in \cite{CS:second} to construct a new abelian symmetric tensor category.
Along with the first Delannoy category, these are the two local abelian envelopes of $\Perm(H,\mu_2)$.

Our main objects of study will be non-commutative generalizations of the Delannic algebras of \cite{CHS:universal} and the associated diagrammatics.
We find it illuminating to recall the closely related, but much simpler case, of special Frobenius algebras considered, e.g., in \cite{FM}. 
Consider the symmetric monoidal category $\Perm(S_t)$ generated by a special commutative Frobenius algebra of dimension $t\in\mathbb{C}$.
The Karoubian envelope of the diagrammatically defined $\Perm(S_t)$ is nothing but Deligne's interpolation category $\Rep(S_t)$.\footnote{Here we are using Deligne's notation $\Rep(S_t)$, see \cite{Del:St}, which agrees with Harman--Snowden's notation $\Rep(S_\infty, \mu_t)$ only when $t\not\in\mathbb{N}_{\geq 0}$.}
One can also consider the monoidal category $\Perm^{\Pi}(S_t)$ generated by a (non-commutative) special Frobenius algebra of dimension $t\in\mathbb{C}$.
We say that $\Perm^{\Pi}(S_t)$ is a \emph{planar subcategory} of $\Perm(S_t)$ because it is, loosely speaking, obtained from $\Perm(S_t)$ by ``omitting the symmetric braiding''.
By construction, there is a canonical monoidal functor $\Perm^{\Pi}(S_t)\rightarrow\Perm(S_t)$, which can be shown to be faithful.
The Karoubian envelope of $\Perm^{\Pi}(S_t)$ turns out to be the even part of the Temperley-Lieb category at parameter $q\in\mathbb{C}^{\times}$ such that $(q+q^{-1})^2=t$.
In conclusion, the canonical monoidal functor $\Rep^{\Pi}(S_t)\rightarrow\Rep(S_t)$ exhibits the even part of the Temperley-Lieb category at parameter $q$ as a planar subcategory of $\Rep(S_t)$. 

In the special case when $t=n$ is a positive integer, the discussion of the previous paragraph unfolded previously in the compact quantum group literature.
Namely, the compact quantum group $S_n^+$ was introduced in \cite{Wang}.
Its tensor category of representations $\Rep(S_n^+)$ is a (non-full) tensor subcategory of the interpolation category $\Rep(S_t)$ with $t=n$.
While the structure of $\Rep(S_t)$ is governed by the combinatorics of partitions, that of $\Rep(S_n^+)$ is controlled by non-crossing, or planar, partitions \cite{Banica}, see also \cite{BS}.
This is the origin of the term ``planar subcategory''.

\subsection*{Results}

For simplicity, we will for the moment work over an arbitrary field $\mathbbm{k}$. We point out that, whenever possible, we shall work over an integral domain in our subsequent discussion.

Our starting point is the notion of an ordered Frobenius algebra in a $\mathbbm{k}$-linear monoidal category $\mathcal{C}$.
Roughly speaking, an \emph{ordered Frobenius algebra} in $\mathcal{C}$, is a special\footnote{By special, we mean that $m\circ \Delta = \mathrm{id}_A$.} Frobenius algebra $A$ equipped together with two endomorphisms
$$\varphi_+:A\rightarrow A\quad\mathrm{and}\quad\varphi_-:A\rightarrow A$$
satisfying various axioms inspired by the theory of total orders.
In particular, in a symmetric tensor category, commutative ordered Frobenius algebras are exactly the ordered étale algebras of \cite{CHS:universal}.

We note however that the definition of ordered étale algebras given in \cite{CHS:universal} involves the symmetric structure in several axioms, and not merely in the commutativity of the algebra.
Thus our definition of ordered algebra is not simply obtained by removing commutativity from their definition, but requires replacing several of their axioms with equivalent versions that do not make use of the symmetric structure.
This presents a serious obstacle to defining a planar analog of an arbitrary Harman--Snowden category via Coulembier--Harman--Snowden-style universal properties.

A \emph{non-commutative Delannic algebra} $D$ in $\mathcal{C}$ is an ordered Frobenius algebra such that there exist scalars $\gamma_{\pm}(D)\in\mathbbm{k}$ satisfying
$$\varepsilon\circ \varphi_{\pm} = \gamma_{\pm}(D)\cdot\varepsilon :D\rightarrow\mathbbm{1}\,,$$
where $\varepsilon$ is the counit of $D$.
We prove that non-commutative Delannic algebras come in exactly four types, whose corresponding scalars are laid out in Table \ref{tab:Delannic}.
This generalizes a result of \cite{CHS:universal} in the commutative case.
Motivated by their discussion of commutative Delannic algebras, we also study two operations on non-commutative Delannic algebras.
Given two non-commutative Delannic algebras $D$ and $E$, their sum $D\oplus E$ is an ordered Frobenius algebra, which is Delannic if the types of $D$ and $E$ are suitably compatible.
Furthermore, under the additional assumption that $\mathcal{C}$ is braided, the monoidal product $D\otimes E$ is automatically a non-commutative Delannic algebra.

Commutative Delannic algebras were introduced in \cite{CHS:universal} so as to give universal properties for the four symmetric Delannoy categories. Another universal property for the first Delannoy category had previously been obtained in \cite[Theorem 4.9]{Kriz:quantum}.
We shall also consider the following non-commutative variant of that notion.
More precisely, a \emph{non-commutative Kriz algebra of type $1$} in $\mathcal{C}$ is a special Frobenius algebra $A$ of dimension $-1\in\mathbbm{k}$ equipped with a splitting
$$A = A_-\oplus\mathbbm{1}\oplus A_+\,,$$
and satisfying various conditions:
Firstly, the subobjects $A_-$ and $A_+$ both have dimension $-1$ and are swapped under the self-duality of $A$ arising from its Frobenius structure.
Secondly, the subobject $A_-\oplus\mathbbm{1}$, respectively $\mathbbm{1}\oplus A_+$, is a subalgebra of $A$ with ideal $A_-$, respectively $A_+$.
Thirdly, the lollipop axiom holds (see Equation \eqref{eq:Krizlollipop} below).
More generally, in Definition \ref{def:Krizalgbera} below, we introduce the concept of a non-commutative Kriz algebra of type $i\in\{1,2,3,4\}$.
We go on to compare the notion of a Kriz algebra with that of a Delannic algebra.

\begin{maintheorem}
Every non-commutative Delannic algebra of type $i$ is canonically a non-commutative Kriz algebra of type $i$.
Every non-commutative Kriz algebra of type $i$ is canonically a non-commutative Delannic algebra of type $i$.
\end{maintheorem}

\noindent In particular, commutative Delannic algebras of type $1$ coincide with commutative Kriz algebras of type $1$.
Thus, the universal properties for the first symmetric Delannoy category obtained in \cite[Theorem 4.9]{Kriz:quantum} and \cite[Theorem 7.13]{CHS:universal} coincide.

We then consider the free linear monoidal category on a Kriz, or, equivalently, Delannic, algebra of type $i$.
We suggestively denote this monoidal category by $\Perm^{\Pi}(H,\mu_i)$, and name it the $i$-th planar Delannoy category.
It follows from its definition that the monoidal category $\Perm^{\Pi}(H,\mu_i)$ is diagrammatically presented by oriented planar trivalent graphs (with leaves). This last property is shared with the spider diagrams introduced by Kuperberg in \cite{Kuperberg} to describe the monoidal category of tilting modules for quantum $SL(3)$.
The skein relations in these presentations are however drastically different, and, as a result, these monoidal categories have distinct properties. These diagrams are a planar version of the diagrammatics for the first (symmetric) Delannoy category considered in work in progress of NS with Khovanov.
Now, the $i$-th symmetric Delannoy category contains a universal commutative Delannic algebra of type $i$. It is given explicitly by the Schwartz space on $\mathbb{R}$.
By the very definition of the $i$-th planar Delannoy category, it follows that there is a canonical monoidal functor: 
$$\Phi_i:\Perm^{\Pi}(H,\mu_i)\rightarrow\Perm(H,\mu_i)\,.$$
We establish the following key property of these functors:

\begin{maintheorem}
The canonical monoidal functor $\Phi_i:\Perm^{\Pi}(H,\mu_i)\rightarrow\Perm(H,\mu_i)$ is faithful.
In other words, the $i$-th planar Delannoy category is a rigid monoidal subcategory of the $i$-th symmetric Delannoy category.
\end{maintheorem}

\noindent As a by-product of our proof, we obtain bases for the $\mathrm{Hom}$-spaces of the planar Delannoy categories.
It turns out that the planar Delannoy categories have moderate, that is to say exponential, growth.
More precisely, we show in Proposition \ref{prop:Catalan2} that the $\mathrm{Hom}$-spaces of the planar Delannoy categories have dimension indexed by the generalized Catalan numbers, see \cite[A064062]{OEIS}. 
In a different direction, we also note that the planar Delannoy categories admit no braiding, see Remark \ref{rem:nobraiding} below.
This is in sharp contrast to the planar subcategory $\Rep^{\Pi}(S_t)$ of $\Rep(S_t)$.

The symmetric Delannoy categories have super-exponential growth \cite{HS:oligomorphic}, and therefore cannot admit fiber functors to the category of finite-dimensional vector spaces.
By contrast, the planar Delannoy categories have moderate growth, so there is no obvious obstruction to the existence of fiber functors.
Nevertheless, under suitable hypotheses, it is possible to show that such fiber functors cannot exist:

\begin{maintheorem}\label{mainthm:abscencefiber}
Assume that $\mathbbm{k}$ has characteristic zero.
The first, second, and third planar Delannoy categories admit no monoidal functor to the category of finite-dimensional vector spaces.
\end{maintheorem}

\noindent More generally, recall from \cite{EGNO} that a multifusion category is a monoidal finite semisimple category in which every object has left and right duals.
In particular, the monoidal unit is not assumed to be simple.
We prove that, over fields of characteristic zero, the first, second, and third planar Delannoy categories admit no monoidal functor to any multifusion category.
The fourth planar Delannoy category exhibits a distinct behaviour:

\begin{maintheorem}
There are infinitely many non-equivalent non-commutative Delannic algebras of type $4$ in the category of finite-dimensional vector spaces.\footnote{The corresponding monoidal functors are however not faithful.}
\end{maintheorem}

\noindent Thanks to the lexicographic sum and lexicographic product, it follows that there are non-commutative Delannic algebras of arbitrary type in the first symmetric Delannoy category.

Finally, we note that category $\Perm^{\Pi}(H,\mu_1)$ was discovered independently by Liu--Lu as part of their classification of semisimple Exchange Relation Planar algebras. The other planar Delannoy categories $\Perm^{\Pi}(H,\mu_i)$ did not appear in their classification, because they are not semisimple (though they do still satisfy exchange relations).
Liu--Lu have announced at Oberwolfach \cite{LL:oberwolfach} a number of interesting results about the structure of $\Perm^{\Pi}(H,\mu_1)$, and we have endeavored to avoid excessive overlap between their work and this manuscript.
We note that, from the viewpoint of Liu--Lu, there was no connection between $\Perm^{\Pi}(H,\mu_1)$ and the broader theory of oligomorphic tensor categories initiated in \cite{HS:oligomorphic}.

\subsection*{Outlook}

In the age of AI, it is of course dangerous to say anything about future plans, nonetheless we include an outlook section both in the interests of open science, and to clarify our future plans (and kindly ask you not to AI-scoop us) and highlight interesting questions for the broader community.

We plan to analyze further the fiber functors for $\Perm^{\Pi}(H,\mu_4)$ in future work. We also have several results about the structure of $\Perm^{\Pi}(H,\mu_1)$ and the functor $\Perm^{\Pi}(H,\mu_1) \rightarrow \Perm(H,\mu_1)$, which we did not include so as to avoid excessive overlap with work in progress of Khovanov--NS and Liu--Lu. 

A very interesting question, which we know very little about, is the classification of the local abelian envelopes of $\Perm^{\Pi}(H,\mu_2)$ and $\Perm^{\Pi}(H,\mu_4)$ following \cite{CS:second}. At the time of writing, we have no idea on how to tackle this problem and would invite further work.

It is also natural to ask whether there is a more general theory of planar oligomorphic categories. NS has a graduate student working on some approaches to this general question, but it is possible that this problem can be attacked in other ways.

Finally, despite our best efforts, we have not been able to remove the characteristic zero hypothesis in Theorem \ref{mainthm:abscencefiber}.
We leave this question as an open problem to the interested reader.

\subsection*{AI methodology}

This paper is entirely human written, and there was no AI input on the key definitions or questions. Section 1, and Sections 2.1 and 2.2 had no AI input whatsoever.
Sections 2.3 and 2.4 were a human-AI collaboration, with AI playing a role in the background, even though little of the AI ideas made it to the final draft:\ ChatGPT 5.6 Sol suggested a valid basis, which turned out not to be useful for proving faithfulness. Building on this suggestion, the authors proposed a promising modification of this basis. The AI confirmed that our proposal gave a basis and a proof of faithfulness, but we worked out the details of the argument ourselves.
The proof of Proposition \ref{prop:Catalan2} is a standard exercise, but we used Claude Opus 5.5 to deduce it.
Finally, the arguments in Section 3 come from ChatGPT 5.6 Sol,\footnote{Note that ChatGPT 5.5 was stumped on most of these problems despite significant effort and many partial results, including Theorem \ref{thm:fourthfiberfunctors}.} with the human input limited to understanding and explaining these ideas.

We also used AI, specifically Claude Opus 5.5, to produce a referee report to catch typos and minor errors.

\subsubsection*{Acknowledgments}

This work was funded in part by NSF DMS-200009, DMS-2453032, and the Simons Foundation grants MPS-TSM-00007608 and SFI-MPS-SFM-00021230.

T.D.\ would like to thank Pavel Etingof for stimulating discussions, and specifically for his questions about fiber functors.

N.S. would like to thank Mikhail Khovanov for many conversations about diagrams and Delannoy, one of which led to this project. N.S.\ would also like to thank Zhengwei Liu for explaining some of his work in progress with Fan Lu.
Both authors would like to thank the Oberwolfach Research Institute for Mathematics for their hospitality.

\section{Non-Commutative Delannic Algebras}\label{sec:Delannic}

The goal of this section is threefold:
Firstly, motivated by the universal property for the symmetric Delannoy categories in terms of commutative Delannic algebras obtained in \cite{CHS:universal}, we study (non-commutative) Delannic algebras and operations on them.
Secondly, motivated by the universal property for the first (symmetric) Delannoy category given in \cite{Kriz:quantum}, we introduce (non-commutative) Kriz algebras.
Note that, in addition to removing the commutativity hypothesis, we also introduce a version of non-commutative Kriz algebras for the three other (symmetric) Delannoy categories.
Thirdly, in order to justify this last assertion, we prove that (non-commutative) Delannic algebras and (non-commutative) Kriz algebras of each type are in bijective correspondence.

We now elaborate a little on the relation between commutative Delannic and commutative Kriz algebras.
The starting point for both notions is the fundamental commutative algebra $\mathscr{C}(\mathbb{R})\in\Perm(H,\mu_i)$, the so-called Schwartz space on the real line \cite{HS:oligomorphic}.
The space of endomorphisms of the object $\mathscr{C}(\mathbb{R})$ has dimension $3$, and is spanned by $\delta_{x<y}$, $\delta_{x=y}$, $\delta_{x>y}$.
On the one hand, commutative Delannic algebras are an axiomatization of the fundamental algebra $\mathscr{C}(\mathbb{R})$ together with its endomorphisms $\delta_{x<y}$ and $\delta_{x>y}$.
On the other hand, commutative Kriz algebras are an axiomatization of $\mathscr{C}(\mathbb{R})$ together with its endomorphisms $\delta_{x\leq y} = \delta_{x<y} + \delta_{x=y}$ and $\delta_{x\geq y} = \delta_{x>y} + \delta_{x=y}$.
This explains why the definitions look rather different but nonetheless are in bijective correspondence.
The translation between Delannic and Kriz algebras can also be thought of as an example of the string Fourier transform of \cite{LL:forest}. 

\subsection{Definition and Types}

Fix an integral domain $R$.
Given an $R$-linear monoidal category $\mathcal{C}$, recall that a Frobenius algebra in $\mathcal{C}$ is an algebra $A$ with multiplication $m:A\otimes A\rightarrow A$ and unit $u:\mathbbm{1}\rightarrow A$ equipped together with a coalgebra structure $\Delta:A\rightarrow A\otimes A$ and $\varepsilon:A\rightarrow \mathbbm{1}$ such that the Frobenius relations hold, that is:
$$(m\otimes\mathrm{id}_A)\circ (\mathrm{id}_A\otimes\Delta) = \Delta\circ m = (\mathrm{id}_A\otimes m)\circ (\Delta\otimes\mathrm{id}_A)\,.$$
We will also refer to the above identities as the \emph{I=H relations}.
Note in particular that $A$ is a self-dual object of $\mathcal{C}$ via the coevaluation morphism $\Delta\circ u$ and the evaluation morphism $\varepsilon\circ m$.
We say that a Frobenius algebra is \emph{special} if $m\circ\Delta = \mathrm{id}_A$.
We will freely make use of the standard graphical calculus for Frobenius algebras within a monoidal category as reviewed, e.g., in \cite{Koch}.

\begin{Definition}\label{def:orderedalgebra}
Let $\mathcal{C}$ be a monoidal $R$-linear category. An \emph{ordered Frobenius algebra} in $\mathcal{C}$ is a special Frobenius algebra $A$ in $\mathcal{C}$ equipped together with two endomorphisms $\varphi_{\pm}:A\rightarrow A$, represented graphically as follows
$$
\varphi_+=
\begin{tikzpicture}[anchorbase, scale=0.8]
\draw[usual, dotted] (0,0) -- (0,1) node[pos = 0.5, sloped]{\small $>$};
\end{tikzpicture}\,,
\quad
\varphi_-=
\begin{tikzpicture}[anchorbase, scale=0.8]
\draw[usual, dotted] (0,0) -- (0,1) node[pos = 0.5, sloped]{\small $<$};
\end{tikzpicture} \in \mathrm{End}_{\mathcal{C}}(A)\,,
$$
such that the following axioms hold:
\begin{enumerate}
    \item (Totality) We have $$u\circ\varepsilon = \varphi_+ + \varphi_- + \mathrm{id}_A\,.$$
    Pictorially, this becomes:
    \begin{equation}\label{eq:DelannicTotality}
    \begin{tikzpicture}[anchorbase, scale=0.5]
    \draw[usual] (0,-0.5) -- (0,0);
    \draw[usual] (0,1) -- (0,1.5);
    \Int{0}{0};
    \Int{0}{1};
    \end{tikzpicture}
    =
    \begin{tikzpicture}[anchorbase, scale=0.8]
    \draw[usual,dotted] (0,0) -- (0,1) node[pos = 0.5, sloped]{\small $>$};
    \end{tikzpicture}
    +
    \begin{tikzpicture}[anchorbase, scale=0.8]
    \draw[usual,dotted] (0,0) -- (0,1) node[pos = 0.5, sloped]{\small $<$};
    \end{tikzpicture}
    +\ 
    \begin{tikzpicture}[anchorbase, scale=0.8]
    \draw[usual] (0,0) -- (0,1);
    \end{tikzpicture}
    \ .
    \end{equation}
    \item (Anti-Symmetry) The endomorphisms $\varphi_+$ and $\varphi_-$ are dual to one another with respect to the duality arising from the Frobenius structure on $A$.
    Graphically, this means:
    $$\begin{tikzpicture}[anchorbase, scale=0.5]
    \draw[usual] (-1,1.5) to (-1,0) to[out=270, in=270] (0,0);
    \draw[usual,dotted] (0,0) -- (0,1) node[pos = 0.5, sloped]{\small $>$};
    \draw[usual] (0,1) to[out = 90, in=90] (1,1) to (1,-0.5);
    \end{tikzpicture}=
    \begin{tikzpicture}[anchorbase, scale=0.8]
    \draw[usual,dotted] (0,0) -- (0,1) node[pos = 0.5, sloped]{\small $<$};
    \end{tikzpicture}\,,
    \quad
    \begin{tikzpicture}[anchorbase, scale=0.5]
    \draw[usual] (-1,1.5) to (-1,0) to[out=270, in=270] (0,0);
    \draw[usual,dotted] (0,0) -- (0,1) node[pos = 0.5, sloped]{\small $<$};
    \draw[usual] (0,1) to[out = 90, in=90] (1,1) to (1,-0.5);
    \end{tikzpicture}=
    \begin{tikzpicture}[anchorbase, scale=0.8]
    \draw[usual,dotted] (0,0) -- (0,1) node[pos = 0.5, sloped]{\small $>$};
    \end{tikzpicture}\,;
    $$
    \item (Transitivity) The following equality holds:
    $$m\circ(A\otimes\varphi_{\pm})\circ(A\otimes m)\circ(\varphi_{\pm}\otimes\varphi_{\pm}\otimes A)\circ(\Delta\otimes A) = \varphi_{\pm}\circ m\circ(\varphi_{\pm}\otimes A)\,.\footnote{Here and throughout, we use the category theoretic notation that an object can be used to denote the identity morphism on that object.}$$
    Visually, this yields the following identities:
    \begin{equation}\label{eq:transitivity}
    \begin{tikzpicture}[anchorbase, scale=0.5]
    \draw[usual] (-1,-0.5) -- (-0.5,0);
    \draw[usual] (1.5,-0.5) -- (1,0.75);
    \draw[usual,dotted] (-0.5,0) -- (0.5,2) node[pos = 0.5, sloped]{\small $>$};
    \draw[usual,dotted] (-0.5,0) -- (1,0.75) node[pos = 0.5, sloped]{\small $>$};
    \draw[usual,dotted] (1,0.75) -- (0.5,2) node[pos = 0.5, sloped]{\small $<$};
     \draw[usual] (0.5,2) -- (0.5,2.5);
    \end{tikzpicture}
    =\begin{tikzpicture}[anchorbase, scale=0.8]
    \draw[usual,dotted] (0.5,1) -- (-0.2,0.3) node[pos = 0.5, sloped]{\small $>$};
    \draw[usual] (0.5,1) -- (1.2,0.3);
    \draw[usual,dotted] (0.5,1) -- (0.5,1.7) node[pos = 0.5, sloped]{\small $>$};
    \end{tikzpicture}\,,
    \quad
    \begin{tikzpicture}[anchorbase, scale=0.5]
    \draw[usual] (-1,-0.5) -- (-0.5,0);
    \draw[usual] (1.5,-0.5) -- (1,0.75);
    \draw[usual,dotted] (-0.5,0) -- (0.5,2) node[pos = 0.5, sloped]{\small $<$};
    \draw[usual,dotted] (-0.5,0) -- (1,0.75) node[pos = 0.5, sloped]{\small $<$};
    \draw[usual,dotted] (1,0.75) -- (0.5,2) node[pos = 0.5, sloped]{\small $>$};
     \draw[usual] (0.5,2) -- (0.5,2.5);
    \end{tikzpicture}
    =\begin{tikzpicture}[anchorbase, scale=0.8]
    \draw[usual,dotted] (0.5,1) -- (-0.2,0.3) node[pos = 0.5, sloped]{\small $<$};
    \draw[usual] (0.5,1) -- (1.2,0.3);
    \draw[usual,dotted] (0.5,1) -- (0.5,1.7) node[pos = 0.5, sloped]{\small $<$};
    \end{tikzpicture}\,.
    \end{equation}
    \item (Subalgebra) We have:
    $$m\circ (\varphi_{\pm}\otimes \varphi_{\pm})\circ\Delta = \varphi_{\pm}\,.$$
    Diagrammatically, this translates to the following equalities:
    \begin{equation}\label{eq:subalgebra}
    \begin{tikzpicture}[anchorbase, scale=0.5]
    \draw[usual] (0,-0.7) -- (0,0);
    \draw[usual, dotted] (0,0) arc(270:90:0.7) node[midway, sloped]{\small $>$};
    \draw[usual, dotted] (0,1.4) arc(90:-90:0.7) node[midway, sloped]{\small $<$};
    \draw[usual] (0,1.4) -- (0,2.1);
    \end{tikzpicture}
    =
    \begin{tikzpicture}[anchorbase, scale=0.5]
    \draw[usual] (0,-0.7) -- (0,0);
    \draw[usual, dotted] (0,0) -- (0,1.4) node[midway, sloped]{\small $>$};
    \draw[usual] (0,1.4) -- (0,2.1);
    \end{tikzpicture}\,,
    \quad
    \begin{tikzpicture}[anchorbase, scale=0.5]
    \draw[usual] (0,-0.7) -- (0,0);
    \draw[usual, dotted] (0,0) arc(270:90:0.7) node[midway, sloped]{\small $<$};
    \draw[usual, dotted] (0,1.4) arc(90:-90:0.7) node[midway, sloped]{\small $>$};
    \draw[usual] (0,1.4) -- (0,2.1);
    \end{tikzpicture}
    =
    \begin{tikzpicture}[anchorbase, scale=0.5]
    \draw[usual] (0,-0.7) -- (0,0);
    \draw[usual, dotted] (0,0) -- (0,1.4) node[midway, sloped]{\small $<$};
    \draw[usual] (0,1.4) -- (0,2.1);
    \end{tikzpicture}\,.
    \end{equation}
    \item (Orthogonality) The following equalities hold:
    $$m\circ (\varphi_{\pm}\otimes \varphi_{\mp})\circ\Delta=0\,.$$
    In terms of pictures, this can be translated to:
    \begin{equation}\label{eq:orthogonality}
    \begin{tikzpicture}[anchorbase, scale=0.5]
    \draw[usual] (0,-0.7) -- (0,0);
    \draw[usual, dotted] (0,0) arc(270:90:0.7) node[midway, sloped]{\small $>$};
    \draw[usual, dotted] (0,1.4) arc(90:-90:0.7) node[midway, sloped]{\small $>$};
    \draw[usual] (0,1.4) -- (0,2.1);
    \end{tikzpicture}
    =
    0
    =
    \begin{tikzpicture}[anchorbase, scale=0.5]
    \draw[usual] (0,-0.7) -- (0,0);
    \draw[usual, dotted] (0,0) arc(270:90:0.7) node[midway, sloped]{\small $<$};
    \draw[usual, dotted] (0,1.4) arc(90:-90:0.7) node[midway, sloped]{\small $<$};
    \draw[usual] (0,1.4) -- (0,2.1);
    \end{tikzpicture}\,.
    \end{equation}
\end{enumerate}
\end{Definition}

\begin{Remark}
Thanks to the discussion following \cite[Definition 7.3]{CHS:universal}, one checks that, in a symmetric monoidal category, the commutative ordered Frobenius algebras are precisely the ordered étale algebras of \cite{CHS:universal}.
\end{Remark}

\begin{Definition}\label{def:Delannic}
Let $\mathcal{C}$ be a monoidal $R$-linear category whose $\mathrm{Hom}$-spaces are free $R$-modules. A (non-commutative) Delannic algebra is an ordered Frobenius algebra $D$ in $\mathcal{C}$ such that $\mathrm{dim} (D) = \varepsilon\circ u\in R\cdot \mathrm{id}_{\mathbbm{1}}\subseteq \mathrm{End}_{\mathcal{C}}(\mathbbm{1})$ and there exist scalars $\gamma_{\pm}(D)\in R$ satisfying
$$\varepsilon\circ \varphi_{\pm} = \gamma_{\pm}(D)\cdot \varepsilon:D\rightarrow\mathbbm{1}\,.$$
\end{Definition}

\noindent We note that the condition that the monoidal $R$-linear category $\mathcal{C}$ have $\mathrm{Hom}$-spaces that are free $R$-modules is automatic if $R=\mathbbm{k}$ is a field.

\begin{Remark}
It is easy to check that Delannic algebras in the sense of Definition \ref{def:Delannic} that are commutative are exactly the (de facto commutative) Delannic algebras of \cite[Definition 7.9]{CHS:universal}. \end{Remark}

We have the following non-commutative version of \cite[Prop.\ 7.12]{CHS:universal}.

\begin{Proposition}\label{prop:Delannictypes}
Let $\mathcal{C}$ be a monoidal $R$-linear category whose $\mathrm{Hom}$-spaces are free $R$-modules, and let $D$ be a non-zero (non-commutative) Delannic algebra in $\mathcal{C}$. The triple of scalars $\mathrm{dim}(D),\,\gamma_{\pm}(D)\in R$ is one of the triples appearing in Table \ref{tab:Delannic}.
\begin{table}[hbt]
$$\begin{tabular}{r | c c c c}
$\mathrm{type}$ & $1$ & $2$ & $3$ & $4$\\
\hline
$\mathrm{dim}(D)$ & $-1$ & $0$ & $0$ & $+1$\\
$\gamma_{+}(D)$ & $-1$ & $0$ & $-1$ & $0$\\
$\gamma_{-}(D)$ & $-1$ & $-1$ & $0$ & $0$
\end{tabular}$$
\caption{The four types of Delannic algebras}
\label{tab:Delannic}
\end{table}
\end{Proposition}
\begin{proof}
From totality, we find that $$\mathrm{dim}(D)=\gamma_+(D)+\gamma_-(D)+1\,.$$
Thanks to symmetry, we also have the second equality below:
$$\mathrm{dim}(D) \cdot \gamma_+(D) = \varepsilon\circ\varphi_+\circ u = \varepsilon\circ\varphi_-\circ u = \mathrm{dim}(D) \cdot \gamma_-(D)\,.$$
We shall need another constraint on the scalars $\gamma_{\pm}(D)$.
We claim that
\begin{equation}\label{eq:KEYidempotency}
\begin{tikzpicture}[anchorbase, scale=0.8]
\draw[usual,dotted] (0,0) -- (0,1) node[pos = 0.5, sloped]{\small $>$};
\draw[usual,dotted] (0,1) -- (0,2) node[pos = 0.5, sloped]{\small $>$};
\end{tikzpicture}
=
(-1)\cdot
\begin{tikzpicture}[anchorbase, scale=0.8]
\draw[usual,dotted] (0,0) -- (0,1) node[pos = 0.5, sloped]{\small $>$};
\end{tikzpicture}\,.
\end{equation}
It then follows immediately that $\gamma_+(D)^2 = (-1)\cdot \gamma_+(D)$.
Likewise, we have that $\gamma_-(D)^2 = (-1)\cdot \gamma_-(D)$.
There are exactly four solutions to the above constraints, which are exactly those recorded in Table \ref{tab:Delannic}.

It therefore only remains to establish the equality in Equation \eqref{eq:KEYidempotency}.
On the one hand, by transitivity, we have the next equality:
\begin{equation}\label{eq:dottedidempotent1}
\begin{tikzpicture}[anchorbase, scale=0.8]
\draw[usual,dotted] (0.5,1.7) -- (0,1) node[pos = 0.5, sloped]{\small $>$};
\draw[usual,dotted] (0.5,1.7) -- (1,1) node[pos = 0.5, sloped]{\small $>$};
\draw[usual,dotted] (0,1) -- (1,1) node[pos = 0.5, sloped]{\small $>$};
\draw[usual] (0.5,1.7) -- (0.5,2.1);
\draw[usual] (-0.3,0.7) -- (0,1);
\draw[usual] (1.3,0.7) -- (1,1);
\smallInt{0.5}{2.2};
\end{tikzpicture}
=\begin{tikzpicture}[anchorbase, scale=0.8]
\draw[usual,dotted] (0.5,1) -- (-0.2,0.3) node[pos = 0.5, sloped]{\small $>$};
\draw[usual,dotted] (0.5,1) -- (1.2,0.3) node[pos = 0.5, sloped]{\small $>$};
\draw[usual] (0.5,1) -- (0.5,1.6);
\smallInt{0.5}{1.7};
\end{tikzpicture}\,.
\end{equation}
On the other hand, it follows from totality that
\begin{equation}\label{eq:dottedidempotent2}
\begin{tikzpicture}[anchorbase, scale=0.8]
\draw[usual,dotted] (0.5,1.7) -- (0,1) node[pos = 0.5, sloped]{\small $>$};
\draw[usual,dotted] (0.5,1.7) -- (1,1) node[pos = 0.5, sloped]{\small $>$};
\draw[usual,dotted] (0,1) -- (1,1) node[pos = 0.5, sloped]{\small $>$};
\draw[usual] (0.5,1.7) -- (0.5,2.1);
\draw[usual] (-0.3,0.7) -- (0,1);
\draw[usual] (1.3,0.7) -- (1,1);
\smallInt{0.5}{2.2};
\end{tikzpicture}
=
\begin{tikzpicture}[anchorbase, scale=0.8]
\draw[usual,dotted] (0.5,1.7) -- (1,1) node[pos = 0.5, sloped]{\small $>$};
\draw[usual,dotted] (0,1) -- (1,1) node[pos = 0.5, sloped]{\small $>$};
\draw[usual] (0.5,1.7) -- (0.5,2.1);
\draw[usual] (-0.3,0.7) -- (0,1);
\draw[usual] (1.3,0.7) -- (1,1);
\smallInt{0.5}{2.2};
\end{tikzpicture}
-
\begin{tikzpicture}[anchorbase, scale=0.8]
\draw[usual] (0.5,1.7) -- (0,1);
\draw[usual,dotted] (0.5,1.7) -- (1,1) node[pos = 0.5, sloped]{\small $>$};
\draw[usual,dotted] (0,1) -- (1,1) node[pos = 0.5, sloped]{\small $>$};
\draw[usual] (0.5,1.7) -- (0.5,2.1);
\draw[usual] (-0.3,0.7) -- (0,1);
\draw[usual] (1.3,0.7) -- (1,1);
\smallInt{0.5}{2.2};
\end{tikzpicture}
-
\begin{tikzpicture}[anchorbase, scale=0.8]
\draw[usual,dotted] (0.5,1.7) -- (0,1) node[pos = 0.5, sloped]{\small $<$};
\draw[usual,dotted] (0.5,1.7) -- (1,1) node[pos = 0.5, sloped]{\small $>$};
\draw[usual,dotted] (0,1) -- (1,1) node[pos = 0.5, sloped]{\small $>$};
\draw[usual] (0.5,1.7) -- (0.5,2.1);
\draw[usual] (-0.3,0.7) -- (0,1);
\draw[usual] (1.3,0.7) -- (1,1);
\smallInt{0.5}{2.2};
\end{tikzpicture}\,.
\end{equation}
Then, using the fact that $D$ is Delannic and transitivity, we have equalities:
$$
\begin{tikzpicture}[anchorbase, scale=0.8]
\draw[usual,dotted] (0.5,1.7) -- (1,1) node[pos = 0.5, sloped]{\small $>$};
\draw[usual,dotted] (0,1) -- (1,1) node[pos = 0.5, sloped]{\small $>$};
\draw[usual] (0.5,1.7) -- (0.5,2.1);
\draw[usual] (-0.3,0.7) -- (0,1);
\draw[usual] (1.3,0.7) -- (1,1);
\smallInt{0.5}{2.2};
\end{tikzpicture}
=
\begin{tikzpicture}[anchorbase, scale=0.8]
\draw[usual,dotted] (0.5,1.7) -- (0,1) node[pos = 0.5, sloped]{\small $<$};
\draw[usual,dotted] (0,1) -- (1,1) node[pos = 0.5, sloped]{\small $>$};
\draw[usual] (0.5,1.7) -- (0.5,2.1);
\draw[usual] (-0.3,0.7) -- (0,1);
\draw[usual] (1.3,0.7) -- (1,1);
\smallInt{0.5}{2.2};
\end{tikzpicture}
=
\begin{tikzpicture}[anchorbase, scale=0.8]
\draw[usual,dotted] (0.5,1.7) -- (0,1) node[pos = 0.5, sloped]{\small $<$};
\draw[usual,dotted] (0.5,1.7) -- (1,1) node[pos = 0.5, sloped]{\small $>$};
\draw[usual,dotted] (0,1) -- (1,1) node[pos = 0.5, sloped]{\small $>$};
\draw[usual] (0.5,1.7) -- (0.5,2.1);
\draw[usual] (-0.3,0.7) -- (0,1);
\draw[usual] (1.3,0.7) -- (1,1);
\smallInt{0.5}{2.2};
\end{tikzpicture}\,.
$$
Finally, the subalgebra property implies that
$$
\begin{tikzpicture}[anchorbase, scale=0.8]
\draw[usual] (0.5,1.7) -- (0,1);
\draw[usual,dotted] (0.5,1.7) -- (1,1) node[pos = 0.5, sloped]{\small $>$};
\draw[usual,dotted] (0,1) -- (1,1) node[pos = 0.5, sloped]{\small $>$};
\draw[usual] (0.5,1.7) -- (0.5,2.1);
\draw[usual] (-0.3,0.7) -- (0,1);
\draw[usual] (1.3,0.7) -- (1,1);
\smallInt{0.5}{2.2};
\end{tikzpicture}
=
\begin{tikzpicture}[anchorbase, scale=0.5]
\draw[usual, dotted] (0,1) arc(180:0:1) node[midway, sloped]{\small $>$};
\end{tikzpicture}\,.
$$
Thus, Equation \eqref{eq:dottedidempotent2} becomes:
$$
\begin{tikzpicture}[anchorbase, scale=0.8]
\draw[usual,dotted] (0.5,1.7) -- (0,1) node[pos = 0.5, sloped]{\small $>$};
\draw[usual,dotted] (0.5,1.7) -- (1,1) node[pos = 0.5, sloped]{\small $>$};
\draw[usual,dotted] (0,1) -- (1,1) node[pos = 0.5, sloped]{\small $>$};
\draw[usual] (0.5,1.7) -- (0.5,2.1);
\draw[usual] (-0.3,0.7) -- (0,1);
\draw[usual] (1.3,0.7) -- (1,1);
\smallInt{0.5}{2.2};
\end{tikzpicture}
=
(-1)\cdot
\begin{tikzpicture}[anchorbase, scale=0.5]
\draw[usual, dotted] (0,1) arc(180:0:1) node[midway, sloped]{\small $>$};
\end{tikzpicture}\,.
$$
Combining this last equality with Equation \eqref{eq:dottedidempotent1} establishes Equation \eqref{eq:KEYidempotency}, thereby concluding the proof.
\end{proof}

\subsection{Operations on Delannic Algebras}

We shall examine two operations on Delannic algebras:\ the lexicographic sum and the lexicographic product. The lexicographic sum is a partially defined operation that makes sense in any monoidal $R$-linear category. On the other hand, the lexicographic product is always defined but requires the ambient monoidal category to be braided.

\begin{Construction}\label{con:lexicographicsum}
Let $\mathcal{C}$ be a monoidal $R$-linear category whose $\mathrm{Hom}$-spaces are free $R$-modules.
Let $A$ and $B$ be two non-zero ordered Frobenius algebras in $\mathcal{C}$.
We write $\varphi_{\pm}:A\rightarrow A$ for the distinguished endomorphisms of $A$ and $\psi_{\pm}:B\rightarrow B$ for those of $B$.
The direct sum $A\oplus B$ of $A$ and $B$ in $\mathcal{C}$ inherits a natural special Frobenius algebra structure from those of $A$ and $B$.
Consider the endomorphisms $\zeta_{\pm}:A\oplus B\rightarrow A\oplus B$ defined as follows:
\begin{equation}\label{eq:lexicographicsumorder}
\zeta_+ =
\begin{pmatrix}
\varphi_+ & 0\\
u_B\circ\varepsilon_A & \psi_+
\end{pmatrix}\,,
\quad
\zeta_- =
\begin{pmatrix}
\varphi_- & u_A\circ\varepsilon_B\\
0 & \psi_-
\end{pmatrix}\,
\in\mathrm{End}_{\mathcal{C}}(A\oplus B)
\,.
\end{equation}
It is straightforward to check that the endomorphisms $\zeta_{\pm}$ endow $A\oplus B$ with the structure of an ordered Frobenius algebra.
\end{Construction}

The next result is a non-commutative generalization of \cite[Prop.\ 7.18]{CHS:universal}. Its formulation employs the partially defined operation $\dotplus$ defined in Table \ref{tab:lexicographicsum} below.

\begin{Lemma}\label{lem:lexicographicsum}
Let $\mathcal{C}$ be a monoidal $R$-linear category whose $\mathrm{Hom}$-spaces are free $R$-modules.
Let $A$ and $B$ be two non-zero ordered Frobenius algebras in $\mathcal{C}$.
\begin{enumerate}
    \item If $A$, $B$, and their lexicographic sum $A\oplus B$, are Delannic of types $i$, $j$, and $\ell$, then $i\dotplus j = \ell$.
    \item If $A$ and $B$ are Delannic of types $i$ and $j$, and $i\dotplus j = \ell$ is defined, then $A\oplus B$ is Delannic of type $\ell$.
    \item If $A\oplus B$ is Delannic and either $\mathrm{dim}(A)$ or $\mathrm{dim}(B)$ lies in $R\subseteq\mathrm{End}_{\mathcal{C}}(\mathbbm{1})$, then both $A$ and $B$ are Delannic.
\end{enumerate}
\begin{table}[hbt]
$$\begin{tabular}{r | c c c c}
$\dotplus$ & $1$ & $2$ & $3$ & $4$\\
\hline
$1$ &  &  & $1$ & $2$\\
$2$ & $1$ & $2$ &  & \\
$3$ &  &  & $3$ & $4$\\
$4$ & $3$ & $4$ &  & 
\end{tabular}$$
\caption{The type of a lexicographic sum of Delannic algebras}
\label{tab:lexicographicsum}
\end{table}
\end{Lemma}
\begin{proof}
Observe that there are equalities:
$$\varepsilon_{A\oplus B}\circ\zeta_+ = (\mathrm{dim}(B)\cdot\varepsilon_A+\varepsilon_A\circ\varphi_+,\varepsilon_B\circ\psi_+): A\oplus B\rightarrow\mathbbm{1}\,,$$
$$\varepsilon_{A\oplus B}\circ\zeta_- = (\varepsilon_A\circ\varphi_-, \mathrm{dim}(A)\cdot\varepsilon_B + \varepsilon_B\circ\psi_-): A\oplus B\rightarrow\mathbbm{1}\,.$$
Parts 1 and 2 of the lemma then follow easily. Namely, if $A$ and $B$ are Delannic, then the above equalities become:
$$\varepsilon_{A\oplus B}\circ\zeta_+ = (\big(\mathrm{dim}(B)+\gamma_+(A)\big)\cdot\varepsilon_A, \gamma_+(B)\cdot\varepsilon_B)\,,$$
$$\varepsilon_{A\oplus B}\circ\zeta_- = (\gamma_-(A)\cdot\varepsilon_A,\big(\mathrm{dim}(A)+\gamma_-(B)\big)\cdot\varepsilon_B)\,.$$
Moreover, it is clear that $\mathrm{dim}(A\oplus B) = \mathrm{dim}(A)+\mathrm{dim}(B)\in R$.
It then follows by inspection that $\varepsilon_{A\oplus B}\circ\zeta_+$ and $\varepsilon_{A\oplus B}\circ\zeta_-$ are scalar multiples of $\varepsilon_{A\oplus B}$ if and only if $i\dotplus j$ is defined, in which case $A\oplus B$ is Delannic of type $i\dotplus j$.

It remains to prove the third part of the lemma. Assume that $A\oplus B$ is Delannic and that $\mathrm{dim}(A)\in R$. The other case is similar.
From $\mathrm{dim}(A\oplus B) = \mathrm{dim}(A)+\mathrm{dim}(B)$, we find that $\mathrm{dim}(B)\in R\subseteq\mathrm{End}_{\mathcal{C}}(\mathbbm{1})$ as well.
Additionally, as $A\oplus B$ is Delannic, we have
$$\gamma_+(A\oplus B)\cdot\varepsilon_{A\oplus B} = (\mathrm{dim}(B)\cdot\varepsilon_A+\varepsilon_A\circ\varphi_+,\varepsilon_B\circ\psi_+)\,,$$
$$\gamma_-(A\oplus B)\cdot\varepsilon_{A\oplus B} = (\varepsilon_A\circ\varphi_-, \mathrm{dim}(A)\cdot\varepsilon_B + \varepsilon_B\circ\psi_-)\,.$$
From the first equality, we deduce
$\varepsilon_A \circ \varphi_+ = \big(\gamma_+(A \oplus B) - \dim(B)\big) \cdot \varepsilon_A$,
and from the second we find
$\varepsilon_A \circ \varphi_- = \gamma_-(A \oplus B) \cdot \varepsilon_A$.
It follows that $A$ is Delannic. A similar argument shows that $B$ is Delannic and thereby concludes the proof.
\end{proof}

In the presence of a braiding, there is a more interesting procedure to construct new Delannic algebras out of the ones that are already known.
More precisely, we can generalize \cite[Proposition 7.21]{CHS:universal} to accommodate for (non-commutative) Delannic algebras.

\begin{Proposition}\label{prop:lexicographicproduct}
Let $\mathcal{B}$ be a braided monoidal $R$-linear category whose $\mathrm{Hom}$-spaces are free $R$-modules.
Let $D$ and $E$ be two non-zero Delannic algebras in $\mathcal{B}$ of type $i$ and $j$ respectively.
Then, $D\otimes E$ is a Delannic algebra of type $i\star j$, an operation that is defined in Table \ref{tab:lexicographicproduct}.
\begin{table}[hbt]
$$\begin{tabular}{r | c c c c}
$\star$ & $1$ & $2$ & $3$ & $4$\\
\hline
$1$ & $4$ & $2$ & $3$ & $1$\\
$2$ & $3$ & $2$ & $3$ & $2$\\
$3$ & $2$ & $2$ & $3$ & $3$\\
$4$ & $1$ & $2$ & $3$ & $4$
\end{tabular}$$
\caption{The type of a lexicographic product of Delannic algebras}
\label{tab:lexicographicproduct}
\end{table}
\end{Proposition}
\begin{proof}
It is well-known that the tensor product of two special Frobenius algebras (within a braided monoidal category) is again a special Frobenius algebra.
Explicitly, using $\beta$ to denote the braiding of $\mathcal{B}$, the product and coproduct on $D\otimes E$ are given by the composites
$$(D\otimes E)\otimes (D\otimes E)\xrightarrow{D\otimes \beta_{E,D}\otimes E}D\otimes D\otimes E\otimes E\xrightarrow{m_D\otimes m_E}D\otimes E,$$
$$D\otimes E\xrightarrow{\Delta_D\otimes \Delta_E}D\otimes D\otimes E\otimes E\xrightarrow{D\otimes \beta^{-1}_{E,D}\otimes E}(D\otimes E)\otimes (D\otimes E).$$
Additionally, the unit of $D\otimes E$ is simply $u_D\otimes u_E$ and its counit is $\varepsilon_D\otimes\varepsilon_E$.

Let now $\varphi_{\pm}$ denote the ordered structure on $D$ and $\psi_{\pm}$ denote that on $E$.
We claim that the endomorphisms $\xi_{\pm}:D\otimes E\rightarrow D\otimes E$, defined by
\begin{equation}\label{eq:lexicographicproductorder}
\xi_{\pm} := \big(\varphi_{\pm}\otimes (u_E\circ\varepsilon_E)\big) + \big(\mathrm{id}_D\otimes\psi_{\pm}\big)
\end{equation}
endows $D\otimes E$ with an ordered structure.
Totality and anti-symmetry are immediate.
The sub-algebra property as well as orthogonality follow at once from the observation that
$$m_D\circ (\mathrm{id}_D\otimes\varphi_{\pm})\circ\Delta_D=0\,,$$
which follows easily from totality for $D$.
Transitivity is obtained by a similar, although lengthier, argument.
Namely, developing the left hand-side of the transitivity equality (say for $\xi_+$) using Equation \eqref{eq:lexicographicproductorder} gives eight terms, but six of them vanish.
Four terms vanish because the following maps $D\otimes D\rightarrow D$ all evaluate to zero:
$$
\begin{tikzpicture}[anchorbase, scale=0.8]
\draw[usual] (0.5,1.7) -- (0,1);
\draw[usual,dotted] (0.5,1.7) -- (1,1) node[pos = 0.5, sloped]{\small $<$};
\draw[usual,dotted] (0,1) -- (1,1) node[pos = 0.5, sloped]{\small $>$};
\draw[usual] (0.5,1.7) -- (0.5,2.1);
\draw[usual] (-0.3,0.7) -- (0,1);
\draw[usual] (1.3,0.7) -- (1,1);
\end{tikzpicture}
=
\begin{tikzpicture}[anchorbase, scale=0.8]
\draw[usual] (0.5,1.7) -- (0,1);
\draw[usual] (0.5,1.7) -- (1,1);
\draw[usual,dotted] (0,1) -- (1,1) node[pos = 0.5, sloped]{\small $>$};
\draw[usual] (0.5,1.7) -- (0.5,2.1);
\draw[usual] (-0.3,0.7) -- (0,1);
\draw[usual] (1.3,0.7) -- (1,1);
\end{tikzpicture}
=
\begin{tikzpicture}[anchorbase, scale=0.8]
\draw[usual] (0.5,1.7) -- (0,1);
\draw[usual,dotted] (0.5,1.7) -- (1,1) node[pos = 0.5, sloped]{\small $<$};
\draw[usual] (0,1) -- (1,1);
\draw[usual] (0.5,1.7) -- (0.5,2.1);
\draw[usual] (-0.3,0.7) -- (0,1);
\draw[usual] (1.3,0.7) -- (1,1);
\end{tikzpicture}
=
\begin{tikzpicture}[anchorbase, scale=0.8]
\draw[usual,dotted] (0.5,1.7) -- (0,1)node[pos = 0.5, sloped]{\small $>$};
\draw[usual] (0.5,1.7) -- (1,1);
\draw[usual] (0,1) -- (1,1);
\draw[usual] (0.5,1.7) -- (0.5,2.1);
\draw[usual] (-0.3,0.7) -- (0,1);
\draw[usual] (1.3,0.7) -- (1,1);
\end{tikzpicture}
=0\,.
$$
Another two terms also disappears, but this time thanks to the vanishing of the morphisms $E\otimes E\rightarrow E$ given by: 
$$
\begin{tikzpicture}[anchorbase, scale=0.8]
\draw[usual] (0.5,1.7) -- (0,1);
\draw[usual,dotted] (0.5,1.7) -- (1,1) node[pos = 0.5, sloped]{\small $<$};
\draw[usual] (0,1) -- (1,1);
\draw[usual] (0.5,1.7) -- (0.5,2.1);
\draw[usual] (-0.3,0.7) -- (0,1);
\draw[usual] (1.3,0.7) -- (1,1);
\end{tikzpicture}
=
\begin{tikzpicture}[anchorbase, scale=0.8]
\draw[usual] (0.5,1.7) -- (0,1);
\draw[usual] (0.5,1.7) -- (1,1);
\draw[usual,dotted] (0,1) -- (1,1) node[pos = 0.5, sloped]{\small $>$};
\draw[usual] (0.5,1.7) -- (0.5,2.1);
\draw[usual] (-0.3,0.7) -- (0,1);
\draw[usual] (1.3,0.7) -- (1,1);
\end{tikzpicture}
=0\,.
$$
The remaining two terms easily give the desired transitivity equality.

It remains to show that $D\otimes E$ is Delannic of the expected type.
Manifestly, we have:
$$\mathrm{dim}(D\otimes E) = \mathrm{dim}(D)\cdot\mathrm{dim}\,(E)\in R\,.$$
Moreover, it is easy to check that
$$\gamma_{\pm}(D\otimes E) = \gamma_{\pm}(D)\cdot\mathrm{dim}(E) + \gamma_{\pm}(E)\,.$$
This concludes the proof.
\end{proof}

\begin{Corollary}
There are non-commutative Delannic algebras of all types in the first symmetric Delannoy category $\Rep(H,\mu_1)$.
\end{Corollary}
\begin{proof}
In the first symmetric Delannoy category $\Rep(H,\mu_1)$, commutative Delannic algebras of all types were constructed in \cite[Section 7.5]{CHS:universal}.
We will see below in Section \ref{suc:Kriz4} that there exist non-commutative Delannic algebras of type $4$ in the category of finite-dimensional vector spaces.
But we may view the latter as non-commutative Delannic algebras of type $4$ in $\Rep(H,\mu_1)$ supported at the monoidal unit.
The result therefore follows from Proposition \ref{prop:lexicographicproduct} as the tensor product of a non-commutative algebra with an arbitrary algebra is non-commutative.
\end{proof}

\begin{Remark}
Thanks to \cite[Section 9.3]{CS:second}, there are also interesting non-commutative Delannic algebras of types $2$, $3$, and $4$ in the new local abelian envelope of the second (symmetric) Delannoy category.
\end{Remark}

\begin{Remark}
When considering \emph{commutative} Delannic algebras, there is yet another way of constructing new Delannic algebras from a given commutative Delannic algebra, see \cite[Proposition 7.24]{CHS:universal}. This third construction can however not be extended to non-commutative Delannic algebras (in a symmetric monoidal category).
\end{Remark}

\subsection{Non-Commutative Kriz Algebras}

Kriz gave another universal property for the first (symmetric) Delannoy category in \cite[Theorem 4.9]{Kriz:quantum}.
This universal property is based on certain highly structured commutative Frobenius algebras.
We do two things:
Firstly, we modify this definition to accommodate for the four (symmetric) Delannoy categories.
Secondly, we remove the commutativity hypothesis.

\begin{Definition}\label{def:Krizalgbera}
Let $\mathcal{C}$ be a monoidal $R$-linear category whose $\mathrm{Hom}$-spaces are free $R$-modules.
A (non-commutative) Kriz algebra of type $i\in\{1,2,3,4\}$ in $\mathcal{C}$ is a special Frobenius algebra $A$ in $\mathcal{C}$ equipped with two idempotent endomorphisms $p_{\pm}:A\rightarrow A$ satisfying the following axioms:
\begin{enumerate}
    \item (Totality) We have
    $$\mathrm{id}_A = p_+ + p_- + (-1)\cdot u\circ\varepsilon\,.$$
    \item (Symmetry) The idempotents $p_{\pm}$ are swapped under the self-duality of $A$ arising from its Frobenius structure.
    \item (Subalgebra) We have:
    $$m\circ(p_{\pm}\otimes p_{\pm}) = p_{\pm}\circ m\circ(p_{\pm}\otimes p_{\pm})\,.$$
    \item (Uniformity) There are scalars $\kappa_{\pm}(A)\in R$ such that 
    $$\varepsilon\circ p_{\pm} = \kappa_{\pm}(A)\cdot\varepsilon:A\rightarrow\mathbbm{1}\,.$$
    Moreover, the triple $\mathrm{dim}(A),\,\kappa_+(A),\,\kappa_-(A)$ corresponds to the $i$-th column in Table \ref{tab:measure}.
    \item (The lollipop axiom)
    The following equalities hold:
\end{enumerate}
\begin{equation}\label{eq:Delanniclollipop}
\varepsilon\circ m\circ (\mathrm{id}_A\otimes p_{\pm})\circ\Delta = \varepsilon\,.
\end{equation}
\begin{table}[hbt]
$$\begin{tabular}{r | c c c c}
$\mathrm{type}$ & $1$ & $2$ & $3$ & $4$\\
\hline
$\mathrm{dim}(A)$ & $-1$ & $0$ & $0$ & $+1$\\
$\kappa_{+}(A)$ & $0$ & $+1$ & $0$ & $+1$\\
$\kappa_{-}(A)$ & $0$ & $0$ & $+1$ & $+1$
\end{tabular}$$
\caption{The four types of Kriz algebras}
\label{tab:measure}
\end{table}
\end{Definition}

\begin{Remark}
Commutative Kriz algebras of type $1$ were introduced in \cite[Theorem 4.9]{Kriz:quantum}.
The comparison requires a little justification.
Assume that $\mathcal{C}$ is in addition Karoubian.
Firstly, observe that, in type $1$, the endomorphism $(-1)\cdot u\circ\varepsilon$ of $A$ is an idempotent, corresponding to the projection onto $\mathbbm{1}$.
Namely, $\varepsilon\circ u = \mathrm{dim}(A) = -1$ given that $A$ is special.
Secondly, we have
$$p_{\pm}\circ p_{\mp} = 0\,.$$
This follows from totality and $\kappa_{\pm}(A)=0$.
In summary, totality is a sum of orthogonal idempotents and therefore gives a direct sum decomposition
$$A=A_+\oplus\mathbbm{1}\oplus A_-\,.$$
It is then straightforward to check that $A_{\pm}\oplus\mathbbm{1}$ is a (unital) subalgebra of $A$, and that $A_{\pm}$ is a two-sided ideal of $A_{\pm}\oplus\mathbbm{1}$.
Thirdly, the dimensions of the objects $A_{\pm}$ must both be $-1$ by the lollipop axiom and the assumption that $\mathrm{dim}(A)=-1$. The converse is straightforward.
\end{Remark}

\begin{Notation}
We now discuss the diagrammatic axiomatization of (non-commutative) Kriz algebras of type $i$.
To the graphical calculus for special Frobenius algebras, we add two symbols:
$$
p_+=\begin{tikzpicture}[anchorbase, scale=0.8]
\draw[usual] (0,0) -- (0,1) node[pos = 0.5, sloped]{\small $>$};
\end{tikzpicture}\,,
\quad
p_-=\begin{tikzpicture}[anchorbase, scale=0.8]
\draw[usual] (0,0) -- (0,1) node[pos = 0.5, sloped]{\small $<$};
\end{tikzpicture} \in \mathrm{End}_{\mathcal{C}}(A)\,.
$$
Totality of course becomes the equality:
\begin{equation}\label{eq:KrizTotality}
\begin{tikzpicture}[anchorbase, scale=0.5]
\draw[usual] (0,0) -- (0,1);
\end{tikzpicture}
=
\begin{tikzpicture}[anchorbase, scale=0.5]
\draw[usual] (0,0) -- (0,1) node[pos = 0.5, sloped]{\small $>$};
\end{tikzpicture}
+
\begin{tikzpicture}[anchorbase, scale=0.5]
\draw[usual] (0,0) -- (0,1) node[pos = 0.5, sloped]{\small $<$};
\end{tikzpicture}
+ (-1)\cdot
\begin{tikzpicture}[anchorbase, scale=0.5]
\draw[usual] (0,-0.5) -- (0,0);
\draw[usual] (0,1) -- (0,1.5);
\Int{0}{0};
\Int{0}{1};
\end{tikzpicture}
\,.
\end{equation}
Symmetry is equally familiar:
\begin{equation}\label{eq:Krizsymmetry}
\begin{tikzpicture}[anchorbase, scale=0.5]
\draw[usual] (-1,1.5) to (-1,0) to[out=270, in=270] (0,0);
\draw[usual] (0,0) -- (0,1) node[pos = 0.5, sloped]{\small $>$};
\draw[usual] (0,1) to[out = 90, in=90] (1,1) to (1,-0.5);
\end{tikzpicture}=
\begin{tikzpicture}[anchorbase, scale=0.5]
\draw[usual] (0,0) -- (0,1) node[pos = 0.5, sloped]{\small $<$};
\end{tikzpicture}\,,
\quad
\begin{tikzpicture}[anchorbase, scale=0.5]
\draw[usual] (-1,1.5) to (-1,0) to[out=270, in=270] (0,0);
\draw[usual] (0,0) -- (0,1) node[pos = 0.5, sloped]{\small $<$};
\draw[usual] (0,1) to[out = 90, in=90] (1,1) to (1,-0.5);
\end{tikzpicture}=
\begin{tikzpicture}[anchorbase, scale=0.5]
\draw[usual] (0,0) -- (0,1) node[pos = 0.5, sloped]{\small $>$};
\end{tikzpicture}\,.
\end{equation}
The subalgebra condition is perhaps the least well-known:
\begin{equation}\label{eq:Krizsubalgebra}
\begin{tikzpicture}[anchorbase, scale=0.5]
\draw[usual] (-1,-1) -- (0,0)node[pos = 0.5, sloped]{\small $>$};
\draw[usual] (1,-1) -- (0,0)node[pos = 0.5, sloped]{\small $<$};
\draw[usual] (0,1) -- (0,0);
\end{tikzpicture}
=
\begin{tikzpicture}[anchorbase, scale=0.5]
\draw[usual] (-1,-1) -- (0,0)node[pos = 0.5, sloped]{\small $>$};
\draw[usual] (1,-1) -- (0,0)node[pos = 0.5, sloped]{\small $<$};
\draw[usual] (0,1) -- (0,0)node[pos = 0.5, sloped]{\small $<$};
\end{tikzpicture}
\,,
\quad\quad
\begin{tikzpicture}[anchorbase, scale=0.5]
\draw[usual] (-1,-1) -- (0,0)node[pos = 0.5, sloped]{\small $<$};
\draw[usual] (1,-1) -- (0,0)node[pos = 0.5, sloped]{\small $>$};
\draw[usual] (0,1) -- (0,0);
\end{tikzpicture}
=
\begin{tikzpicture}[anchorbase, scale=0.5]
\draw[usual] (-1,-1) -- (0,0)node[pos = 0.5, sloped]{\small $<$};
\draw[usual] (1,-1) -- (0,0)node[pos = 0.5, sloped]{\small $>$};
\draw[usual] (0,1) -- (0,0)node[pos = 0.5, sloped]{\small $>$};
\end{tikzpicture}\,.
\end{equation}
Uniformity corresponds to the following three equalities:
\begin{equation}\label{eq:measureR}
\begin{tikzpicture}[anchorbase, scale=0.5]
\draw[usual] (0,0) to (0,1);
\Int{0}{0};
\Int{0}{1};
\end{tikzpicture}
=\mathrm{dim}(A)\,,
\quad\quad
\begin{tikzpicture}[anchorbase, scale=0.5]
\draw[usual] (0,0) -- (0,1) node[pos = 0.5, sloped]{\small $>$};
\Int{0}{1.2};
\end{tikzpicture}
=
\kappa_+(A)\cdot
\begin{tikzpicture}[anchorbase, scale=0.5]
\draw[usual] (0,0) -- (0,1);
\Int{0}{1.2};
\end{tikzpicture}
\,,
\quad\quad
\begin{tikzpicture}[anchorbase, scale=0.5]
\draw[usual] (0,0) -- (0,1) node[pos = 0.5, sloped]{\small $<$};
\Int{0}{1.2};
\end{tikzpicture}
=
\kappa_-(A)\cdot
\begin{tikzpicture}[anchorbase, scale=0.5]
\draw[usual] (0,0) -- (0,1);
\Int{0}{1.2};
\end{tikzpicture}
\,.
\end{equation}
Finally, the lollipop axiom has the following descriptive representation:
\begin{equation}\label{eq:Krizlollipop}
\begin{tikzpicture}[anchorbase, scale=0.5]
\draw[usual] (0,0) -- (0,1);
\draw[usual] (0,1) arc(270:-90:0.7) node[pos=0.75, sloped]{\small $>$};
\end{tikzpicture}
=
\begin{tikzpicture}[anchorbase, scale=0.5]
\draw[usual] (0,-1) to (0,0);
\Int{0}{0};
\end{tikzpicture}
=
\begin{tikzpicture}[anchorbase, scale=0.5]
\draw[usual] (0,0) -- (0,1);
\draw[usual] (0,1) arc(270:-90:0.7) node[pos=0.75, sloped]{\small $<$};
\end{tikzpicture}\,.
\end{equation}
\end{Notation}

\begin{Remark}\label{rem:subalgebraconsequence}
We record some preliminary consequences of the above axioms.
Namely, combining symmetry and the subalgebra axiom, we have the following useful identities:
$$
\begin{tikzpicture}[anchorbase, scale=0.5]
\draw[usual] (-1,-1) -- (0,0)node[pos = 0.5, sloped]{\small $>$};
\draw[usual] (1,-1) -- (0,0);
\draw[usual] (0,1) -- (0,0)node[pos = 0.5, sloped]{\small $>$};
\end{tikzpicture}
=
\begin{tikzpicture}[anchorbase, scale=0.5]
\draw[usual] (-1,-1) -- (0,0)node[pos = 0.5, sloped]{\small $>$};
\draw[usual] (1,-1) -- (0,0)node[pos = 0.5, sloped]{\small $>$};
\draw[usual] (0,1) -- (0,0)node[pos = 0.5, sloped]{\small $>$};
\end{tikzpicture}\,,
\quad\quad
\begin{tikzpicture}[anchorbase, scale=0.5]
\draw[usual] (-1,-1) -- (0,0);
\draw[usual] (1,-1) -- (0,0)node[pos = 0.5, sloped]{\small $<$};
\draw[usual] (0,1) -- (0,0)node[pos = 0.5, sloped]{\small $>$};
\end{tikzpicture}
=
\begin{tikzpicture}[anchorbase, scale=0.5]
\draw[usual] (-1,-1) -- (0,0)node[pos = 0.5, sloped]{\small $<$};
\draw[usual] (1,-1) -- (0,0)node[pos = 0.5, sloped]{\small $<$};
\draw[usual] (0,1) -- (0,0)node[pos = 0.5, sloped]{\small $>$};
\end{tikzpicture}\,.
$$
Mnemonically, if two edges around a given trivalent vertex point inward, then the third must point outward.
Dually, if two edges point outward, then the third must point inward.
We note that these identities are in sharp contrast with those considered in the spider diagrams for $\mathfrak{sl}_3$ introduced in \cite[Section 4]{Kuperberg}.
\end{Remark}

\begin{Lemma}
For any Kriz algebra $A$ of type $i$, we have:
\begin{equation}\label{eq:Krizbivalentintegration}
\begin{tikzpicture}[anchorbase, scale=0.5]
\draw[usual] (0,0) -- (0,1) node[pos = 0.5, sloped]{\small $<$};
\draw[usual] (0,1) -- (0,2) node[pos = 0.5, sloped]{\small $>$};
\end{tikzpicture}
=
\kappa_-(A)\cdot
\begin{tikzpicture}[anchorbase, scale=0.5]
\draw[usual] (0,-0.5) -- (0,0);
\draw[usual] (0,1) -- (0,1.5);
\Int{0}{0};
\Int{0}{1};
\end{tikzpicture}\,,
\quad\quad
\begin{tikzpicture}[anchorbase, scale=0.5]
\draw[usual] (0,0) -- (0,1) node[pos = 0.5, sloped]{\small $>$};
\draw[usual] (0,1) -- (0,2) node[pos = 0.5, sloped]{\small $<$};
\end{tikzpicture}
=
\kappa_+(A)\cdot
\begin{tikzpicture}[anchorbase, scale=0.5]
\draw[usual] (0,-0.5) -- (0,0);
\draw[usual] (0,1) -- (0,1.5);
\Int{0}{0};
\Int{0}{1};
\end{tikzpicture}\,.
\end{equation}
As a consequence, we also find:
\begin{equation}\label{eq:Kriztrivalentintegration}
\begin{tikzpicture}[anchorbase, scale=0.5]
\draw[usual] (-1,-1) -- (0,0)node[pos = 0.5, sloped]{\small $<$};
\draw[usual] (1,-1) -- (0,0)node[pos = 0.5, sloped]{\small $>$};
\draw[usual] (0,1) -- (0,0)node[pos = 0.5, sloped]{\small $<$};
\end{tikzpicture}
=
\kappa_-(A)\cdot
\begin{tikzpicture}[anchorbase, scale=0.5]
\draw[usual] (-1,-1) -- (-0.5,-0.5);
\draw[usual] (1,-1) -- (0.5,-0.5);
\draw[usual] (0,1) -- (0,0.5);
\Int{0}{0.3};
\Int{0.4}{-0.4};
\Int{-0.4}{-0.4};
\end{tikzpicture}\,,
\quad\quad
\begin{tikzpicture}[anchorbase, scale=0.5]
\draw[usual] (-1,-1) -- (0,0)node[pos = 0.5, sloped]{\small $>$};
\draw[usual] (1,-1) -- (0,0)node[pos = 0.5, sloped]{\small $<$};
\draw[usual] (0,1) -- (0,0)node[pos = 0.5, sloped]{\small $>$};
\end{tikzpicture}
=
\kappa_+(A)\cdot
\begin{tikzpicture}[anchorbase, scale=0.5]
\draw[usual] (-1,-1) -- (-0.5,-0.5);
\draw[usual] (1,-1) -- (0.5,-0.5);
\draw[usual] (0,1) -- (0,0.5);
\Int{0}{0.3};
\Int{0.4}{-0.4};
\Int{-0.4}{-0.4};
\end{tikzpicture}\,.
\end{equation}
\end{Lemma}
\begin{proof}
Precomposing the totality equation by $p_-$, we find:
$$p_- = p_+\circ p_- + p_-\circ p_- - u\circ\varepsilon\circ p_-\,.$$
But, $p_-$ is an idempotent, so that
$$p_+\circ p_- = u\circ\varepsilon\circ p_- = \kappa_-(A)\cdot (u\circ\varepsilon)\,.$$
This is the first equality in Equation \eqref{eq:Krizbivalentintegration}. The second is derived similarly.

The two equalities in Equation \eqref{eq:Kriztrivalentintegration} are obtained via an analogous argument.
For instance, we have thanks to totality:
$$
\begin{tikzpicture}[anchorbase, scale=0.5]
\draw[usual] (-1,-1) -- (0,0)node[pos = 0.5, sloped]{\small $<$};
\draw[usual] (1,-1) -- (0,0)node[pos = 0.5, sloped]{\small $>$};
\draw[usual] (0,1) -- (0,0);
\end{tikzpicture}
=
\begin{tikzpicture}[anchorbase, scale=0.5]
\draw[usual] (-1,-1) -- (0,0)node[pos = 0.5, sloped]{\small $<$};
\draw[usual] (1,-1) -- (0,0)node[pos = 0.5, sloped]{\small $>$};
\draw[usual] (0,1) -- (0,0)node[pos = 0.5, sloped]{\small $<$};
\end{tikzpicture}
+
\begin{tikzpicture}[anchorbase, scale=0.5]
\draw[usual] (-1,-1) -- (0,0)node[pos = 0.5, sloped]{\small $<$};
\draw[usual] (1,-1) -- (0,0)node[pos = 0.5, sloped]{\small $>$};
\draw[usual] (0,1) -- (0,0)node[pos = 0.5, sloped]{\small $>$};
\end{tikzpicture}
-
\begin{tikzpicture}[anchorbase, scale=0.5]
\draw[usual] (-1,-1) -- (0,0)node[pos = 0.5, sloped]{\small $<$};
\draw[usual] (1,-1) -- (0,0)node[pos = 0.5, sloped]{\small $>$};
\draw[usual] (0,0) -- (0,0.5);
\Int{0}{0.7};
\draw[usual] (0,1.7) -- (0,2.1);
\Int{0}{1.5};
\end{tikzpicture}
=
\begin{tikzpicture}[anchorbase, scale=0.5]
\draw[usual] (-1,-1) -- (0,0)node[pos = 0.5, sloped]{\small $<$};
\draw[usual] (1,-1) -- (0,0)node[pos = 0.5, sloped]{\small $>$};
\draw[usual] (0,1) -- (0,0)node[pos = 0.5, sloped]{\small $<$};
\end{tikzpicture}
+
\begin{tikzpicture}[anchorbase, scale=0.5]
\draw[usual] (-1,-1) -- (0,0)node[pos = 0.5, sloped]{\small $<$};
\draw[usual] (1,-1) -- (0,0)node[pos = 0.5, sloped]{\small $>$};
\draw[usual] (0,1) -- (0,0);
\end{tikzpicture}
-
\kappa_-(A)\cdot
\begin{tikzpicture}[anchorbase, scale=0.5]
\draw[usual] (-1,-1) -- (-0.5,-0.5);
\draw[usual] (1,-1) -- (0.5,-0.5);
\draw[usual] (0,1) -- (0,0.5);
\Int{0}{0.3};
\Int{0.4}{-0.4};
\Int{-0.4}{-0.4};
\end{tikzpicture}\,.
$$
The second equality uses Remark \ref{rem:subalgebraconsequence} on the second term and Equation \eqref{eq:Krizbivalentintegration} on the third. The desired equality follows immediately.
\end{proof}

\subsection{Comparison}

We now compare Delannic algebras and Kriz algebras.

\begin{Theorem}\label{thm:comparison}
Let $\mathcal{C}$ be a monoidal $R$-linear category whose $\mathrm{Hom}$-spaces are free $R$-modules.
There is a bijective correspondence between Delannic algebras of type $i$ in $\mathcal{C}$ and Kriz algebras of type $i$ in $\mathcal{C}$.
\end{Theorem}

We begin by recording some technical identities (generalizing \cite[Equations (4.26) and (4.27)]{Kriz:quantum}), that will be relevant in our subsequent discussion.

\begin{Lemma}
Let $A$ be a Kriz algebra (of any type). We have equalities:
\begin{equation}\label{eq:digonbegone}
\begin{tikzpicture}[anchorbase, scale=0.5]
\draw[usual] (0,-0.7) -- (0,0);
\draw[usual] (0,0) arc(270:90:0.7) node[midway, sloped]{\small $>$};
\draw[usual] (0,1.4) arc(90:-90:0.7) node[midway, sloped]{\small $<$};
\draw[usual] (0,1.4) -- (0,2.1);
\end{tikzpicture}
=
\begin{tikzpicture}[anchorbase, scale=0.5]
\draw[usual] (0,-0.7) -- (0,0);
\draw[usual] (0,0) -- (0,1.4) node[midway, sloped]{\small $>$};
\draw[usual] (0,1.4) -- (0,2.1);
\end{tikzpicture}\,,
\quad\quad
\begin{tikzpicture}[anchorbase, scale=0.5]
\draw[usual] (0,-0.7) -- (0,0);
\draw[usual] (0,0) arc(270:90:0.7) node[midway, sloped]{\small $>$};
\draw[usual] (0,1.4) arc(90:-90:0.7) node[midway, sloped]{\small $>$};
\draw[usual] (0,1.4) -- (0,2.1);
\end{tikzpicture}
=\ 
\begin{tikzpicture}[anchorbase, scale=0.5]
\draw[usual] (0,-0.7) -- (0,0);
\draw[usual] (0,0) -- (0,1.4);
\draw[usual] (0,1.4) -- (0,2.1);
\end{tikzpicture}\,,
\end{equation}
\begin{equation}\label{eq:trianglebegone}
\begin{tikzpicture}[anchorbase, scale=0.8]
\draw[usual] (0.5,1.7) -- (0,1) node[pos = 0.5, sloped]{\small $>$};
\draw[usual] (0.5,1.7) -- (1,1) node[pos = 0.5, sloped]{\small $>$};
\draw[usual] (0,1) -- (1,1) node[pos = 0.5, sloped]{\small $<$};
\draw[usual] (0.5,1.7) -- (0.5,2.2);
\draw[usual] (-0.3,0.7) -- (0,1);
\draw[usual] (1.3,0.7) -- (1,1);
\end{tikzpicture}
=\begin{tikzpicture}[anchorbase, scale=0.8]
\draw[usual] (0.5,1) -- (-0.2,0.3);
\draw[usual] (0.5,1) -- (1.2,0.3);
\draw[usual] (0.5,1) -- (0.5,1.7);
\end{tikzpicture}\,,
\quad\quad
\begin{tikzpicture}[anchorbase, scale=0.8]
\draw[usual] (0.5,1.7) -- (0,1) node[pos = 0.5, sloped]{\small $>$};
\draw[usual] (0.5,1.7) -- (1,1) node[pos = 0.5, sloped]{\small $>$};
\draw[usual] (0,1) -- (1,1) node[pos = 0.5, sloped]{\small $>$};
\draw[usual] (0.5,1.7) -- (0.5,2.2);
\draw[usual] (-0.3,0.7) -- (0,1);
\draw[usual] (1.3,0.7) -- (1,1);
\end{tikzpicture}
=
\begin{tikzpicture}[anchorbase, scale=0.8]
\draw[usual] (0.5,1) -- (-0.2,0.3) node[pos = 0.5, sloped]{\small $>$};
\draw[usual] (0.5,1) -- (1.2,0.3) node[pos = 0.5, sloped]{\small $>$};
\draw[usual] (0.5,1) -- (0.5,1.7);
\end{tikzpicture}\,.
\end{equation}
\end{Lemma}
\begin{proof}
We begin by considering the first equality in Equation \eqref{eq:digonbegone}.
Thanks to Remark \ref{rem:subalgebraconsequence}, we have the first equality below:
$$
\begin{tikzpicture}[anchorbase, scale=0.5]
\draw[usual] (0,-0.7) -- (0,0);
\draw[usual] (0,0) arc(270:90:0.7) node[midway, sloped]{\small $>$};
\draw[usual] (0,1.4) arc(90:-90:0.7) node[midway, sloped]{\small $<$};
\draw[usual] (0,1.4) -- (0,2.1);
\end{tikzpicture}
=
\begin{tikzpicture}[anchorbase, scale=0.5]
\draw[usual] (0,-1) -- (0,0) node[midway, sloped]{\small $>$};
\draw[usual] (0,0) arc(270:90:0.7) node[midway, sloped]{\small $>$};
\draw[usual] (0,1.4) arc(90:-90:0.7) node[midway, sloped]{\small $<$};
\draw[usual] (0,1.4) -- (0,2.4) node[midway, sloped]{\small $>$};
\end{tikzpicture}
=
\begin{tikzpicture}[anchorbase, scale=0.5]
\draw[usual] (0,-1) -- (0,0) node[midway, sloped]{\small $>$};
\draw[usual] (0,0) -- (0,1.4) node[midway, sloped]{\small $>$};
\draw[usual] (0,1.4) -- (0,2.4) node[midway, sloped]{\small $>$};
\end{tikzpicture}
-
\begin{tikzpicture}[anchorbase, scale=0.5]
\draw[usual] (0,-1) -- (0,0) node[midway, sloped]{\small $>$};
\draw[usual] (0,0) arc(270:90:0.7) node[midway, sloped]{\small $>$};
\draw[usual] (0,1.4) arc(90:-90:0.7) node[midway, sloped]{\small $>$};
\draw[usual] (0,1.4) -- (0,2.4) node[midway, sloped]{\small $>$};
\end{tikzpicture}
+
\begin{tikzpicture}[anchorbase, scale=0.5]
\draw[usual] (-1,0.7) arc(0:360:0.7) node[midway, sloped]{\small $<$};
\draw[usual] (-1,0.7) -- (0,0.7);
\draw[usual] (0,-1) -- (0,0) node[midway, sloped]{\small $>$};
\draw[usual] (0,0) -- (0,1.4);
\draw[usual] (0,1.4) -- (0,2.4) node[midway, sloped]{\small $>$};
\end{tikzpicture}
=
\begin{tikzpicture}[anchorbase, scale=0.5]
\draw[usual] (0,-1) -- (0,0) node[midway, sloped]{\small $>$};
\draw[usual] (0,0) -- (0,1.4) node[midway, sloped]{\small $>$};
\draw[usual] (0,1.4) -- (0,2.4) node[midway, sloped]{\small $>$};
\end{tikzpicture}
-
\begin{tikzpicture}[anchorbase, scale=0.5]
\draw[usual] (0,-1) -- (0,0) node[midway, sloped]{\small $>$};
\draw[usual] (0,0) arc(270:90:0.7) node[midway, sloped]{\small $>$};
\draw[usual] (0,1.4) arc(90:-90:0.7) node[midway, sloped]{\small $>$};
\draw[usual] (0,1.4) -- (0,2.4) node[midway, sloped]{\small $>$};
\end{tikzpicture}
+
\begin{tikzpicture}[anchorbase, scale=0.5]
\draw[usual] (0,-1) -- (0,0) node[midway, sloped]{\small $>$};
\draw[usual] (0,0) -- (0,1.4);
\draw[usual] (0,1.4) -- (0,2.4) node[midway, sloped]{\small $>$};
\end{tikzpicture}\,.
$$
The second equality follows from totality and applying an I=H relation to the right curved strand, and the third is simply Equation \eqref{eq:Krizlollipop}.
But, using totality on the left curved strand, we have:
$$
\begin{tikzpicture}[anchorbase, scale=0.5]
\draw[usual] (0,-1) -- (0,0) node[midway, sloped]{\small $>$};
\draw[usual] (0,0) arc(270:90:0.7) node[midway, sloped]{\small $>$};
\draw[usual] (0,1.4) arc(90:-90:0.7) node[midway, sloped]{\small $>$};
\draw[usual] (0,1.4) -- (0,2.4) node[midway, sloped]{\small $>$};
\end{tikzpicture}
=
\begin{tikzpicture}[anchorbase, scale=0.5]
\draw[usual] (0,-1) -- (0,0) node[midway, sloped]{\small $>$};
\draw[usual] (0,0) arc(270:90:0.7);
\draw[usual] (0,1.4) arc(90:-90:0.7) node[midway, sloped]{\small $>$};
\draw[usual] (0,1.4) -- (0,2.4) node[midway, sloped]{\small $>$};
\end{tikzpicture}
-
\begin{tikzpicture}[anchorbase, scale=0.5]
\draw[usual] (0,-1) -- (0,0) node[midway, sloped]{\small $>$};
\draw[usual] (0,0) arc(270:90:0.7) node[midway, sloped]{\small $<$};
\draw[usual] (0,1.4) arc(90:-90:0.7) node[midway, sloped]{\small $>$};
\draw[usual] (0,1.4) -- (0,2.4) node[midway, sloped]{\small $>$};
\end{tikzpicture}
+
\begin{tikzpicture}[anchorbase, scale=0.5]
\draw[usual] (0,-1) -- (0,0) node[midway, sloped]{\small $>$};
\draw[usual]  (0,0) -- (0,1.4) node[midway, sloped]{\small $<$};
\draw[usual] (0,1.4) -- (0,2.4) node[midway, sloped]{\small $>$};
\end{tikzpicture}
=
\begin{tikzpicture}[anchorbase, scale=0.5]
\draw[usual] (0,-1) -- (0,0) node[midway, sloped]{\small $>$};
\draw[usual] (0,0) arc(270:90:0.7);
\draw[usual] (0,1.4) arc(90:-90:0.7) node[midway, sloped]{\small $>$};
\draw[usual] (0,1.4) -- (0,2.4) node[midway, sloped]{\small $>$};
\end{tikzpicture}
-
\kappa_-(A)\cdot
\begin{tikzpicture}[anchorbase, scale=0.5]
\draw[usual] (0,-0.5) -- (0,0);
\draw[usual] (0,1) -- (0,2.5) node[midway, sloped]{\small $>$};
\Int{0}{0};
\Int{0}{1};
\end{tikzpicture}
+
\kappa_-(A)\cdot
\begin{tikzpicture}[anchorbase, scale=0.5]
\draw[usual] (0,-0.5) -- (0,0);
\draw[usual] (0,1) -- (0,2.5) node[midway, sloped]{\small $>$};
\Int{0}{0};
\Int{0}{1};
\end{tikzpicture}
=
\begin{tikzpicture}[anchorbase, scale=0.5]
\draw[usual] (1,0.7) arc(180:-180:0.7) node[midway, sloped]{\small $>$};
\draw[usual] (1,0.7) -- (0,0.7);
\draw[usual] (0,-1) -- (0,0) node[midway, sloped]{\small $>$};
\draw[usual] (0,0) -- (0,1.4);
\draw[usual] (0,1.4) -- (0,2.4) node[midway, sloped]{\small $>$};
\end{tikzpicture}
=
\begin{tikzpicture}[anchorbase, scale=0.5]
\draw[usual] (0,-1) -- (0,0) node[midway, sloped]{\small $>$};
\draw[usual] (0,0) -- (0,1.4);
\draw[usual] (0,1.4) -- (0,2.4) node[midway, sloped]{\small $>$};
\end{tikzpicture}\,.
$$
The second equality uses Equation \eqref{eq:Kriztrivalentintegration} on the second term and Equation \eqref{eq:Krizbivalentintegration} on the third term.
The third equality is an I=H relation, and the last is Equation \eqref{eq:Krizlollipop}.
This establishes the first equality in \eqref{eq:digonbegone}.
The second equality is then a consequence of totality and the equality just obtained:
$$
\begin{tikzpicture}[anchorbase, scale=0.5]
\draw[usual] (0,-1) -- (0,0);
\draw[usual] (0,0) arc(270:90:0.7) node[midway, sloped]{\small $>$};
\draw[usual] (0,1.4) arc(90:-90:0.7) node[midway, sloped]{\small $>$};
\draw[usual] (0,1.4) -- (0,2.4);
\end{tikzpicture}
=
\begin{tikzpicture}[anchorbase, scale=0.5]
\draw[usual] (0,-1) -- (0,0);
\draw[usual] (0,0) arc(270:90:0.7) node[midway, sloped]{\small $>$};
\draw[usual] (0,1.4) arc(90:-90:0.7);
\draw[usual] (0,1.4) -- (0,2.4);
\end{tikzpicture}
-
\begin{tikzpicture}[anchorbase, scale=0.5]
\draw[usual] (0,-1) -- (0,0);
\draw[usual] (0,0) arc(270:90:0.7) node[midway, sloped]{\small $>$};
\draw[usual] (0,1.4) arc(90:-90:0.7) node[midway, sloped]{\small $<$};
\draw[usual] (0,1.4) -- (0,2.4);
\end{tikzpicture}
+
\begin{tikzpicture}[anchorbase, scale=0.5]
\draw[usual] (0,-1) -- (0,0);
\draw[usual]  (0,0) -- (0,1.4) node[midway, sloped]{\small $>$};
\draw[usual] (0,1.4) -- (0,2.4);
\end{tikzpicture}
=
\begin{tikzpicture}[anchorbase, scale=0.5]
\draw[usual] (-1,0.7) arc(0:360:0.7) node[midway, sloped]{\small $<$};
\draw[usual] (-1,0.7) -- (0,0.7);
\draw[usual] (0,-1) -- (0,0);
\draw[usual] (0,0) -- (0,1.4);
\draw[usual] (0,1.4) -- (0,2.4);
\end{tikzpicture}
\ 
=
\ 
\begin{tikzpicture}[anchorbase, scale=0.5]
\draw[usual] (0,-1) -- (0,0);
\draw[usual] (0,0) -- (0,1.4);
\draw[usual] (0,1.4) -- (0,2.4);
\end{tikzpicture}
\ .
$$

In order to establish the second equality in Equation \eqref{eq:trianglebegone}, observe that, thanks to Remark \ref{rem:subalgebraconsequence} and totality, we have:
\begin{equation}\label{eq:triangletechnical}
\begin{tikzpicture}[anchorbase, scale=0.8]
\draw[usual] (0.5,1.7) -- (0,1) node[pos = 0.5, sloped]{\small $>$};
\draw[usual] (0.5,1.7) -- (1,1) node[pos = 0.5, sloped]{\small $>$};
\draw[usual] (0,1) -- (1,1) node[pos = 0.5, sloped]{\small $>$};
\draw[usual] (0.5,1.7) -- (0.5,2.2);
\draw[usual] (-0.3,0.7) -- (0,1);
\draw[usual] (1.3,0.7) -- (1,1);
\end{tikzpicture}
=
\begin{tikzpicture}[anchorbase, scale=0.8]
\draw[usual] (0.5,1.7) -- (0,1) node[pos = 0.5, sloped]{\small $>$};
\draw[usual] (0.5,1.7) -- (1,1) node[pos = 0.5, sloped]{\small $>$};
\draw[usual] (0,1) -- (1,1) node[pos = 0.5, sloped]{\small $>$};
\draw[usual] (0.5,1.7) -- (0.5,2.2);
\draw[usual] (-0.3,0.7) -- (0,1) node[pos = 0.5, sloped]{\small $>$};
\draw[usual] (1.3,0.7) -- (1,1) node[pos = 0.5, sloped]{\small $>$};
\end{tikzpicture}
=
\begin{tikzpicture}[anchorbase, scale=0.8]
\draw[usual] (0.5,1.7) -- (0,1) node[pos = 0.5, sloped]{\small $>$};
\draw[usual] (0.5,1.7) -- (1,1) node[pos = 0.5, sloped]{\small $>$};
\draw[usual] (0,1) -- (1,1) node[pos = 0.5, sloped]{\small $>$};
\draw[usual] (0.5,1.7) -- (0.5,2.2) node[pos = 0.5, sloped]{\small $>$};
\draw[usual] (-0.3,0.7) -- (0,1) node[pos = 0.5, sloped]{\small $>$};
\draw[usual] (1.3,0.7) -- (1,1) node[pos = 0.5, sloped]{\small $>$};
\end{tikzpicture}
+
\begin{tikzpicture}[anchorbase, scale=0.8]
\draw[usual] (0.5,1.7) -- (0,1) node[pos = 0.5, sloped]{\small $>$};
\draw[usual] (0.5,1.7) -- (1,1) node[pos = 0.5, sloped]{\small $>$};
\draw[usual] (0,1) -- (1,1) node[pos = 0.5, sloped]{\small $>$};
\draw[usual] (0.5,1.7) -- (0.5,2.2) node[midway, sloped]{\small $<$};
\draw[usual] (-0.3,0.7) -- (0,1) node[pos = 0.5, sloped]{\small $>$};
\draw[usual] (1.3,0.7) -- (1,1) node[pos = 0.5, sloped]{\small $>$};
\end{tikzpicture}
-
\begin{tikzpicture}[anchorbase, scale=0.8]
\draw[usual] (0.5,1.7) -- (0,1) node[pos = 0.5, sloped]{\small $>$};
\draw[usual] (0.5,1.7) -- (1,1) node[pos = 0.5, sloped]{\small $>$};
\draw[usual] (0,1) -- (1,1) node[pos = 0.5, sloped]{\small $>$};
\draw[usual] (-0.3,0.7) -- (0,1) node[pos = 0.5, sloped]{\small $>$};
\draw[usual] (1.3,0.7) -- (1,1) node[pos = 0.5, sloped]{\small $>$};
\draw[usual] (0.5,1.7) -- (0.5,1.9);
\smallInt{0.5}{2};
\draw[usual] (0.5,2.5) -- (0.5,2.8);
\smallInt{0.5}{2.4};
\end{tikzpicture}\,.
\end{equation}
But, after having applied Remark \ref{rem:subalgebraconsequence} judiciously, we find, using an I=H relation, that the first term on the right-hand side of Equation \eqref{eq:triangletechnical} is given by:
$$
\begin{tikzpicture}[anchorbase, scale=0.8]
\draw[usual] (0.5,1.7) -- (0,1) node[pos = 0.5, sloped]{\small $>$};
\draw[usual] (0.5,1.7) -- (1,1) node[pos = 0.5, sloped]{\small $>$};
\draw[usual] (0,1) -- (1,1) node[pos = 0.5, sloped]{\small $>$};
\draw[usual] (0.5,1.7) -- (0.5,2.2) node[pos = 0.5, sloped]{\small $>$};
\draw[usual] (-0.3,0.7) -- (0,1) node[pos = 0.5, sloped]{\small $>$};
\draw[usual] (1.3,0.7) -- (1,1) node[pos = 0.5, sloped]{\small $>$};
\end{tikzpicture}
=
\begin{tikzpicture}[anchorbase, scale=0.8]
\draw[usual] (0.5,1.7) -- (0,1);
\draw[usual] (0.5,1.7) -- (1,1) node[pos = 0.5, sloped]{\small $>$};
\draw[usual] (0,1) -- (1,1) node[pos = 0.5, sloped]{\small $>$};
\draw[usual] (0.5,1.7) -- (0.5,2.2) node[pos = 0.5, sloped]{\small $>$};
\draw[usual] (-0.3,0.7) -- (0,1) node[pos = 0.5, sloped]{\small $>$};
\draw[usual] (1.3,0.7) -- (1,1) node[pos = 0.5, sloped]{\small $>$};
\end{tikzpicture}
=
\begin{tikzpicture}[anchorbase, scale=0.8]
\draw[usual] (0.5,1) -- (-0.2,0.3) node[pos = 0.5, sloped]{\small $>$};
\draw[usual] (0.5,1) -- (0.8,0.7);
\draw[usual] (0.8,0.7) arc(135:-45:0.4) node[pos = 0.5, sloped]{\small $>$};
\draw[usual] (0.8,0.7) arc(-225:-45:0.4) node[pos = 0.5, sloped]{\small $>$};
\draw[usual] (1.4,0.2) -- (1.8,-0.2)  node[pos = 0.5, sloped]{\small $>$};
\draw[usual] (0.5,1) -- (0.5,1.7) node[pos = 0.5, sloped]{\small $>$};
\end{tikzpicture}
=
\begin{tikzpicture}[anchorbase, scale=0.8]
\draw[usual] (0.5,1) -- (-0.2,0.3) node[pos = 0.5, sloped]{\small $>$};
\draw[usual] (0.5,1) -- (1.2,0.3) node[pos = 0.5, sloped]{\small $>$};
\draw[usual] (0.5,1) -- (0.5,1.7) node[pos = 0.5, sloped]{\small $>$};
\end{tikzpicture}\,.
$$
A similar analysis can be used to identify the second term on the right-hand side of Equation \eqref{eq:triangletechnical} as follows:
$$
\begin{tikzpicture}[anchorbase, scale=0.8]
\draw[usual] (0.5,1.7) -- (0,1) node[pos = 0.5, sloped]{\small $>$};
\draw[usual] (0.5,1.7) -- (1,1) node[pos = 0.5, sloped]{\small $>$};
\draw[usual] (0,1) -- (1,1) node[pos = 0.5, sloped]{\small $>$};
\draw[usual] (0.5,1.7) -- (0.5,2.2) node[midway, sloped]{\small $<$};
\draw[usual] (-0.3,0.7) -- (0,1) node[pos = 0.5, sloped]{\small $>$};
\draw[usual] (1.3,0.7) -- (1,1) node[pos = 0.5, sloped]{\small $>$};
\end{tikzpicture}
=
\begin{tikzpicture}[anchorbase, scale=0.8]
\draw[usual] (0.5,1) -- (-0.2,0.3) node[pos = 0.5, sloped]{\small $>$};
\draw[usual] (0.5,1) -- (1.2,0.3) node[pos = 0.5, sloped]{\small $>$};
\draw[usual] (0.5,1) -- (0.5,1.7) node[pos = 0.5, sloped]{\small $<$};
\end{tikzpicture}\,.
$$
As for the third term in Equation \eqref{eq:triangletechnical}, it reduces to a bigone that can then be evaluated using Equation \eqref{eq:digonbegone}.
Putting these observations together, we find:
$$
\begin{tikzpicture}[anchorbase, scale=0.8]
\draw[usual] (0.5,1.7) -- (0,1) node[pos = 0.5, sloped]{\small $>$};
\draw[usual] (0.5,1.7) -- (1,1) node[pos = 0.5, sloped]{\small $>$};
\draw[usual] (0,1) -- (1,1) node[pos = 0.5, sloped]{\small $>$};
\draw[usual] (0.5,1.7) -- (0.5,2.2);
\draw[usual] (-0.3,0.7) -- (0,1);
\draw[usual] (1.3,0.7) -- (1,1);
\end{tikzpicture}
=
\begin{tikzpicture}[anchorbase, scale=0.8]
\draw[usual] (0.5,1) -- (-0.2,0.3) node[pos = 0.5, sloped]{\small $>$};
\draw[usual] (0.5,1) -- (1.2,0.3) node[pos = 0.5, sloped]{\small $>$};
\draw[usual] (0.5,1) -- (0.5,1.7) node[pos = 0.5, sloped]{\small $>$};
\end{tikzpicture}
+
\begin{tikzpicture}[anchorbase, scale=0.8]
\draw[usual] (0.5,1) -- (-0.2,0.3) node[pos = 0.5, sloped]{\small $>$};
\draw[usual] (0.5,1) -- (1.2,0.3) node[pos = 0.5, sloped]{\small $>$};
\draw[usual] (0.5,1) -- (0.5,1.7) node[pos = 0.5, sloped]{\small $<$};
\end{tikzpicture}
-
\begin{tikzpicture}[anchorbase, scale=0.5]
\draw[usual] (0,1) arc(180:0:1) node[midway, sloped]{\small $>$};
\draw[usual] (1,3) -- (1,3.5);
\Int{1}{3};
\end{tikzpicture}
=\begin{tikzpicture}[anchorbase, scale=0.8]
\draw[usual] (0.5,1) -- (-0.2,0.3) node[pos = 0.5, sloped]{\small $>$};
\draw[usual] (0.5,1) -- (1.2,0.3) node[pos = 0.5, sloped]{\small $>$};
\draw[usual] (0.5,1) -- (0.5,1.7);
\end{tikzpicture}\,.
$$
The first equality in Equation \eqref{eq:trianglebegone} then follows from totality and the second equality in Equation \eqref{eq:digonbegone}.
\end{proof}

\begin{proof}[Proof of Theorem \ref{thm:comparison}]
Let $A$ be a Kriz algebra of type $i$ in $\mathcal{C}$.
We set $$\varphi_{\pm} := (u\circ\varepsilon) - p_{\mp} = p_{\pm} - \mathrm{id}_A\,.$$
We have to check that this endows $A$ with an order.
Totality and anti-symmetry follow immediately from the definitions.
The subalgebra and orthogonality properties hold thanks to Equation \eqref{eq:digonbegone}.
Transitivity follows by unpacking the definitions and applying the second equality in Equation \ref{eq:trianglebegone}.
Finally, that $A$ equipped together with this ordered structure is Delannic of type $i$ follows from Equation \eqref{eq:measureR}.
Namely, we have $\gamma_{\pm}(A) = \kappa_{\pm}(A) -1$.

The other direction will require a little more work.
Let $D$ be a Delannic algebra of type $i$ in $\mathcal{C}$.
We now set $$p_{\pm} := (u\circ\varepsilon) - \varphi_{\mp} = \varphi_{\pm} + \mathrm{id}_A\,.$$
Symmetry and totality for $D$ equipped with the endomorphisms $p_{\pm}$ are straightforward. Idempotency of $p_{\pm}$ follows easily from Equation \eqref{eq:KEYidempotency}.
The equalities in Equation \eqref{eq:measureR} hold by inspection.

We now turn our attention towards Equation \eqref{eq:Krizsubalgebra}, the subalgebra property of a Kriz algebra.
As a preliminary observation, note that, as a consequence of totality and Equation \eqref{eq:KEYidempotency}, we have
$$\varphi_{\pm}\circ\varphi_{\mp} = \gamma_{\mp}(D)\cdot(u\circ\varepsilon)\,.$$
Also note that
\begin{align*}
\begin{tikzpicture}[anchorbase, scale=0.5]
\draw[usual, dotted] (-1,-1) -- (0,0)node[pos = 0.5, sloped]{\small $>$};
\draw[usual, dotted] (1,-1) -- (0,0)node[pos = 0.5, sloped]{\small $<$};
\draw[usual, dotted] (0,1) -- (0,0)node[pos = 0.5, sloped]{\small $>$};
\end{tikzpicture}
&=
\begin{tikzpicture}[anchorbase, scale=0.8]
\draw[usual, dotted] (0.5,1.7) -- (0,1) node[pos = 0.5, sloped]{\small $>$};
\draw[usual, dotted] (0.5,1.7) -- (1,1) node[pos = 0.5, sloped]{\small $<$};
\draw[usual, dotted] (0,1) -- (1,1) node[pos = 0.5, sloped]{\small $<$};
\draw[usual,dotted] (0.5,1.7) -- (0.5,2.4)node[pos = 0.5, sloped]{\small $<$};
\draw[usual] (-0.3,0.7) -- (0,1);
\draw[usual] (1.3,0.7) -- (1,1);
\end{tikzpicture}
+
\begin{tikzpicture}[anchorbase, scale=0.8]
\draw[usual, dotted] (0.5,1.7) -- (0,1) node[pos = 0.5, sloped]{\small $>$};
\draw[usual, dotted] (0.5,1.7) -- (1,1) node[pos = 0.5, sloped]{\small $<$};
\draw[usual, dotted] (0,1) -- (1,1) node[pos = 0.5, sloped]{\small $>$};
\draw[usual,dotted] (0.5,1.7) -- (0.5,2.4)node[pos = 0.5, sloped]{\small $<$};
\draw[usual] (-0.3,0.7) -- (0,1);
\draw[usual] (1.3,0.7) -- (1,1);
\end{tikzpicture}
+
\begin{tikzpicture}[anchorbase, scale=0.8]
\draw[usual, dotted] (0.5,1.7) -- (0,1) node[pos = 0.5, sloped]{\small $>$};
\draw[usual, dotted] (0.5,1.7) -- (1,1) node[pos = 0.5, sloped]{\small $<$};
\draw[usual] (0,1) -- (1,1);
\draw[usual,dotted] (0.5,1.7) -- (0.5,2.4)node[pos = 0.5, sloped]{\small $<$};
\draw[usual] (-0.3,0.7) -- (0,1);
\draw[usual] (1.3,0.7) -- (1,1);
\end{tikzpicture}
\\
&=
\begin{tikzpicture}[anchorbase, scale=0.8]
\draw[usual, dotted] (0.5,1.7) -- (0,1) node[pos = 0.5, sloped]{\small $>$};
\draw[usual, dotted] (0,1) -- (1,1) node[pos = 0.5, sloped]{\small $<$};
\draw[usual,dotted] (0.5,1.7) -- (0.5,2.4)node[pos = 0.5, sloped]{\small $<$};
\draw[usual] (-0.3,0.7) -- (0,1);
\draw[usual] (1.3,0.7) -- (1,1);
\end{tikzpicture}
+
\begin{tikzpicture}[anchorbase, scale=0.8]
\draw[usual, dotted] (0.5,1.7) -- (1,1) node[pos = 0.5, sloped]{\small $<$};
\draw[usual, dotted] (0,1) -- (1,1) node[pos = 0.5, sloped]{\small $>$};
\draw[usual,dotted] (0.5,1.7) -- (0.5,2.4)node[pos = 0.5, sloped]{\small $<$};
\draw[usual] (-0.3,0.7) -- (0,1);
\draw[usual] (1.3,0.7) -- (1,1);
\end{tikzpicture}
+
\begin{tikzpicture}[anchorbase, scale=0.5]
\draw[usual] (-1,-1) -- (0,0);
\draw[usual] (1,-1) -- (0,0);
\draw[usual, dotted] (0,0) -- (0,1)node[pos = 0.5, sloped]{\small $>$};
\draw[usual, dotted] (0,2) -- (0,1)node[pos = 0.5, sloped]{\small $>$};
\end{tikzpicture}
=
\gamma_{+}(D)\cdot
\begin{tikzpicture}[anchorbase, scale=0.5]
\draw[usual] (-1,-1) -- (-0.5,-0.5);
\draw[usual] (1,-1) -- (0.5,-0.5);
\draw[usual] (0,1) -- (0,0.5);
\Int{0}{0.3};
\Int{0.4}{-0.4};
\Int{-0.4}{-0.4};
\end{tikzpicture}
\,.
\end{align*}
Thanks to this last equality, we deduce
\begin{align}
\begin{tikzpicture}[anchorbase, scale=0.5]
\draw[usual, dotted] (-1,-1) -- (0,0)node[pos = 0.5, sloped]{\small $>$};
\draw[usual, dotted] (1,-1) -- (0,0)node[pos = 0.5, sloped]{\small $<$};
\draw[usual] (0,1) -- (0,0);
\end{tikzpicture}
&=
\begin{tikzpicture}[anchorbase, scale=0.5]
\draw[usual,dotted] (-1,-1) -- (0,0)node[pos = 0.5, sloped]{\small $>$};
\draw[usual,dotted] (1,-1) -- (0,0)node[pos = 0.5, sloped]{\small $<$};
\draw[usual] (0,0) -- (0,0.5);
\Int{0}{0.7};
\draw[usual] (0,1.7) -- (0,2.1);
\Int{0}{1.5};
\end{tikzpicture}
-
\begin{tikzpicture}[anchorbase, scale=0.5]
\draw[usual, dotted] (-1,-1) -- (0,0)node[pos = 0.5, sloped]{\small $>$};
\draw[usual, dotted] (1,-1) -- (0,0)node[pos = 0.5, sloped]{\small $<$};
\draw[usual, dotted] (0,1) -- (0,0)node[pos = 0.5, sloped]{\small $>$};
\end{tikzpicture}
-
\begin{tikzpicture}[anchorbase, scale=0.5]
\draw[usual, dotted] (-1,-1) -- (0,0)node[pos = 0.5, sloped]{\small $>$};
\draw[usual, dotted] (1,-1) -- (0,0)node[pos = 0.5, sloped]{\small $<$};
\draw[usual, dotted] (0,1) -- (0,0)node[pos = 0.5, sloped]{\small $<$};
\end{tikzpicture}\notag\\
&=
\gamma_{+}(D)\cdot
\begin{tikzpicture}[anchorbase, scale=0.5]
\draw[usual] (-1,-1) -- (-0.5,-0.5);
\draw[usual] (1,-1) -- (0.5,-0.5);
\draw[usual] (0,1) -- (0,0.5);
\Int{0}{0.3};
\Int{0.4}{-0.4};
\Int{-0.4}{-0.4};
\end{tikzpicture}
-
\gamma_{+}(D)\cdot
\begin{tikzpicture}[anchorbase, scale=0.5]
\draw[usual] (-1,-1) -- (-0.5,-0.5);
\draw[usual] (1,-1) -- (0.5,-0.5);
\draw[usual] (0,1) -- (0,0.5);
\Int{0}{0.3};
\Int{0.4}{-0.4};
\Int{-0.4}{-0.4};
\end{tikzpicture}
-
\begin{tikzpicture}[anchorbase, scale=0.5]
\draw[usual, dotted] (-1,-1) -- (0,0)node[pos = 0.5, sloped]{\small $>$};
\draw[usual, dotted] (1,-1) -- (0,0)node[pos = 0.5, sloped]{\small $<$};
\draw[usual, dotted] (0,1) -- (0,0)node[pos = 0.5, sloped]{\small $<$};
\end{tikzpicture}
=
-
\begin{tikzpicture}[anchorbase, scale=0.5]
\draw[usual, dotted] (-1,-1) -- (0,0)node[pos = 0.5, sloped]{\small $>$};
\draw[usual, dotted] (1,-1) -- (0,0)node[pos = 0.5, sloped]{\small $<$};
\draw[usual, dotted] (0,1) -- (0,0)node[pos = 0.5, sloped]{\small $<$};
\end{tikzpicture}\,.
\end{align}
Let us now unpack the left hand-side of Equation \eqref{eq:Krizsubalgebra} using $p_{\pm} := (u\circ\varepsilon) - \varphi_{\mp}$. We find:
\begin{equation}\label{eq:subalgebratechnical}
\begin{tikzpicture}[anchorbase, scale=0.5]
\draw[usual] (-1,-1) -- (0,0)node[pos = 0.5, sloped]{\small $<$};
\draw[usual] (1,-1) -- (0,0)node[pos = 0.5, sloped]{\small $>$};
\draw[usual] (0,1) -- (0,0);
\end{tikzpicture}
=
\begin{tikzpicture}[anchorbase, scale=0.5]
\draw[usual] (-1,-1) -- (-0.5,-0.5);
\draw[usual] (1,-1) -- (0.5,-0.5);
\draw[usual] (0,1) -- (0,0.5);
\Int{0}{0.3};
\Int{0.4}{-0.4};
\Int{-0.4}{-0.4};
\end{tikzpicture}
-
\begin{tikzpicture}[anchorbase, scale=0.5]
\draw[usual] (1,-1) -- (0.5,-0.5);
\Int{0.4}{-0.4};
\draw[usual,dotted] (0,1) to[out=-90, in=60]node[pos = 0.5, sloped]{\small $>$} (-1,-1);
\end{tikzpicture}
-
\begin{tikzpicture}[anchorbase, scale=0.5]
\draw[usual] (-1,-1) -- (-0.5,-0.5);
\Int{-0.4}{-0.4};
\draw[usual,dotted] (0,1) to[out=-90, in=120]node[pos = 0.5, sloped]{\small $<$} (1,-1);
\end{tikzpicture}
-
\begin{tikzpicture}[anchorbase, scale=0.5]
\draw[usual, dotted] (-1,-1) -- (0,0)node[pos = 0.5, sloped]{\small $>$};
\draw[usual, dotted] (1,-1) -- (0,0)node[pos = 0.5, sloped]{\small $<$};
\draw[usual, dotted] (0,1) -- (0,0)node[pos = 0.5, sloped]{\small $<$};
\end{tikzpicture}\,.
\end{equation}
Postcomposing with $\varphi_+$ gives the equality:
$$
\begin{tikzpicture}[anchorbase, scale=0.5]
\draw[usual] (-1,-1) -- (0,0)node[pos = 0.5, sloped]{\small $<$};
\draw[usual] (1,-1) -- (0,0)node[pos = 0.5, sloped]{\small $>$};
\draw[usual,dotted] (0,1) -- (0,0)node[pos = 0.5, sloped]{\small $<$};
\end{tikzpicture}
=
\gamma_-(D)\cdot
\begin{tikzpicture}[anchorbase, scale=0.5]
\draw[usual] (-1,-1) -- (-0.5,-0.5);
\draw[usual] (1,-1) -- (0.5,-0.5);
\draw[usual] (0,1) -- (0,0.5);
\Int{0}{0.3};
\Int{0.4}{-0.4};
\Int{-0.4}{-0.4};
\end{tikzpicture}
+
\begin{tikzpicture}[anchorbase, scale=0.5]
\draw[usual] (1,-1) -- (0.5,-0.5);
\Int{0.4}{-0.4};
\draw[usual,dotted] (0,1) to[out=-90, in=60]node[pos = 0.5, sloped]{\small $>$} (-1,-1);
\end{tikzpicture}
+
\begin{tikzpicture}[anchorbase, scale=0.5]
\draw[usual] (-1,-1) -- (-0.5,-0.5);
\Int{-0.4}{-0.4};
\draw[usual,dotted] (0,1) to[out=-90, in=120]node[pos = 0.5, sloped]{\small $<$} (1,-1);
\end{tikzpicture}
+
\begin{tikzpicture}[anchorbase, scale=0.5]
\draw[usual, dotted] (-1,-1) -- (0,0)node[pos = 0.5, sloped]{\small $>$};
\draw[usual, dotted] (1,-1) -- (0,0)node[pos = 0.5, sloped]{\small $<$};
\draw[usual, dotted] (0,1) -- (0,0)node[pos = 0.5, sloped]{\small $<$};
\end{tikzpicture}\,.
$$
Above we have used Equation \eqref{eq:KEYidempotency}.
Postcomposing Equation \eqref{eq:subalgebratechnical} with $u\circ\varepsilon$ yields:
$$
\begin{tikzpicture}[anchorbase, scale=0.5]
\draw[usual] (-1,-1) -- (0,0)node[pos = 0.5, sloped]{\small $>$};
\draw[usual] (1,-1) -- (0,0)node[pos = 0.5, sloped]{\small $<$};
\draw[usual] (0,0) -- (0,0.5);
\Int{0}{0.7};
\draw[usual] (0,1.7) -- (0,2.1);
\Int{0}{1.5};
\end{tikzpicture}
=\left(\mathrm{dim}(D) -2\gamma_+(D)-\gamma_+(D)^2\right)\cdot
\begin{tikzpicture}[anchorbase, scale=0.5]
\draw[usual] (-1,-1) -- (-0.5,-0.5);
\draw[usual] (1,-1) -- (0.5,-0.5);
\draw[usual] (0,1) -- (0,0.5);
\Int{0}{0.3};
\Int{0.4}{-0.4};
\Int{-0.4}{-0.4};
\end{tikzpicture}
=\left(\gamma_-(D)+1\right)\cdot
\begin{tikzpicture}[anchorbase, scale=0.5]
\draw[usual] (-1,-1) -- (-0.5,-0.5);
\draw[usual] (1,-1) -- (0.5,-0.5);
\draw[usual] (0,1) -- (0,0.5);
\Int{0}{0.3};
\Int{0.4}{-0.4};
\Int{-0.4}{-0.4};
\end{tikzpicture}\,.
$$
Putting the above equalities together, and thanks to Equation \eqref{eq:subalgebratechnical}, we obtain:
$$
\begin{tikzpicture}[anchorbase, scale=0.5]
\draw[usual] (-1,-1) -- (0,0)node[pos = 0.5, sloped]{\small $<$};
\draw[usual] (1,-1) -- (0,0)node[pos = 0.5, sloped]{\small $>$};
\draw[usual] (0,1) -- (0,0)node[pos = 0.5, sloped]{\small $>$};
\end{tikzpicture}
=
\begin{tikzpicture}[anchorbase, scale=0.5]
\draw[usual] (-1,-1) -- (0,0)node[pos = 0.5, sloped]{\small $>$};
\draw[usual] (1,-1) -- (0,0)node[pos = 0.5, sloped]{\small $<$};
\draw[usual] (0,0) -- (0,0.5);
\Int{0}{0.7};
\draw[usual] (0,1.7) -- (0,2.1);
\Int{0}{1.5};
\end{tikzpicture}
-
\begin{tikzpicture}[anchorbase, scale=0.5]
\draw[usual] (-1,-1) -- (0,0)node[pos = 0.5, sloped]{\small $<$};
\draw[usual] (1,-1) -- (0,0)node[pos = 0.5, sloped]{\small $>$};
\draw[usual,dotted] (0,1) -- (0,0)node[pos = 0.5, sloped]{\small $<$};
\end{tikzpicture}
=
\begin{tikzpicture}[anchorbase, scale=0.5]
\draw[usual] (-1,-1) -- (-0.5,-0.5);
\draw[usual] (1,-1) -- (0.5,-0.5);
\draw[usual] (0,1) -- (0,0.5);
\Int{0}{0.3};
\Int{0.4}{-0.4};
\Int{-0.4}{-0.4};
\end{tikzpicture}
-
\begin{tikzpicture}[anchorbase, scale=0.5]
\draw[usual] (1,-1) -- (0.5,-0.5);
\Int{0.4}{-0.4};
\draw[usual,dotted] (0,1) to[out=-90, in=60]node[pos = 0.5, sloped]{\small $>$} (-1,-1);
\end{tikzpicture}
-
\begin{tikzpicture}[anchorbase, scale=0.5]
\draw[usual] (-1,-1) -- (-0.5,-0.5);
\Int{-0.4}{-0.4};
\draw[usual,dotted] (0,1) to[out=-90, in=120]node[pos = 0.5, sloped]{\small $<$} (1,-1);
\end{tikzpicture}
-
\begin{tikzpicture}[anchorbase, scale=0.5]
\draw[usual, dotted] (-1,-1) -- (0,0)node[pos = 0.5, sloped]{\small $>$};
\draw[usual, dotted] (1,-1) -- (0,0)node[pos = 0.5, sloped]{\small $<$};
\draw[usual, dotted] (0,1) -- (0,0)node[pos = 0.5, sloped]{\small $<$};
\end{tikzpicture}
=
\begin{tikzpicture}[anchorbase, scale=0.5]
\draw[usual] (-1,-1) -- (0,0)node[pos = 0.5, sloped]{\small $<$};
\draw[usual] (1,-1) -- (0,0)node[pos = 0.5, sloped]{\small $>$};
\draw[usual] (0,1) -- (0,0);
\end{tikzpicture}\,.
$$
This completes the proof of the equality in Equation \eqref{eq:Krizsubalgebra}.

Finally, the lollipop equations follow easily from the next equality:
$$
\begin{tikzpicture}[anchorbase, scale=0.5]
\draw[usual] (0,0) -- (0,1);
\draw[usual, dotted] (0,1) arc(270:-90:0.7) node[pos=0.25, sloped]{\small $>$};
\end{tikzpicture}
=
\begin{tikzpicture}[anchorbase, scale=0.5]
\draw[usual] (0,0) -- (0,1);
\draw[usual,dotted] (0,1) arc(270:90:0.7) node[midway, sloped]{\small $>$};
\draw[usual] (0,2.4) arc(90:-90:0.7);
\draw[usual] (0,2.4) -- (0,2.9);
\Int{0}{3};
\end{tikzpicture}
=
\begin{tikzpicture}[anchorbase, scale=0.5]
\draw[usual] (0,0) -- (0,1);
\draw[usual,dotted] (0,1) arc(270:90:0.7) node[midway, sloped]{\small $>$};
\draw[usual] (0,2.4) -- (0,2.9);
\Int{0}{3};
\end{tikzpicture}
-
\begin{tikzpicture}[anchorbase, scale=0.5]
\draw[usual] (0,0) -- (0,1);
\draw[usual,dotted] (0,1) arc(270:90:0.7) node[midway, sloped]{\small $>$};
\draw[usual,dotted] (0,2.4) arc(90:-90:0.7) node[midway, sloped]{\small $<$};
\draw[usual] (0,2.4) -- (0,2.9);
\Int{0}{3};
\end{tikzpicture}
-
\begin{tikzpicture}[anchorbase, scale=0.5]
\draw[usual] (0,0) -- (0,1);
\draw[usual,dotted] (0,1) arc(270:90:0.7) node[midway, sloped]{\small $>$};
\draw[usual,dotted] (0,2.4) arc(90:-90:0.7) node[midway, sloped]{\small $>$};
\draw[usual] (0,2.4) -- (0,2.9);
\Int{0}{3};
\end{tikzpicture}
=0\,.
$$
Namely, the first two terms in the middle cancel each other out by Equation \eqref{eq:subalgebra} and the third one vanishes by Equation \eqref{eq:orthogonality}. This concludes the proof.
\end{proof}

In particular, this shows that the universal property for $\Rep(H,\mu_1)$ given in \cite[Theorem 7.13]{CHS:universal} and \cite[Theorem 4.9]{Kriz:quantum} agree.

\begin{Corollary}
Let $R=\mathbbm{k}$ be a field, and let $\mathcal{E}$ be a symmetric monoidal $\mathbbm{k}$-linear category.
Then, commutative Delannic algebras of type $1$ in $\mathcal{E}$ coincide with commutative Kriz algebras of type $1$ in $\mathcal{E}$.
In other words, the two universal properties for the first (symmetric) Delannoy category $\Rep(H,\mu_1)$ obtained in \cite{CHS:universal} and \cite{Kriz:quantum} coincide.
\end{Corollary}

\section{The Planar Delannoy Categories}

We study the properties of the free monoidal linear category on a (non-commutative) Kriz algebra of arbitrary type.
We refer to these four monoidal categories as the planar Delannoy categories.
Our main result is that the $i$-th planar Delannoy category is a (non-full) monoidal subcategory of the $i$-th symmetric Delannoy category.

\subsection{Diagrammatic Presentation}

Let $R$ be an integral domain.
We consider the free monoidal $R$-linear category on a (non-commutative) Kriz algebra of type $i$.
We will refer to it as the $i$-th planar Delannoy category.

\begin{Definition}\label{def:planar}
Fix $i\in\{1,2,3,4\}$, and write $\delta^i$, $\kappa_+^i$, and $\kappa_-^i$ for the entries in the corresponding column of Table \ref{tab:measure}.
We let $\Perm^{\Pi}(H,\mu_i)$ denote the $R$-linear rigid monoidal category generated by a self-dual object $A$, represented by a solid strand, together with morphisms
$$
m:=\begin{tikzpicture}[anchorbase, scale=0.5]
\draw[usual] (-1,-1) to (0,0);
\draw[usual] (1,-1) to (0,0);
\draw[usual] (0,0) to (0,1);
\end{tikzpicture}\in \mathrm{Hom}^{\Pi}_H(A^{\otimes 2}, A)\,,
\quad
u:=\begin{tikzpicture}[anchorbase, scale=0.5]
\draw[usual] (0,0) to (0,1);
\Int{0}{0};
\end{tikzpicture}\in \mathrm{Hom}^{\Pi}_H(\mathbbm{1}, A)\,,
\quad
\begin{tikzpicture}[anchorbase, scale=0.5]
\draw[usual] (0,0) -- (0,1) node[pos = 0.5, sloped]{\small $>$};
\end{tikzpicture}\,,
\begin{tikzpicture}[anchorbase, scale=0.5]
\draw[usual] (0,0) -- (0,1) node[pos = 0.5, sloped]{\small $<$};
\end{tikzpicture} \in \mathrm{End}^{\Pi}_H(A)\,,
$$
subject to the following relations:
\begin{enumerate}
\item The trivalent vertex is rotationally invariant:
$$
\begin{tikzpicture}[anchorbase, scale=0.5]
\draw[usual] (-0.5,-0.5) to (0,0);
\draw[usual] (1,-1) to (0,0);
\draw[usual] (0,0) to (0,0.5);
\draw[usual] (-0.5,-0.5) to[out=225, in=0] (-1.2,-1) to[out=180, in=270] (-2,1);
\draw[usual] (0,0.5) to[out=90,in=180] (1,1.2) to[out=0,in=90] (2,-1);
\end{tikzpicture}\ 
=
\begin{tikzpicture}[anchorbase, scale=0.5]
\draw[usual] (-1,-1) to (0,0);
\draw[usual] (1,-1) to (0,0);
\draw[usual] (0,0) to (0,1);
\end{tikzpicture}\,;
$$
\end{enumerate}
In particular, we define
$$
\Delta=\begin{tikzpicture}[anchorbase, scale=0.5]
\draw[usual] (-1,1) to (0,0);
\draw[usual] (1,1) to (0,0);
\draw[usual] (0,-1) to (0,0);
\end{tikzpicture}
:=\ 
\begin{tikzpicture}[anchorbase, scale=0.5]
\draw[usual] (-0.5,-0.5) to (0,0);
\draw[usual] (1,-1) to (0,0);
\draw[usual] (0,0) to (0,1);
\draw[usual] (-0.5,-0.5) to[out=225, in=0] (-1.2,-1) to[out=180, in=270] (-2,1);
\end{tikzpicture}
=
\begin{tikzpicture}[anchorbase, scale=0.5]
\draw[usual] (-1,-1) to (0,0);
\draw[usual] (0.5,-0.5) to (0,0);
\draw[usual] (0,0) to (0,1);
\draw[usual] (0.5,-0.5) to[out=-45, in=180] (1.2,-1) to[out=0, in=270] (2,1);
\end{tikzpicture}\,,
\quad
\varepsilon =
\begin{tikzpicture}[anchorbase, scale=0.5]
\draw[usual] (0,-1) to (0,0);
\Int{0}{0};
\end{tikzpicture}
:=\ 
\begin{tikzpicture}[anchorbase, scale=0.5]
\draw[usual] (0,0) to (0,1);
\Int{0}{0};
\draw[usual] (0,1) to[out=90,in=90] (1,1) to (1,0);
\end{tikzpicture}\ 
=\ 
\begin{tikzpicture}[anchorbase, scale=0.5]
\draw[usual] (0,0) to (0,1);
\Int{0}{0};
\draw[usual] (0,1) to[out=90,in=90] (-1,1) to (-1,0);
\end{tikzpicture}
\,,
$$
\begin{enumerate}
\setcounter{enumi}{1}
\item The special Frobenius algebra axioms:\ Explicitly, the object $A$ equipped with the multiplication $m$, the unit $u$, the comultiplication $\Delta$, and the counit $\varepsilon$ is Frobenius algebra and $m\circ\Delta = \mathrm{id}_A$;
\item The linear ordering axioms:
\begin{enumerate}
\item Symmetry:
$$\begin{tikzpicture}[anchorbase, scale=0.5]
\draw[usual] (-1,1.5) to (-1,0) to[out=270, in=270] (0,0);
\draw[usual] (0,0) -- (0,1) node[pos = 0.5, sloped]{\small $>$};
\draw[usual] (0,1) to[out = 90, in=90] (1,1) to (1,-0.5);
\end{tikzpicture}=
\begin{tikzpicture}[anchorbase, scale=0.5]
\draw[usual] (0,0) -- (0,1) node[pos = 0.5, sloped]{\small $<$};
\end{tikzpicture}\,,
\quad
\begin{tikzpicture}[anchorbase, scale=0.5]
\draw[usual] (-1,1.5) to (-1,0) to[out=270, in=270] (0,0);
\draw[usual] (0,0) -- (0,1) node[pos = 0.5, sloped]{\small $<$};
\draw[usual] (0,1) to[out = 90, in=90] (1,1) to (1,-0.5);
\end{tikzpicture}=
\begin{tikzpicture}[anchorbase, scale=0.5]
\draw[usual] (0,0) -- (0,1) node[pos = 0.5, sloped]{\small $>$};
\end{tikzpicture}\,;
$$
\item Transitivity:
$$\begin{tikzpicture}[anchorbase, scale=0.5]
\draw[usual] (0,0) -- (0,1) node[pos = 0.5, sloped]{\small $>$};
\draw[usual] (0,1) -- (0,2) node[pos = 0.5, sloped]{\small $>$};
\end{tikzpicture}
=
\begin{tikzpicture}[anchorbase, scale=0.5]
\draw[usual] (0,0) -- (0,1) node[pos = 0.5, sloped]{\small $>$};
\end{tikzpicture}\,,
\quad
\begin{tikzpicture}[anchorbase, scale=0.5]
\draw[usual] (0,0) -- (0,1) node[pos = 0.5, sloped]{\small $<$};
\draw[usual] (0,1) -- (0,2) node[pos = 0.5, sloped]{\small $<$};
\end{tikzpicture}
=
\begin{tikzpicture}[anchorbase, scale=0.5]
\draw[usual] (0,0) -- (0,1) node[pos = 0.5, sloped]{\small $<$};
\end{tikzpicture}\,;
$$
\item Totality:
\begin{equation}\label{eq:totality}
\begin{tikzpicture}[anchorbase, scale=0.5]
\draw[usual] (0,0) -- (0,1);
\end{tikzpicture}
=
\begin{tikzpicture}[anchorbase, scale=0.5]
\draw[usual] (0,0) -- (0,1) node[pos = 0.5, sloped]{\small $>$};
\end{tikzpicture}
+
\begin{tikzpicture}[anchorbase, scale=0.5]
\draw[usual] (0,0) -- (0,1) node[pos = 0.5, sloped]{\small $<$};
\end{tikzpicture}
+ (-1)\cdot
\begin{tikzpicture}[anchorbase, scale=0.5]
\draw[usual] (0,-0.5) -- (0,0);
\draw[usual] (0,1) -- (0,1.5);
\Int{0}{0};
\Int{0}{1};
\end{tikzpicture}
\,;
\end{equation}
\end{enumerate}
\item The integration axioms:
\begin{equation}\label{eq:planarmeasureR}
\begin{tikzpicture}[anchorbase, scale=0.5]
\draw[usual] (0,0) to (0,1);
\Int{0}{0};
\Int{0}{1};
\end{tikzpicture}
=\delta^i\,,
\quad\quad
\begin{tikzpicture}[anchorbase, scale=0.5]
\draw[usual] (0,0) -- (0,1) node[pos = 0.5, sloped]{\small $>$};
\Int{0}{1.2};
\end{tikzpicture}
=
\kappa_+^i\cdot
\begin{tikzpicture}[anchorbase, scale=0.5]
\draw[usual] (0,0) -- (0,1);
\Int{0}{1.2};
\end{tikzpicture}
\,,
\quad\quad
\begin{tikzpicture}[anchorbase, scale=0.5]
\draw[usual] (0,0) -- (0,1) node[pos = 0.5, sloped]{\small $<$};
\Int{0}{1.2};
\end{tikzpicture}
=
\kappa_-^i\cdot
\begin{tikzpicture}[anchorbase, scale=0.5]
\draw[usual] (0,0) -- (0,1);
\Int{0}{1.2};
\end{tikzpicture}
\,,
\end{equation}
\item The subalgebra property:
\begin{equation}\label{eq:planarsubalgebra}
\begin{tikzpicture}[anchorbase, scale=0.5]
\draw[usual] (-1,-1) -- (0,0)node[pos = 0.5, sloped]{\small $>$};
\draw[usual] (1,-1) -- (0,0)node[pos = 0.5, sloped]{\small $<$};
\draw[usual] (0,1) -- (0,0);
\end{tikzpicture}
=
\begin{tikzpicture}[anchorbase, scale=0.5]
\draw[usual] (-1,-1) -- (0,0)node[pos = 0.5, sloped]{\small $>$};
\draw[usual] (1,-1) -- (0,0)node[pos = 0.5, sloped]{\small $<$};
\draw[usual] (0,1) -- (0,0)node[pos = 0.5, sloped]{\small $<$};
\end{tikzpicture}
\,,
\quad\quad
\begin{tikzpicture}[anchorbase, scale=0.5]
\draw[usual] (-1,-1) -- (0,0)node[pos = 0.5, sloped]{\small $<$};
\draw[usual] (1,-1) -- (0,0)node[pos = 0.5, sloped]{\small $>$};
\draw[usual] (0,1) -- (0,0);
\end{tikzpicture}
=
\begin{tikzpicture}[anchorbase, scale=0.5]
\draw[usual] (-1,-1) -- (0,0)node[pos = 0.5, sloped]{\small $<$};
\draw[usual] (1,-1) -- (0,0)node[pos = 0.5, sloped]{\small $>$};
\draw[usual] (0,1) -- (0,0)node[pos = 0.5, sloped]{\small $>$};
\end{tikzpicture}\,,
\end{equation}
\item The lollipop condition:
\begin{equation}\label{eq:lollipop}
\begin{tikzpicture}[anchorbase, scale=0.5]
\draw[usual] (0,0) -- (0,1);
\draw[usual] (0,1) arc(270:-90:0.7) node[midway, sloped]{\small $>$};
\end{tikzpicture}
=
\begin{tikzpicture}[anchorbase, scale=0.5]
\draw[usual] (0,-1) to (0,0);
\Int{0}{0};
\end{tikzpicture}
=
\begin{tikzpicture}[anchorbase, scale=0.5]
\draw[usual] (0,0) -- (0,1);
\draw[usual] (0,1) arc(270:-90:0.7) node[midway, sloped]{\small $<$};
\end{tikzpicture}\,.
\end{equation}
\end{enumerate}
\end{Definition}

\begin{Remark}
The diagrammatic presentation of the first planar Delannoy category $\Perm^{\Pi}(H,\mu_1)$ given above is also closely related to the diagrammatic presentation of the first (symmetric) Delannoy category considered in \cite{KS:diagram}.
\end{Remark}

By definition, the $i$-th planar Delannoy category enjoys the following universal property:

\begin{Proposition}
Let $\mathcal{C}$ be an $R$-linear monoidal category whose $\mathrm{Hom}$-spaces are free $R$-modules.
The following groupoids are equivalent:
\begin{enumerate}
\item Non-commutative Delannic algebras of type $i$ in $\mathcal{C}$;
\item Non-commutative Kriz algebras of type $i$ in $\mathcal{C}$;
\item Monoidal $R$-linear functors $\Perm^{\Pi}(H,\mu_i)\rightarrow\mathcal{C}$.
\end{enumerate}
\end{Proposition}

\begin{Remark}\label{rem:sphericality}
The rigid monoidal category $\Perm^{\Pi}(H,\mu_i)$ is strictly pivotal.
This follows from the facts that the trivalent vertex is rotationally invariant and the symmetry axiom.
\end{Remark}

\begin{Corollary}\label{cor:canonicalfunctor}
Assume that $R=\mathbbm{k}$ is a field.
For any $i\in\{1,2,3,4\}$, there is a canonical pivotal monoidal functor
$$\Phi_i:\Perm^{\Pi}(H,\mu_i)\rightarrow\Perm(H,\mu_i)$$
sending the algebra $A$ to the Schwartz space $\mathscr{C}_i(\mathbb{R})$ on $\mathbb{R}$.
In particular, over any integral domain $R$, the $i$-th planar Delannoy category is non-zero.
\end{Corollary}
\begin{proof}
Assume that $R=\mathbbm{k}$ is a field.
The Schwartz space $\mathscr{C}_i(\mathbb{R})$ on $\mathbb{R}$ is a commutative Delannic algebra in the $i$-th symmetric Delannoy category, for instance, thanks to \cite[Theorem 7.13]{CHS:universal}.
Given that this Frobenius algebra is commutative, it is in particular symmetric, from which we find that the canonical monoidal functor is pivotal.

Let now $R$ be an arbitrary integral domain. Write $\mathbb{K}$ for its fraction field.
The base change functor between the $i$-th planar Delannoy categories over $R$ and over $\mathbb{K}$ is non-zero.
Namely, it is monoidal and the target is non-zero by the first part of the proof.
\end{proof}

\begin{Remark}
A generalization of \cite[Theorem 7.13]{CHS:universal} over an arbitrary integral domain $R$ will be given in \cite{KS:diagram}. It will follow that the monoidal functor $\Phi_i$ considered above is defined over any integral domain $R$.
\end{Remark}

\begin{Corollary}
The second and the third planar Delannoy categories are equivalent as pivotal monoidal categories.
\end{Corollary}
\begin{proof}
Let $(A_2,p_{\pm})$ denote the universal Kriz algebra of type $2$ in $\Perm^{\Pi}(H,\mu_2)$.
It is easy to check that $(A_2,p_{\mp})$ is a Kriz algebra of type $3$.
Moreover, this Frobenius algebra is symmetric.
This provides a pivotal monoidal functor $\Perm^{\Pi}(H,\mu_3)\rightarrow\Perm^{\Pi}(H,\mu_2)$.
Likewise, there is a functor $\Perm^{\Pi}(H,\mu_2)\rightarrow\Perm^{\Pi}(H,\mu_3)$.
It is clear that these functors are each other's inverses.
\end{proof}

\begin{Notation}\label{not:dashedarrows}
Motivated by the comparison between Delannic algebras and Kriz algebras, we introduce the following shorthand notations:
$$\begin{tikzpicture}[anchorbase, scale=0.5]
\draw[usual,dotted] (0,0) -- (0,1) node[pos = 0.5, sloped]{\small $>$};
\end{tikzpicture}
=
\begin{tikzpicture}[anchorbase, scale=0.5]
\draw[usual] (0,-0.5) -- (0,0);
\draw[usual] (0,1) -- (0,1.5);
\Int{0}{0};
\Int{0}{1};
\end{tikzpicture}
-
\begin{tikzpicture}[anchorbase, scale=0.5]
\draw[usual] (0,0) -- (0,1) node[pos = 0.5, sloped]{\small $<$};
\end{tikzpicture}
=
\begin{tikzpicture}[anchorbase, scale=0.5]
\draw[usual] (0,0) -- (0,1) node[pos = 0.5, sloped]{\small $>$};
\end{tikzpicture}
-\ 
\begin{tikzpicture}[anchorbase, scale=0.5]
\draw[usual] (0,0) -- (0,1);
\end{tikzpicture}
\ \ ,
\quad
\begin{tikzpicture}[anchorbase, scale=0.5]
\draw[usual,dotted] (0,0) -- (0,1) node[pos = 0.5, sloped]{\small $<$};
\end{tikzpicture}
=
\begin{tikzpicture}[anchorbase, scale=0.5]
\draw[usual] (0,-0.5) -- (0,0);
\draw[usual] (0,1) -- (0,1.5);
\Int{0}{0};
\Int{0}{1};
\end{tikzpicture}
-\begin{tikzpicture}[anchorbase, scale=0.5]
\draw[usual] (0,0) -- (0,1) node[pos = 0.5, sloped]{\small $>$};
\end{tikzpicture}
=
\begin{tikzpicture}[anchorbase, scale=0.5]
\draw[usual] (0,0) -- (0,1) node[pos = 0.5, sloped]{\small $<$};
\end{tikzpicture}
-\ 
\begin{tikzpicture}[anchorbase, scale=0.5]
\draw[usual] (0,0) -- (0,1);
\end{tikzpicture}\ .$$
\end{Notation}

\begin{Remark}
By virtue of the proof of Theorem \ref{thm:comparison}, all the equalities obtained in Section \ref{sec:Delannic}, both for Delannic algebras of type $i$ and Kriz algebras of type $i$ apply in $\Perm^{\Pi}(H,\mu_i)$.
\end{Remark}

\subsection{Finite-Dimensionality of \texorpdfstring{$\mathrm{Hom}$}{Hom}-Spaces}\label{sub:finitedimHom}

We show that the diagrammatically defined rigid monoidal category $\Perm^{\Pi}(H,\mu_i)$ has finitely generated $\mathrm{Hom}$-spaces.

\begin{Definition}
We introduce some nomenclature:
\begin{itemize}
\item An $(m,n)$-graph is a planar graph in $\mathbb{R}\times [0,1]$ with $1$-valent boundary vertices $(0,0),\ldots,(m-1,0)$ and $(0,1),\ldots,(n-1,1)$ and vertices in the interior that are either $1$-, $2$-, or $3$-valent.
Such graphs are always understood up to isotopy fixing the boundary.
\item Vertices in the interior are called leaves if they are $1$-valent and internal vertices if they are $2$- or $3$-valent.
In particular, boundary vertices, though $1$-valent, are not called leaves.
\item An edge connecting to a leaf is called a stem. An internal leaf is one whose stem connects to an internal vertex, and an external leaf is one whose stem connects to a boundary vertex.
\item An $(m,n)$-graph is tight if it has no $2$-valent vertices. 
\item An $(m,n)$-forest is a tight $(m,n)$-graph that has no internal faces. 
\item An $(m,n)$-graph is budless if it has no internal leaves.
\item A partially oriented $(m,n)$-graph is an $(m,n)$-graph together with an orientation on a subset of the non-stem edges.
\item An oriented $(m,n)$-graph is an $(m,n)$-graph such that every non-stem edge is oriented.
\end{itemize}
\end{Definition}

Using the pivotal structure of $\Perm^{\Pi}(H,\mu_i)$, it follows from \cite[Theorem 4.14]{Sel:graphical} that the $R$-module $\mathrm{Hom}_H^{\Pi}(A^{\otimes m}, A^{\otimes n})$ is spanned by partially oriented $(m,n)$-graphs. That stems need not be oriented follows from Equation \eqref{eq:planarmeasureR}. We will show that the finite set of budless oriented $(m,n)$-forests is spanning.

\begin{Theorem}\label{thm:orientedforestsspan}
Budless oriented $(m,n)$-forests are a spanning set for $$\mathrm{Hom}_H^{\Pi}(A^{\otimes m}, A^{\otimes n})\,.$$ In particular, these $\mathrm{Hom}$-spaces are finitely generated $R$-modules.
\end{Theorem}

\noindent The proof will occupy the rest of this subsection. We begin by some straightforward observations. By the \emph{degree} of an internal face, we mean its number of edges.

\begin{Lemma}
Oriented $(m,n)$-graphs span $\mathrm{Hom}_H^{\Pi}(A^{\otimes m}, A^{\otimes n})$.
\end{Lemma}
\begin{proof}
By definition of $\Perm^{\Pi}(H,\mu_i)$, the $\mathrm{Hom}$-spaces $\mathrm{Hom}_H^{\Pi}(A^{\otimes m}, A^{\otimes n})$ are spanned by partially oriented $(m,n)$-graphs.
Thanks to totality, see Equation \eqref{eq:totality}, if an $(m,n)$-graph contains a non-stem edge that is not oriented, this $(m,n)$-graph can be expressed as a linear combination of $(m,n)$-graphs for which the edge in question is either oriented or split into two leaves.
\end{proof}

\begin{Lemma}(Tightening)\label{lem:tightening}
Every oriented $(m,n)$-graph $\mathsf{G}$, viewed as a morphism in $\mathrm{Hom}_H^{\Pi}(A^{\otimes m}, A^{\otimes n})$, is a scalar multiple of a tight oriented $(m,n)$-graph $\mathsf{G}^{\natural}$ such that the total number of internal faces in $\mathsf{G}^{\natural}$ is less than or equal to the total number of internal faces in $\mathsf{G}$, and the degree of the minimal internal face in $\mathsf{G}^{\natural}$ is less than or equal to the degree of the minimal internal face in $\mathsf{G}$.
\end{Lemma}
\begin{proof}
This follows easily by induction on the number of $2$-valent vertices thanks to transitivity, the integration axioms, and Equation \eqref{eq:Krizbivalentintegration}.
In particular, loops, that is $2$-valent vertices connected to a single edge, are evaluated to scalars by introducing a leaf and using Equation \eqref{eq:Krizbivalentintegration}.
\end{proof}

We now explain how to remove or ``prune'' internal leaves.

\begin{Lemma}[Pruning]\label{lem:pruning}
Every tight oriented $(m,n)$-graph $\mathsf{G}$, viewed as a morphism in $\mathrm{Hom}_H^{\Pi}(A^{\otimes m}, A^{\otimes n})$, is a scalar multiple of a budless tight oriented $(m,n)$-graph $\mathsf{G}^{\flat}$.
Moreover, the total number of internal faces in $\mathsf{G}^{\flat}$ is less than or equal to the total number of internal faces in $\mathsf{G}$, and the minimal degree of an internal face in $\mathsf{G}^{\flat}$ is less than or equal to the minimal degree of an internal face in $\mathsf{G}$.
\end{Lemma}
\begin{proof}
The proof is by induction on the number of internal leaves.
If there is no such leaf, we are done. Otherwise, pick an internal leaf. Locally and up to rotation, we are in one of the following configurations:
$$\begin{tikzpicture}[anchorbase, scale=0.5]
\draw[usual] (-1,-1) -- (0,0)node[pos = 0.5, sloped]{\small $<$};
\draw[usual] (1,-1) -- (0,0)node[pos = 0.5, sloped]{\small $>$};
\draw[usual] (0,1) -- (0,0);
\Int{0}{1};
\end{tikzpicture}
=
\kappa_-^i\cdot
\begin{tikzpicture}[anchorbase, scale=0.5]
\draw[usual] (-1,-1) -- (-0.5,-0.5);
\draw[usual] (1,-1) -- (0.5,-0.5);
\Int{0.4}{-0.4};
\Int{-0.4}{-0.4};
\end{tikzpicture}
\,,
\quad\quad
\begin{tikzpicture}[anchorbase, scale=0.5]
\draw[usual] (-1,-1) -- (0,0)node[pos = 0.5, sloped]{\small $>$};
\draw[usual] (1,-1) -- (0,0)node[pos = 0.5, sloped]{\small $<$};
\draw[usual] (0,1) -- (0,0);
\Int{0}{1};
\end{tikzpicture}
=
\kappa_+^i\cdot
\begin{tikzpicture}[anchorbase, scale=0.5]
\draw[usual] (-1,-1) -- (-0.5,-0.5);
\draw[usual] (1,-1) -- (0.5,-0.5);
\Int{0.4}{-0.4};
\Int{-0.4}{-0.4};
\end{tikzpicture}
\,,$$
$$
\begin{tikzpicture}[anchorbase, scale=0.5]
\draw[usual] (-1,-1) -- (0,0)node[pos = 0.5, sloped]{\small $<$};
\draw[usual] (1,-1) -- (0,0)node[pos = 0.5, sloped]{\small $<$};
\draw[usual] (0,1) -- (0,0);
\Int{0}{1};
\end{tikzpicture}
=
\begin{tikzpicture}[anchorbase, scale=0.5]
\draw[usual] (0,1) arc(180:0:1) node[midway, sloped]{\small $<$};
\end{tikzpicture}
\,,
\quad\quad
\begin{tikzpicture}[anchorbase, scale=0.5]
\draw[usual] (-1,-1) -- (0,0)node[pos = 0.5, sloped]{\small $>$};
\draw[usual] (1,-1) -- (0,0)node[pos = 0.5, sloped]{\small $>$};
\draw[usual] (0,1) -- (0,0);
\Int{0}{1};
\end{tikzpicture}
=
\begin{tikzpicture}[anchorbase, scale=0.5]
\draw[usual] (0,1) arc(180:0:1) node[midway, sloped]{\small $>$};
\end{tikzpicture}\,,
$$
$$
\begin{tikzpicture}[anchorbase, scale=0.5]
\draw[usual] (0,0) arc(-270:90:1) node[midway, sloped]{\small $>$};
\draw[usual] (0,1) -- (0,0);
\Int{0}{1};
\end{tikzpicture}
=
\delta^i
=
\begin{tikzpicture}[anchorbase, scale=0.5]
\draw[usual] (0,0) arc(-270:90:1) node[midway, sloped]{\small $<$};
\draw[usual] (0,1) -- (0,0);
\Int{0}{1};
\end{tikzpicture}\,,
\quad\quad
\begin{tikzpicture}[anchorbase, scale=0.5]
\draw[usual] (0,0) to (0,1);
\Int{0}{0};
\Int{0}{1};
\end{tikzpicture}
=\delta^i\,,
$$
$$\begin{tikzpicture}[anchorbase, scale=0.5]
\draw[usual] (-1,-1) -- (0,0)node[pos = 0.5, sloped]{\small $>$};
\draw[usual] (1,-1) -- (0,0);
\draw[usual] (0,1) -- (0,0);
\Int{0}{1};
\Int{1}{-1};
\end{tikzpicture}
=\kappa_+^i\cdot
\begin{tikzpicture}[anchorbase, scale=0.5]
\draw[usual] (-1,-1) -- (-0.5,-0.5);
\Int{-0.4}{-0.4};
\end{tikzpicture}
\,,
\quad
\begin{tikzpicture}[anchorbase, scale=0.5]
\draw[usual] (-1,-1) -- (0,0)node[pos = 0.5, sloped]{\small $<$};
\draw[usual] (1,-1) -- (0,0);
\draw[usual] (0,1) -- (0,0);
\Int{0}{1};
\Int{1}{-1};
\end{tikzpicture}
=\kappa^i_-\cdot
\begin{tikzpicture}[anchorbase, scale=0.5]
\draw[usual] (-1,-1) -- (-0.5,-0.5);
\Int{-0.4}{-0.4};
\end{tikzpicture}
\,,
\quad
\begin{tikzpicture}[anchorbase, scale=0.5]
\draw[usual] (-1,-1) -- (0,0);
\draw[usual] (1,-1) -- (0,0);
\draw[usual] (0,1) -- (0,0);
\Int{0}{1};
\Int{1}{-1};
\Int{-1}{-1};
\end{tikzpicture}
=\delta^i\,.$$
The first and third lines do deal with genuinely different cases depending on whether the trivalent vertex is connected to a single edge or two distinct edges. 
Now, except in the two cases on the first line, it is clear that this procedure will decrease the total number of internal leaves by (at least) one.
Moreover, in all cases, the number of non-stem edges is reduced by (at least) one.
Given that an oriented $(m,n)$-graph all of whose edges are stems must consist entirely of leaves on the boundary so that it is, a fortiori, a budless oriented $(m,n)$-graph, the proof of our inductive argument is complete. The second part is clear.
\end{proof}

It therefore only remains to argue that internal faces can be removed.
In order to do so, we begin by establishing a technical result about oriented $(3,2)$-forests.
Recall that any two vertices in a forest are either disconnected or connected by a unique path (with no backtracking).

\begin{Proposition}\label{prop:length3removal}
In $\mathrm{Hom}_H^{\Pi}(A^{\otimes 3}, A^{\otimes 2})$, every connected oriented $(3,2)$-forest is a linear combination of budless oriented $(3,2)$-forests such that either the two vertices on the top boundary are disconnected or the length of the path joining them is at most $3$.
\end{Proposition}
\begin{proof}
We only have to consider connected oriented $(3,2)$-forests for which the path joining the two vertices on the top boundary has length $4$.
Namely, all other $(3,2)$-forests already have one of the two sought-after properties.
Up to the orientation of the edges, such forests have the following shape, where $\mathsf{a}$ is a boundary vertex as indicated by the node `$\bullet$', and $\mathsf{b}$, $\mathsf{c}$, $\mathsf{d}$ are internal vertices: 
$$\begin{tikzpicture}[anchorbase, scale=0.8]
\draw[usual] (-0.8,1.8)node{$\bullet$} node[xshift = -8pt]{$\mathsf{a}$} -- (0,1) node[pos = 0.5, sloped]{\small $>$};
\draw[usual] (0,1) -- (0,0) node[pos = 0.5, sloped]{\small $<$};
\draw[usual] (0,1) node[xshift = -8pt, yshift = -5pt]{$\mathsf{b}$} -- (1,1) node[pos = 0.5, sloped]{\small $>$};
\draw[usual] (1,0) -- (1,1) node[pos = 0.5, sloped]{\small $<$} node[yshift = 6pt]{$\mathsf{c}$};
\draw[usual] (1,1) -- (2,1) node[pos = 0.5, sloped]{\small $>$};
\draw[usual] (2,0) -- (2,1) node[pos = 0.5, sloped]{\small $>$} node[xshift = 8pt, yshift = -5pt]{$\mathsf{d}$};
\draw[usual] (2,1) -- (2.8,1.8)node{$\bullet$} node[pos = 0.5, sloped]{\small $>$};
\end{tikzpicture}\,.$$
We will focus on the edge between the internal vertices $\mathsf{b}$ and $\mathsf{c}$.
Up to the orientation of the edges, the corresponding local configuration is as follows:
\begin{equation}\label{eq:localconfiguration}
\begin{tikzpicture}[anchorbase, scale=0.8]
\draw[usual] (-0.5,-0.5) -- (0,0) node[pos = 0.5, sloped]{\small $>$};
\draw[usual] (-0.8,0.8)node{$\bullet$} node[xshift = -8pt]{$\mathsf{a}$} -- (0,0) node[pos = 0.5, sloped]{\small $>$};
\draw[usual] (0,0) node[xshift = -12pt]{$\mathsf{b}$} -- (1,0) node[pos = 0.5, sloped]{\small $>$};
\draw[usual] (1,0) node[xshift = 12pt]{$\mathsf{c}$} -- (1.5,0.5) node[pos = 0.5, sloped]{\small $>$} node[xshift = 8pt]{$\mathsf{d}$};
\draw[usual] (1,0) -- (1.5,-0.5) node[pos = 0.5, sloped]{\small $>$};
\end{tikzpicture}\,.
\end{equation}
We emphasize that $\mathsf{d}$ is \textbf{not} a boundary vertex by assumption. 

There are $32$ cases to consider, corresponding to all the possible orientations of the five edges in Equation \eqref{eq:localconfiguration}.
Some cases can be dealt with easily.
Firstly, if the three edges connected to $\mathsf{b}$ or $\mathsf{c}$ all point either inward or outward, then we can apply Equation \eqref{eq:Kriztrivalentintegration} so as to produce a diagram in which the two vertices on the top boundary are disconnected.
We can therefore always assume that this is not the case.
Secondly, assume that the two edges on the left are both pointing inward and the vertical edge points to the right.
In this case, one can use the H=I relation to express $\mathsf{G}$ as a linear combination of diagrams for which at least one of the edges in the path has been collapsed:
\begin{equation}\label{eq:internal faceconfiguration}
\begin{tikzpicture}[anchorbase, scale=0.8]
\draw[usual] (-0.5,-0.5) -- (0,0) node[pos = 0.5, sloped]{\small $>$};
\draw[usual] (-0.8,0.8)node{$\bullet$} -- (0,0) node[pos = 0.5, sloped]{\small $>$};
\draw[usual] (0,0) -- (1,0) node[pos = 0.5, sloped]{\small $>$};
\draw[usual] (1,0) -- (1.5,0.5);
\draw[usual] (1,0) -- (1.5,-0.5);
\end{tikzpicture}
=
\begin{tikzpicture}[anchorbase, scale=0.8]
\draw[usual] (-0.5,-0.5) -- (0,0) node[pos = 0.5, sloped]{\small $>$};
\draw[usual] (-0.8,0.8)node{$\bullet$} -- (0,0) node[pos = 0.5, sloped]{\small $>$};
\draw[usual] (0,0) -- (1,0);
\draw[usual] (1,0) -- (1.5,0.5);
\draw[usual] (1,0) -- (1.5,-0.5);
\end{tikzpicture}
=
\begin{tikzpicture}[anchorbase, scale=0.8]
\draw[usual] (-0.5,-0.5) -- (0,0) node[pos = 0.5, sloped]{\small $>$};
\draw[usual] (0.5,-0.5) -- (0,0);
\draw[usual] (0,0) -- (0,1) node[pos = 0.5, sloped]{\small $>$};
\draw[usual] (0,1) -- (-0.8,1.8)node{$\bullet$} node[pos = 0.5, sloped]{\small $>$};
\draw[usual] (0,1) -- (0.5,1.5);
\end{tikzpicture}
+
\begin{tikzpicture}[anchorbase, scale=0.8]
\draw[usual] (-0.5,-0.5) -- (0,0) node[pos = 0.5, sloped]{\small $>$};
\draw[usual] (0.5,-0.5) -- (0,0);
\draw[usual] (0,0) -- (0,1) node[pos = 0.5, sloped]{\small $<$};
\draw[usual] (0,1) -- (-0.8,1.8)node{$\bullet$} node[pos = 0.5, sloped]{\small $>$};
\draw[usual] (0,1) -- (0.5,1.5);
\end{tikzpicture}
-
\begin{tikzpicture}[anchorbase, scale=0.8]
\draw[usual] (0,2.3)node{$\bullet$} to (0,2);
\draw[usual] (1,2) arc(0:-180:0.5) node[midway, sloped]{\small $>$};
\draw[usual] (0,0) arc(180:0:0.5) node[midway, sloped]{\small $>$};
\end{tikzpicture}\,.
\end{equation}
More precisely, the first equality is the subalgebra property and the second is totality.
This argument can easily be adapted to cover the cases when the two edges on the left both point outward, as well as the cases when the two edges on the right both point either inward or outward.
Altogether, we have therefore covered 24 out of the 32 total cases.

It only remains to deal with the following types of configuration:
\begin{equation}\label{eq:internal faceconfiguration1.5}
\begin{tikzpicture}[anchorbase, scale=0.8]
\draw[usual] (-0.5,-0.5) -- (0,0) node[pos = 0.5, sloped]{\small $<$};
\draw[usual] (-0.8,0.8)node{$\bullet$} node[xshift = -8pt]{$\mathsf{a}$} -- (0,0) node[pos = 0.5, sloped]{\small $>$};
\draw[usual] (0,0) node[xshift = -12pt]{$\mathsf{b}$} -- (1,0) node[pos = 0.5, sloped]{\small $>$};
\draw[usual] (1,0) node[xshift = 12pt]{$\mathsf{c}$} -- (1.5,0.5) node[xshift = 8pt]{$\mathsf{d}$} node[pos = 0.5, sloped]{\small $>$};
\draw[usual] (1,0) -- (1.5,-0.5) node[xshift = 8pt]{$\mathsf{e}$} node[pos = 0.5, sloped]{\small $<$};
\end{tikzpicture}\,.
\end{equation}
In such cases, we cannot directly apply an H=I relation to the horizontal edge between $\mathsf{b}$ and $\mathsf{c}$.
However, observe that, locally around the two vertices labeled $\mathsf{c}$ and $\mathsf{d}$, we are in the setup of Equation \eqref{eq:internal faceconfiguration}, so that we can apply the argument of the preceding paragraph to the edge between $\mathsf{c}$ and $\mathsf{d}$. Crucially, note that this operation is licit because $\mathsf{d}$ is not a boundary vertex.
Additionally, we remark that this argument can be carried out provided that the two edges between $\mathsf{b}$, $\mathsf{c}$ and $\mathsf{e}$ both point inward or outward.
This covers 4 more cases, so that we only have 4 left to consider.

It remains to treat the following 4 local configurations:
\begin{equation}\label{eq:internal faceconfiguration3}
\begin{tikzpicture}[anchorbase, scale=0.8]
\draw[usual] (-0.5,-0.5) -- (0,0) node[pos = 0.5, sloped]{\small $>$};
\draw[usual] (-0.8,0.8)node{$\bullet$} -- (0,0) node[pos = 0.5, sloped]{\small $<$};
\draw[usual] (0,0) -- (1,0) node[pos = 0.5, sloped]{\small $<$};
\draw[usual] (1,0) -- (1.5,0.5) node[pos = 0.5, sloped]{\small $>$};
\draw[usual] (1,0) -- (1.5,-0.5) node[pos = 0.5, sloped]{\small $<$};
\end{tikzpicture}\,,
\quad
\begin{tikzpicture}[anchorbase, scale=0.8]
\draw[usual] (-0.5,-0.5) -- (0,0) node[pos = 0.5, sloped]{\small $<$};
\draw[usual] (-0.8,0.8)node{$\bullet$} -- (0,0) node[pos = 0.5, sloped]{\small $>$};
\draw[usual] (0,0) -- (1,0) node[pos = 0.5, sloped]{\small $>$};
\draw[usual] (1,0) -- (1.5,0.5) node[pos = 0.5, sloped]{\small $<$};
\draw[usual] (1,0) -- (1.5,-0.5) node[pos = 0.5, sloped]{\small $>$};
\end{tikzpicture}\,,
\quad
\begin{tikzpicture}[anchorbase, scale=0.8]
\draw[usual] (-0.5,-0.5) -- (0,0) node[pos = 0.5, sloped]{\small $<$};
\draw[usual] (-0.8,0.8)node{$\bullet$} -- (0,0) node[pos = 0.5, sloped]{\small $>$};
\draw[usual] (0,0) -- (1,0) node[pos = 0.5, sloped]{\small $<$};
\draw[usual] (1,0) -- (1.5,0.5) node[pos = 0.5, sloped]{\small $>$};
\draw[usual] (1,0) -- (1.5,-0.5) node[pos = 0.5, sloped]{\small $<$};
\end{tikzpicture}\,,
\quad
\begin{tikzpicture}[anchorbase, scale=0.8]
\draw[usual] (-0.5,-0.5) -- (0,0) node[pos = 0.5, sloped]{\small $>$};
\draw[usual] (-0.8,0.8)node{$\bullet$} -- (0,0) node[pos = 0.5, sloped]{\small $<$};
\draw[usual] (0,0) -- (1,0) node[pos = 0.5, sloped]{\small $>$};
\draw[usual] (1,0) -- (1.5,0.5) node[pos = 0.5, sloped]{\small $<$};
\draw[usual] (1,0) -- (1.5,-0.5) node[pos = 0.5, sloped]{\small $>$};
\end{tikzpicture}\,.
\end{equation}
We explain how to treat the third one. The others can be dealt with using completely analogous methods.
Totality and the H=I relation give:
\begin{equation}\label{eq:trickTM}
\begin{tikzpicture}[anchorbase, scale=0.8]
\draw[usual] (-0.5,-0.5) -- (0,0) node[pos = 0.5, sloped]{\small $<$};
\draw[usual] (-0.8,0.8)node{$\bullet$} -- (0,0) node[pos = 0.5, sloped]{\small $>$};
\draw[usual] (0,0) -- (1,0) node[pos = 0.5, sloped]{\small $<$};
\draw[usual] (1,0) -- (1.5,0.5) node[pos = 0.5, sloped]{\small $>$};
\draw[usual] (1,0) -- (1.5,-0.5) node[pos = 0.5, sloped]{\small $<$};
\end{tikzpicture}
=
-
\begin{tikzpicture}[anchorbase, scale=0.8]
\draw[usual] (-0.5,-0.5) -- (0,0) node[pos = 0.5, sloped]{\small $<$};
\draw[usual] (-0.8,0.8)node{$\bullet$} -- (0,0) node[pos = 0.5, sloped]{\small $>$};
\draw[usual] (0,0) -- (1,0) node[pos = 0.5, sloped]{\small $>$};
\draw[usual] (1,0) -- (1.5,0.5) node[pos = 0.5, sloped]{\small $>$};
\draw[usual] (1,0) -- (1.5,-0.5) node[pos = 0.5, sloped]{\small $<$};
\end{tikzpicture}
+
\begin{tikzpicture}[anchorbase, scale=0.8]
\draw[usual] (-0.3,0)node{$\bullet$} to (0,0);
\draw[fill=white, draw=none] (2,-1) arc(270:90:0.5);
\draw[fill=white, draw=none] (0,0) arc(90:-90:0.5);
\draw[usual] (2,-1) arc(270:90:0.5) node[midway, sloped]{\small $>$};
\draw[usual] (0,0) arc(90:-90:0.5) node[midway, sloped]{\small $>$};
\end{tikzpicture}
+
\begin{tikzpicture}[anchorbase, scale=0.8]
\draw[usual] (-0.5,-0.5) -- (0,0) node[pos = 0.5, sloped]{\small $<$};
\draw[usual] (0.5,-0.5) -- (0,0) node[pos = 0.5, sloped]{\small $<$};
\draw[usual] (0,0) -- (0,1) node[pos = 0.5, sloped]{\small $>$};
\draw[usual] (0,1) -- (-0.8,1.8)node{$\bullet$} node[pos = 0.5, sloped]{\small $>$};
\draw[usual] (0,1) -- (0.5,1.5) node[pos = 0.5, sloped]{\small $>$};
\end{tikzpicture}
+
\begin{tikzpicture}[anchorbase, scale=0.8]
\draw[usual] (-0.5,-0.5) -- (0,0) node[pos = 0.5, sloped]{\small $<$};
\draw[usual] (0.5,-0.5) -- (0,0) node[pos = 0.5, sloped]{\small $<$};
\draw[usual] (0,0) -- (0,1) node[pos = 0.5, sloped]{\small $<$};
\draw[usual] (0,1) -- (-0.8,1.8)node{$\bullet$} node[pos = 0.5, sloped]{\small $>$};
\draw[usual] (0,1) -- (0.5,1.5) node[pos = 0.5, sloped]{\small $>$};
\end{tikzpicture}
-
\begin{tikzpicture}[anchorbase, scale=0.8]
\draw[usual] (0,2.3)node{$\bullet$} to (0,2);
\draw[usual] (1,2) arc(0:-180:0.5) node[midway, sloped]{\small $>$};
\draw[usual] (0,0) arc(180:0:0.5) node[midway, sloped]{\small $<$};
\end{tikzpicture}\,.
\end{equation}
The first local configuration on the right-hand side is that appearing in Equation \eqref{eq:internal faceconfiguration1.5} above, and has already been handled.
For the second local configuration on the right-hand side, the path between $\mathsf{a}$ and $\mathsf{d}$ has been broken, so there is nothing more to be done.
The last three terms have at most two edges connecting the vertices $\mathsf{a}$ and $\mathsf{d}$. This concludes the proof.
\end{proof}

\begin{proof}[Proof of Theorem \ref{thm:orientedforestsspan}]
It only remains to argue that every budless tight oriented $(m,n)$-graph is a linear combination of oriented budless $(m,n)$-forests.
The proof will proceed by a double induction:\ Firstly, we induct on the total number of internal faces.
Secondly, we induct on the degree, that is, the number of edges, of the smallest internal face.

Observe that internal faces of degree $1$ can be removed using Equation \eqref{eq:lollipop}.
This operation introduces an internal leaf that can be removed by ``pruning'' as described above. In particular, the total number of internal faces is decreased by (at least) $1$.
Internal faces of degree $2$ can be reduced using Equations \eqref{eq:digonbegone}, also decreasing the total number of internal faces by $1$.
More precisely, we replace the digon by a single oriented edge, or a linear combination of oriented edges and two leaves.
The resulting diagrams are not tight so we then need to apply Lemma \ref{lem:tightening} to remove $2$-valent vertices, and subsequently Lemma \ref{lem:pruning} to prune any residual internal leaf.
This process neither increases the total number of internal faces nor the degree of the minimal internal face.
Similarly, internal faces of degree $3$ can be evaluated using the equalities in Equation \eqref{eq:trianglebegone}, also decreasing the total number of internal faces by $1$.
Specifically, we replace the triangle by a trivalent vertex.
Thanks to totality, we can easily ensure that every non-stem edge is oriented.
Once again, the resulting diagram contains $2$-valent vertices, so that we have to invoke Lemmas \ref{lem:tightening} and \ref{lem:pruning}.

Let us now assume that $\mathsf{G}$ is a tight oriented $(m,n)$-graph with no internal leaves whose smallest internal face has degree $\ell\geq 4$.
Pick a path of length $4$ on the boundary of an internal face of smallest degree.
Note that none of these four vertices can be on the boundary of $\mathsf{G}$ given that they all lie on the boundary of an internal face.
Then, thanks to Proposition \ref{prop:length3removal}, we can express $\mathsf{G}$ as a linear combination of tight oriented $(m,n)$-graphs with either fewer internal faces or smaller minimal internal face degree.
Thanks to Lemma \ref{lem:pruning}, we can assume that all of these tight oriented $(m,n)$-graphs are budless.
This concludes our double induction.

Finally, finite generation of the $\mathrm{Hom}$-spaces follows from the well-known fact that there are only finitely many connected trivalent graphs with no internal faces and with a fixed number of vertices on the boundary. Namely, a budless oriented $(m,n)$-forests must be a \emph{boundary connected} oriented $(m,n)$-forest as any component that is not connected to the boundary must have either a leaf or an internal face.
\end{proof}

In particular, every partially oriented graph with no boundary points can be reduced to a scalar. This gives:

\begin{Corollary}
We have $\mathrm{End}^{\Pi}_H(\mathbbm{1})\cong R$.
\end{Corollary}

Applying the above algorithm, we also obtain the following useful identities.

\begin{Corollary}
The following equalities hold in $\Perm^{\Pi}(H,\mu_i)$:
\begin{equation}\label{eq:squarebegone1}
\begin{tikzpicture}[anchorbase, scale=0.8]
\draw[usual] (0,0) -- (0,1) node[pos = 0.5, sloped]{\small $>$};
\draw[usual] (0,0) -- (1,0) node[pos = 0.5, sloped]{\small $>$};
\draw[usual] (0,1) -- (1,1) node[pos = 0.5, sloped]{\small $>$};
\draw[usual] (1,0) -- (1,1) node[pos = 0.5, sloped]{\small $>$};
\draw[usual] (-0.5,-0.5) -- (0,0);
\draw[usual] (1.5,-0.5) -- (1,0);
\draw[usual] (-0.5,1.5) -- (0,1);
\draw[usual] (1.5,1.5) -- (1,1);
\end{tikzpicture}
= 
\begin{tikzpicture}[anchorbase, scale=0.8]
\draw[usual] (-0.5,-0.5) -- (0,0) node[pos = 0.5, sloped]{\small $>$};
\draw[usual] (-0.5,0.5) -- (0,0);
\draw[usual] (0,0) -- (1,0) node[pos = 0.5, sloped]{\small $>$};
\draw[usual] (1,0) -- (1.5,0.5) node[pos = 0.5, sloped]{\small $>$};
\draw[usual] (1,0) -- (1.5,-0.5);
\end{tikzpicture}
+
\begin{tikzpicture}[anchorbase, scale=0.8]
\draw[usual] (-0.5,-0.5) -- (0,0) node[pos = 0.5, sloped]{\small $>$};
\draw[usual] (0.5,-0.5) -- (0,0);
\draw[usual] (0,0) -- (0,1) node[pos = 0.5, sloped]{\small $>$};
\draw[usual] (0,1) -- (-0.5,1.5);
\draw[usual] (0,1) -- (0.5,1.5) node[pos = 0.5, sloped]{\small $>$};
\end{tikzpicture}
-
\begin{tikzpicture}[anchorbase, scale=0.8]
\draw[usual] (-0.5,-0.5) -- (0,0) node[pos = 0.5, sloped]{\small $>$};
\draw[usual] (0.5,-0.5) -- (0,0);
\draw[usual] (0,0) -- (0,1);
\draw[usual] (0,1) -- (-0.5,1.5);
\draw[usual] (0,1) -- (0.5,1.5) node[pos = 0.5, sloped]{\small $>$};
\end{tikzpicture}
\,,
\end{equation}
\begin{equation}\label{eq:squarebegone2}
\begin{tikzpicture}[anchorbase, scale=0.8]
\draw[usual] (0,0) -- (0,1) node[pos = 0.5, sloped]{\small $>$};
\draw[usual] (0,0) -- (1,0) node[pos = 0.5, sloped]{\small $>$};
\draw[usual] (0,1) -- (1,1) node[pos = 0.5, sloped]{\small $<$};
\draw[usual] (1,0) -- (1,1) node[pos = 0.5, sloped]{\small $>$};
\draw[usual] (-0.5,-0.5) -- (0,0);
\draw[usual] (1.5,-0.5) -- (1,0);
\draw[usual] (-0.5,1.5) -- (0,1);
\draw[usual] (1.5,1.5) -- (1,1);
\end{tikzpicture}
=
\begin{tikzpicture}[anchorbase, scale=0.8]
\draw[usual] (-0.5,-0.5) -- (0,0) node[pos = 0.5, sloped]{\small $>$};
\draw[usual] (0.5,-0.5) -- (0,0);
\draw[usual] (0,0) -- (0,1) node[pos = 0.5, sloped]{\small $>$};
\draw[usual] (0,1) -- (-0.5,1.5) node[pos = 0.5, sloped]{\small $<$};
\draw[usual] (0,1) -- (0.5,1.5);
\end{tikzpicture}\,,
\quad
\begin{tikzpicture}[anchorbase, scale=0.8]
\draw[usual] (0,0) -- (0,1) node[pos = 0.5, sloped]{\small $<$};
\draw[usual] (0,0) -- (1,0) node[pos = 0.5, sloped]{\small $>$};
\draw[usual] (0,1) -- (1,1) node[pos = 0.5, sloped]{\small $<$};
\draw[usual] (1,0) -- (1,1) node[pos = 0.5, sloped]{\small $>$};
\draw[usual] (-0.5,-0.5) -- (0,0);
\draw[usual] (1.5,-0.5) -- (1,0);
\draw[usual] (-0.5,1.5) -- (0,1);
\draw[usual] (1.5,1.5) -- (1,1);
\end{tikzpicture}
=
\begin{tikzpicture}[anchorbase, scale=0.8]
\draw[usual] (-0.5,-0.5) -- (0,0);
\draw[usual] (0.5,-0.5) -- (0,0);
\draw[usual] (0,0) -- (0,1);
\draw[usual] (0,1) -- (-0.5,1.5);
\draw[usual] (0,1) -- (0.5,1.5);
\end{tikzpicture}\,.
\end{equation}
\end{Corollary}

\subsection{Interlude:\ Order Schemes}

In the next section, we will describe bases for the planar Delannoy categories.
In order to establish linear independence, we will make use of the canonical monoidal functors $\Phi_i:\Perm^{\Pi}(H,\mu_i)\rightarrow\Perm(H,\mu_i)$ along with a basis of the $i$-th symmetric Delannoy category distinct from the one given in \cite{HS:oligomorphic}.

\begin{Definition}
An \emph{order scheme} $\varsigma = (\sim,\preccurlyeq)$ on a finite set $S$ consists of an equivalence relation $\sim$ on $S$ together with a partial order $\preccurlyeq$ on $S/\sim$.
An order scheme is \emph{maximal} if $\preccurlyeq$ is a total order on $S/\sim$.
\end{Definition}

Let $[n]=\{1,\ldots,n\}$.
The $\mathrm{Hom}$-space $\mathrm{Hom}_H(\mathbbm{1},A^{\otimes n})$ of the $i$-th symmetric Delannoy category $\Perm(H,\mu_i)$ has a canonical basis indexed by maximal order schemes on $[n]$.
Namely, recalling \cite[Definition 6.1]{HS:oligomorphic}, this follows by combining \cite[Proposition 6.6]{CHS:universal} and the discussion of \cite[Section 6.3]{CHS:universal}.
We let $\mathsf{M}(n)$ denote the set of maximal order schemes on $[n]$, and write $\{\mathsf{d}_{\tau}\}_{\tau\in{\mathsf{M}(n)}}$ for the corresponding basis of $\mathrm{Hom}_H(\mathbbm{1},A^{\otimes n})$.
More generally, one can associate an element $\mathsf{b}_{\varsigma}\in\mathrm{Hom}_H(\mathbbm{1},A^{\otimes n})$ to any order scheme $\varsigma$ on $[n]$.
This construction will utilize the following notion from \cite[Section 6.3]{CHS:universal}:

\begin{Definition}
Let $\varsigma = (\sim_{\varsigma},\preccurlyeq_{\varsigma})$ and $\tau= (\sim_{\tau},\preccurlyeq_{\tau})$ be order schemes on the finite set $S$.
We say that $\tau$ \emph{refines} $\varsigma$ if for all $s,t\in S$, the following two conditions are satisfied:
\begin{enumerate}
    \item If $s\sim_{\varsigma} t$, then $s\sim_{\tau} t$.
    \item If $s\not\sim_{\varsigma} t$ and $\overline{s}\preccurlyeq_{\varsigma} \overline{t}$, then  $s\not\sim_{\tau} t$ and $\overline{s}\preccurlyeq_{\tau} \overline{t}$.
\end{enumerate}
\end{Definition}

\noindent Given an order scheme $\varsigma$ on $[n]$, we let $\mathsf{b}_{\varsigma}\in\mathrm{Hom}_H(\mathbbm{1},A^{\otimes n})$ be given by
\begin{equation}\label{eq:changeofbasis}
\mathsf{b}_{\varsigma} := \sum_{\tau}\mathsf{d}_{\tau}\in\mathrm{Hom}_H(\mathbbm{1},A^{\otimes n})\,,
\end{equation}
where the sum ranges over maximal order schemes $\tau$ on $[n]$ that refine $\varsigma$.

The finite set $[n]$ has a \emph{standard} order `$\leq$'.
Given any equivalence relation $\sim$ on $[n]$, we write $\overline{i}$ for the equivalence class of $i\in[n]$ in the quotient $[n]/\sim$.
We will consider the induced \emph{standard} order `$\leq$' on $[n]/\sim$ defined by
$$\overline{i}\leq\overline{j} \Leftrightarrow \min\{a\in[n]\,|\,a\sim i\}\leq\min\{b\in[n]\,|\,b\sim j\}\,.$$

\begin{Definition}
    An order scheme $\varsigma$ on $[n]$ is \emph{standard} if $\overline{i}\preccurlyeq\overline{j}$ implies $\overline{i}\leq\overline{j}$. 
\end{Definition}

\begin{Example}
The order scheme $1\sim 2\not\sim 3$ and $\overline{3}\preccurlyeq \overline{2}$ on $[3]$ is not standard.
The order scheme $1\sim 3\not\sim 2$ on $[3]$ and with no comparison between the two equivalence classes is standard.
\end{Example}

Let $\varsigma$ be an order scheme on $[n]$.
A \emph{predecessor} of $\overline{k}\in [n]/\sim$ is an element $\overline{i}\in [n]/\sim$ such that $\overline{i}\preccurlyeq\overline{k}$, $\overline{i}\neq \overline{k}$, and, for every $\overline{i}\preccurlyeq\overline{j}\preccurlyeq\overline{k}$, either $\overline{i}=\overline{j}$ or $\overline{j}=\overline{k}$.

\begin{Definition}\label{def:separated}
    We say that an order scheme $\varsigma$ on $[n]$ is \emph{separated} if every equivalence class $\overline{k}\in [n]/\sim$ has at most one predecessor.
\end{Definition}

\begin{Example}
The order scheme on $[3]$ with trivial equivalence relation and partial order given by $\overline{1}\preccurlyeq \overline{3}$ and $\overline{2}\preccurlyeq \overline{3}$ is not separated:\ the element $\overline{3}$ has two predecessors.
On the other hand, the order scheme on $[3]$ with trivial equivalence relation and partial order determined by $\overline{1}\preccurlyeq \overline{2}$ and $\overline{1}\preccurlyeq \overline{3}$ is separated.
\end{Example}

Let $\mathsf{SS}(n)$ denote the set of separated standard order schemes on $[n]$.
Consider the subset $\{\mathsf{b}_{\varsigma}\}_{\varsigma\in\mathsf{SS}(n)}$ of $\mathrm{Hom}_H(\mathbbm{1},A^{\otimes n})$.
Our aim will be to show that it is a basis.
In order to do so, we will argue that the change of basis matrix with respect to the basis given by maximal order schemes, as in Equation \eqref{eq:changeofbasis}, is triangular.
This is achieved by suitably indexing the sets $\mathsf{SS}(n)$ and $\mathsf{M}(n)$.
We begin by examining the special case when the equivalence relation is trivial.

\begin{Construction}\label{con:totalstandardseparated}
We exhibit total orders, or indexings, on both the set of total orders on $[m]$ and the set of standard separated partial orders on $[m]$.
In order to do so, it is convenient to put these two sets in bijection with $S_m$, the set of bijections $f:[m]\cong [m]$, see \cite{MR530299} or 
\cite[Proposition 1.5.3]{Stanley1}.

Firstly, given a total order $\preccurlyeq_{\tau}$ on $[m]$, we let $f_{\tau}:[m]\cong [m]$ be defined inductively by:
\begin{align*}
f_{\tau}(k) := & \textrm{ largest element of }
[m] - f_{\tau}([k-1])\textrm{ in the standard order}\\
& \textrm{ that has no predecessor under }\preccurlyeq_{\tau}\textrm{ within the subset}\,.
\end{align*}
More simply put, we have that $f_{\tau}(k)$ is the $k$-th smallest element in $([m],\preccurlyeq_{\tau})$.
In particular, this assignment is manifestly a bijection.
The above formulation is however more convenient for our subsequent purposes.

Secondly, given a separated standard partial order $\preccurlyeq_{\varsigma}$ on $[m]$, we let $f_{\varsigma}:[m]\cong [m]$ be determined inductively as follows:
\begin{align*}
f_{\varsigma}(k) := & \textrm{ largest element of }
[m] - f_{\varsigma}([k-1])\textrm{ in the standard order}\\
& \textrm{ that has no predecessor under }\preccurlyeq_{\varsigma}\textrm{ within the subset}\,.
\end{align*}
This assignment is manifestly injective. It follows that it is bijective given that the two sets have the same cardinality.

Finally, recall that the lexicographic order $\leq$ is a total order on $S_m$.
In particular, it induces total orders on both the set of total orders on $[m]$ and the set of separated standard partial orders on $[m]$ via the above bijections.
\end{Construction}

\begin{Construction}\label{con:basissymmetric}
We now exhibit indexings on the sets $\mathsf{SS}(n)$ and $\mathsf{M}(n)$.
This proceeds in two steps.

Firstly, pick a total ordering of the set of equivalence relations on $[n]$ such that $\sim_1$ is smaller than $\sim_2$ if the quotient $[n]/\sim_1$ has smaller cardinality than the quotient $[n]/\sim_2$.
This induces partial orderings on both $\mathsf{SS}(n)$ and $\mathsf{M}(n)$.

Secondly, we refine the above partial orderings on $\mathsf{SS}(n)$ and $\mathsf{M}(n)$ into total orders.
In order to do so, we only have to compare order schemes with a fixed underlying equivalence relation $\sim$ on $[n]$.
In other words, it suffices to give total orders on both, the set of total orders on $[n]/\sim$, and the set of separated standard partial orders on $[n]/\sim$.
After having identified $([n]/\sim) = [m]$ in the standard orders, we do so by utilizing the total orders introduced above in Construction \ref{con:totalstandardseparated}.
\end{Construction}

\begin{Proposition}\label{prop:changeofbasis}
In the indexings of Construction \ref{con:basissymmetric}, the change of basis matrix between $\{\mathsf{d}_{\tau}\}_{\tau\in{\mathsf{M}(n)}}$ and $\{\mathsf{b}_{\varsigma}\}_{\varsigma\in\mathsf{SS}(n)}$ is upper triangular with $1$'s on the diagonal.
\end{Proposition}
\begin{proof}
Note that the change of basis matrix between $\{\mathsf{d}_{\tau}\}_{\tau\in{\mathsf{M}(n)}}$ and $\{\mathsf{b}_{\varsigma}\}_{\varsigma\in\mathsf{SS}(n)}$ simply records the maximal refinements of separated standard order schemes.
But, refining an order scheme $\varsigma=(\sim,\preccurlyeq)$ on $[n]$ cannot increase the cardinality of $[n]/\sim$.
It follows that the change of basis matrix is block upper triangular with blocks indexed by equivalence relations on $[n]$.

By the discussion of the previous paragraph, it will be enough to show that, for any fixed equivalence relation $\sim$ on $[n]$, the matrix corresponding to the decomposition of a separated standard order scheme with equivalence relation $\sim$ into its maximal refinements with equivalence relation $\sim$ is upper triangular.
In particular, we can identify $[m]=([n]/\sim)$ in the standard orders.

We therefore have to show that, in the indexings of Construction \ref{con:totalstandardseparated}, the matrix recording the total refinements of separated standard partial orders on $[m]$ is upper triangular.
In order to do so, we have to understand what refinement corresponds to in terms of bijections $f:[m]\cong[m]$.
In fact, it is much easier, and suffices for our purposes, to show that if $\tau$ is a total order refining $\varsigma$, then $f_{\tau}\leq f_{\varsigma}$ in the lexicographic order on $S_m$.
This is straightforward to check by induction.
Namely, by construction, $f_{\tau}(1)$ is the minimum of $([m],\preccurlyeq_{\tau})$.
If $\tau$ refines $\varsigma$, then $f_{\tau}(1)$ cannot have a predecessor under $\preccurlyeq_{\varsigma}$, otherwise it would have a predecessor under $\preccurlyeq_{\tau}$.
By the very definition of $f_{\varsigma}(1)$, it follows that $f_{\tau}(1)\leq f_{\varsigma}(1)$ in the standard order on $[m]$ as desired.
Repeating this argument shows that the change of basis matrix is upper triangular.
Moreover, if we fix $\varsigma$ and let $\tau$ be the total order corresponding to $f_{\varsigma}$, it is easy to check that $\tau$ refines $\varsigma$.
It follows that the change of basis matrix has $1$'s on the diagonal.
\end{proof}

\begin{Corollary}\label{cor:nonstandardDelannoy}
The subset $\{\mathsf{b}_{\varsigma}\}_{\varsigma\in\mathsf{SS}(n)}$ of $\mathrm{Hom}_H(\mathbbm{1},A^{\otimes n})$ is a basis.
\end{Corollary}

\subsection{Bases for the Planar Delannoy Categories}

We now give a basis for the $\mathrm{Hom}$-spaces of the planar Delannoy categories over an arbitrary integral domain $R$. 
More precisely, we give a basis of $\mathrm{Hom}^{\Pi}_H(\mathbbm{1},A^{\otimes n})$ indexed by planar separated standard order schemes on $[n]$.
As $A\in\Perm^{\Pi}(H,\mu_i)$ is a dualizable object, this gives bases for all the $\mathrm{Hom}$-spaces of the planar Delannoy categories.
Our discussion does not depend on the type of the planar Delannoy category.

\begin{Definition}
A separated standard order scheme $\varsigma = (\sim,\preccurlyeq)$ on $[n]$ is \emph{planar} if, for every $i<a<j<b$ in $[n]$ with $i\not\sim a\not\sim j\not\sim b$, neither of the following four conditions hold: \begin{enumerate}[label=(\roman*)]
\item $i\sim j$ and $a\sim b$;
\item $i\sim j$ and $a$ is a predecessor of $b$;
\item $i$ is a predecessor of $j$ and $a\sim b$;
\item $i$ is a predecessor of $j$ and $a$ is a predecessor of $b$.
\end{enumerate}
\end{Definition}

\noindent In particular, if $\varsigma$ is a planar standard order scheme on $[n]$, the partition of $[n]$ induced by the equivalence relation $\sim$ is planar, also known as non-crossing.

\begin{Example}
Let us consider the order scheme on $[4]$ given by the trivial equivalence relation and partial order induced by $\overline{1}\preccurlyeq\overline{3}$ and $\overline{2}\preccurlyeq \overline{4}$. It is separated and standard. This order scheme is however not planar.
Likewise, the order scheme on $[4]$ given by the equivalence relation $2\sim 4$ and partial order given by $\overline{1}\preccurlyeq\overline{3}$ is separated and standard, but not planar.

On the other hand, the order scheme on $[4]$ with trivial equivalence relation and partial order induced by $\overline{1}\preccurlyeq \overline{2}\preccurlyeq \overline{3}$ and $\overline{2}\preccurlyeq \overline{4}$ is separated, standard, and planar.
Namely, even though we have both $\overline{1}\preccurlyeq \overline{3}$ and $\overline{2}\preccurlyeq \overline{4}$, the element $\overline{1}$ is not a predecessor of $\overline{3}$. 
\end{Example}

For momentary use, we record the following observation.

\begin{Lemma}\label{lem:observation}
Let $\varsigma$ be a planar separated standard scheme on $[n]$ with $n\geq 2$. Then, one of the following conditions holds: \begin{enumerate}[label=(\alph*)]
    \item There is $2\leq k\leq n$ such that both $\overline{(k-1)}\neq\overline{k}$ and $\overline{(k-1)}\preccurlyeq\overline{k}$ in $[n]/\sim$.
    \item There is $2\leq k\leq n$ such that $(k-1)\sim k$ in $[n]$.
    \item There is $1\leq k\leq n$ such that $k$ is the only element in its equivalence class and $\overline{k}$ cannot be compared to any other element of $[n]/\sim$.
\end{enumerate}
\end{Lemma}

The following construction is the technical heart of this section.

\begin{Construction}\label{con:planarstandard}
We let $\mathsf{PSS}(n)$ denote the set of planar separated standard order schemes on $[n]$.
We now explain how to inductively construct a subset
$\{\mathrm{P}(\varsigma)\}_{\varsigma\in\mathsf{PSS}(n)}$ of $\mathrm{Hom}^{\Pi}_H(\mathbbm{1},A^{\otimes n})$.
If $n=1$, there is a single order scheme on $[1]$, and we let $u\in\mathrm{Hom}^{\Pi}_H(\mathbbm{1},A)$ be the corresponding element.
Let us assume that $n\geq 2$, and let $\varsigma$ be a planar separated standard order scheme on $[n]$.

Let $2\leq k\leq n$ be the \emph{largest} integer such that one of the conditions (a)-(c) of Lemma \ref{lem:observation} is satisfied. Let $\varsigma^{\vee}(k)$ denote the planar separated standard order scheme on $[n-1]$ obtained from $\varsigma$ by removing $k\in[n]$ and reindexing using the standard order.
We proceed differently depending on which condition is satisfied by the largest $k$. 

If condition (a) holds for the largest $k$, then we set 
$$\mathrm{P}(\varsigma):=\left(A^{\otimes (k-2)}\otimes \mathrm{T}_-\otimes A^{\otimes(n-k)}\right)\circ \mathrm{P}(\varsigma^{\vee})\,,$$
where $\mathrm{T}_- := (A\otimes \varphi_-)\circ \Delta:A\rightarrow A\otimes A$ is given by the following diagram
\[\mathrm{T}_- :=
\begin{tikzpicture}[anchorbase, scale=0.5]
\draw[usual] (-1,1) -- (0,0);
\draw[usual,dotted] (1,1) -- (0,0)node[pos = 0.5, sloped]{\small $<$};
\draw[usual] (0,-1) -- (0,0);
\end{tikzpicture}.\]

If condition (b) holds for the largest $k$, then we set
$$\mathrm{P}(\varsigma):=\left(A^{\otimes (k-2)}\otimes \Delta\otimes A^{\otimes (n-k)}\right)\circ \mathrm{P}(\varsigma^{\vee})\,.$$

Finally, if condition (c) holds for the largest $k$, then we set
$$\mathrm{P}(\varsigma):=\left(A^{\otimes (k-1)}\otimes u\otimes A^{\otimes (n-k)}\right)\circ \mathrm{P}(\varsigma^{\vee})\,.$$
\end{Construction}

\begin{Remark}
    We emphasize that in Construction \ref{con:planarstandard}, it is important to use the largest $k$ in our construction, and not the smallest. This asymmetry comes from the asymmetry in the definition of separated, see Definition \ref{def:separated} above.
\end{Remark}

\begin{Example}\label{ex:spanningn=3}
There are $13$ distinct separated standard order schemes on $[3]$, all of which are planar.
We depict the corresponding elements of $\mathrm{Hom}^{\Pi}_H(\mathbbm{1},A^{\otimes 3})$:
$$
\begin{tikzpicture}[anchorbase, scale=0.4]
\draw[usual] (4,0) -- (4,1);
\Int{4}{0};
\draw[usual] (2,0) -- (2,1);
\Int{2}{0};
\draw[usual] (0,0) -- (0,1);
\Int{0}{0};
\end{tikzpicture}\,,
\quad
\begin{tikzpicture}[anchorbase, scale=0.4]
\draw[usual] (4,0) -- (4,1);
\Int{4}{0};
\draw[usual] (0,1) arc(-180:0:1);
\end{tikzpicture}\,,
\quad
\begin{tikzpicture}[anchorbase, scale=0.4]
\draw[usual] (4,0) -- (4,1);
\Int{4}{0};
\draw[usual, dotted] (0,1) arc(-180:0:1)node[pos = 0.5, sloped]{\small $<$};
\end{tikzpicture}\,,
\quad
\begin{tikzpicture}[anchorbase, scale=0.4]
\draw[usual] (2,0) -- (2,1);
\Int{2}{0};
\draw[usual] (4,1) arc(-180:0:1);
\end{tikzpicture}\,,
\quad
\begin{tikzpicture}[anchorbase, scale=0.4]
\draw[usual] (2,0) -- (2,1);
\Int{2}{0};
\draw[usual, dotted] (4,1) arc(-180:0:1)node[pos = 0.5, sloped]{\small $<$};
\end{tikzpicture}\,,
$$
$$
\begin{tikzpicture}[anchorbase, scale=0.4]
\draw[usual] (0,2) arc(-180:0:2);
\draw[usual] (2,2) -- (2,1);
\Int{2}{1};
\end{tikzpicture}\,,
\quad
\begin{tikzpicture}[anchorbase, scale=0.4]
\draw[usual, dotted] (0,2) arc(-180:0:2)node[pos = 0.5, sloped]{\small $<$};
\draw[usual] (2,2) -- (2,1);
\Int{2}{1};
\end{tikzpicture}\,,
\quad
\begin{tikzpicture}[anchorbase, scale=0.4]
\draw[usual] (0,2) arc(-180:-90:2);
\draw[usual] (2,0) arc(-90:0:2);
\draw[usual] (2,0) -- (2,2);
\end{tikzpicture}\,,
\quad
\begin{tikzpicture}[anchorbase, scale=0.4]
\draw[usual] (0,2) arc(-180:-90:2);
\draw[usual, dotted] (2,0) arc(-90:0:2)node[pos = 0.5, sloped]{\small $<$};
\draw[usual] (2,0) -- (2,2);
\end{tikzpicture}\,,
\quad
\begin{tikzpicture}[anchorbase, scale=0.4]
\draw[usual] (0,2) arc(-180:-90:2);
\draw[usual] (2,0) arc(-90:0:2);
\draw[usual, dotted] (2,0) -- (2,2)node[pos = 0.5, sloped]{\small $<$};
\end{tikzpicture}\,,
$$
$$
\begin{tikzpicture}[anchorbase, scale=0.4]
\draw[usual, dotted] (0,2) arc(-180:-90:2)node[pos = 0.5, sloped]{\small $<$};
\draw[usual] (2,0) arc(-90:0:2);
\draw[usual] (2,0) -- (2,2);
\end{tikzpicture}\,,
\quad
\begin{tikzpicture}[anchorbase, scale=0.4]
\draw[usual] (0,2) arc(-180:-90:2);
\draw[usual, dotted] (2,0) arc(-90:0:2)node[pos = 0.5, sloped]{\small $<$};
\draw[usual, dotted] (2,0) -- (2,2)node[pos = 0.5, sloped]{\small $<$};
\end{tikzpicture}\,,
\quad
\begin{tikzpicture}[anchorbase, scale=0.4]
\draw[usual, dotted] (0,2) arc(-180:-90:2)node[pos = 0.5, sloped]{\small $<$};
\draw[usual, dotted] (2,0) arc(-90:0:2)node[pos = 0.5, sloped]{\small $<$};
\draw[usual] (2,0) -- (2,2);
\end{tikzpicture}\,.
$$
We wish to emphasize that the following diagram does not appear in the above list because it corresponds to a standard order that is \textbf{not} separated:
$$
\begin{tikzpicture}[anchorbase, scale=0.4]
\draw[usual, dotted] (0,2) arc(-180:-90:2)node[pos = 0.5, sloped]{\small $<$};
\draw[usual] (2,0) arc(-90:0:2);
\draw[usual, dotted] (2,0) -- (2,2)node[pos = 0.5, sloped]{\small $>$};
\end{tikzpicture}\,.
$$
\end{Example}

It will be convenient to have a more elementary way of producing elements of the subset presented in Construction \ref{con:planarstandard} above.

\begin{Lemma}\label{lem:grafting}
Let $n\geq 1$ and $\varsigma\in\mathsf{PSS}(n)$.
For any $1\leq \ell\leq n$, the elements
$$\big(A^{\otimes (\ell-1)}\otimes\mathrm{T}_-\otimes A^{\otimes (n-\ell)}\big)\circ\mathrm{P}(\varsigma)\in\mathrm{Hom}_H^{\Pi}(\mathbbm{1},A^{\otimes (n+1)})\,,$$
$$\big(A^{\otimes (\ell-1)}\otimes\Delta\otimes A^{\otimes (n-\ell)}\big)\circ\mathrm{P}(\varsigma)\in\mathrm{Hom}_H^{\Pi}(\mathbbm{1},A^{\otimes (n+1)})\,,$$
are equal to elements in the subset $\{\mathrm{P}(\tau)\}_{\tau\in\mathsf{PSS}(n+1)}$.
For any $1\leq \ell\leq n+1$,
$\left(A^{\otimes (\ell-1)}\otimes u\otimes A^{\otimes (n-\ell)}\right)\circ \mathrm{P}(\varsigma)\in\mathrm{Hom}_H^{\Pi}(\mathbbm{1},A^{\otimes (n+1)})$ coincides with an element in the subset $\{\mathrm{P}(\tau)\}_{\tau\in\mathsf{PSS}(n+1)}$.
\end{Lemma}
\begin{proof}
We induct on $n$, and, with fixed $n$, we induct on $\ell$ in decreasing order. 

Let $\varsigma\in\mathsf{PSS}(n)$.
By the definition of $\mathrm{P}(\varsigma)$, we have that $\mathrm{P}(\varsigma)$ is produced from some $\mathrm{P}(\rho)$ with $\rho\in\mathsf{PSS}(n-1)$ by composing with $\mathrm{T}_-$, $\Delta$ or $u$ at the $k$-th boundary point.
By induction, it is enough to show that the double composition of $\mathrm{P}(\rho)$ first by $\mathrm{T}_-$, $\Delta$, or $u$ at the $k$-th boundary point, and then by $\mathrm{T}_-$, $\Delta$, or $u$ at the $\ell$-th boundary point (of $\mathrm{P}(\varsigma)$) is of the form $\mathrm{P}(\tau)$ for some $\tau\in\mathsf{PSS}(n+1)$.

If $\ell \geq k+1$ then this is immediate. If $\ell < k$ (or $\ell \leq k$ if $\mathrm{P}(\varsigma)$ is obtained from $\mathrm{P}(\rho)$ by composing with $u$), then we can swap the order of the two compositions, and so the result follows by induction.

So we need only consider the four cases where $k = \ell$ and the two compositions are with $\Delta$ or $\mathrm{T}_-$.
On the one hand, if the second composition is with $\mathrm{T}_-$, then the claim is immediate from the definition of $\mathrm{P}$ in Construction \ref{con:planarstandard}.
On the other hand, if the second composition is with $\Delta$, then we apply coassociativity of $\Delta$ and induction.
\end{proof}

\begin{Proposition}\label{prop:Noahcomputerbasis}
The subset $\{\mathrm{P}(\varsigma)\}_{\varsigma\in\mathsf{PSS}(n)}$ of $\mathrm{Hom}^{\Pi}_H(\mathbbm{1},A^{\otimes n})$ is spanning.
\end{Proposition}

Thanks to Theorem \ref{thm:orientedforestsspan}, note that the cases $n=0$ and $n=1$ of the above proposition are immediate, and the case $n=2$ follows from totality.
We begin by examining the case $n=3$.

\begin{Lemma}\label{lem:spanningn=3}
The subset $\{\mathrm{P}(\varsigma)\}_{\varsigma\in\mathsf{PSS}(3)}$ of $\mathrm{Hom}^{\Pi}_H(\mathbbm{1},A^{\otimes 3})$ is spanning.
\end{Lemma}
\begin{proof}
In other words, we have to check that the $13$ morphisms depicted above in Example \ref{ex:spanningn=3} span $\mathrm{Hom}^{\Pi}_H(\mathbbm{1},A^{\otimes 3})$.
Thanks to Theorem \ref{thm:orientedforestsspan}, it will be enough to show that every budless oriented $(0,3)$-forests can be expressed as a linear combination of $\{\mathrm{P}(\varsigma)\}_{\varsigma\in\mathsf{PSS}(3)}$.
For oriented $(0,3)$-forests that are not connected, this is easy to see using totality and Notation \ref{not:dashedarrows}.
It will therefore suffice to deal with connected oriented $(0,3)$-forests, of which there are $8$.

Firstly, by way of Equation \eqref{eq:Kriztrivalentintegration}, we have equalities:
$$
\begin{tikzpicture}[anchorbase, scale=0.4]
\draw[usual] (0,2) arc(-180:-90:2)node[pos = 0.5, sloped]{\small $<$};
\draw[usual] (2,0) arc(-90:0:2)node[pos = 0.5, sloped]{\small $>$};
\draw[usual] (2,0) -- (2,2)node[pos = 0.5, sloped]{\small $>$};
\end{tikzpicture}
=
\kappa^i_-
\cdot
\begin{tikzpicture}[anchorbase, scale=0.4]
\draw[usual] (0,1) -- (0,2);
\Int{0}{1};
\draw[usual] (2,1) -- (2,2);
\Int{2}{1};
\draw[usual] (4,1) -- (4,2);
\Int{4}{1};
\end{tikzpicture}\,,
\quad
\begin{tikzpicture}[anchorbase, scale=0.4]
\draw[usual] (0,2) arc(-180:-90:2)node[pos = 0.5, sloped]{\small $>$};
\draw[usual] (2,0) arc(-90:0:2)node[pos = 0.5, sloped]{\small $<$};
\draw[usual] (2,0) -- (2,2)node[pos = 0.5, sloped]{\small $<$};
\end{tikzpicture}
=
\kappa^i_+
\cdot
\begin{tikzpicture}[anchorbase, scale=0.4]
\draw[usual] (0,1) -- (0,2);
\Int{0}{1};
\draw[usual] (2,1) -- (2,2);
\Int{2}{1};
\draw[usual] (4,1) -- (4,2);
\Int{4}{1};
\end{tikzpicture}\,.
$$
The subalgebra property can be used on all the remaining $6$ connected oriented $(0,3)$-forests.
For instance, we have:
$$
\begin{tikzpicture}[anchorbase, scale=0.4]
\draw[usual] (0,2) arc(-180:-90:2)node[pos = 0.5, sloped]{\small $<$};
\draw[usual] (2,0) arc(-90:0:2)node[pos = 0.5, sloped]{\small $<$};
\draw[usual] (2,0) -- (2,2)node[pos = 0.5, sloped]{\small $<$};
\end{tikzpicture}
=
\begin{tikzpicture}[anchorbase, scale=0.4]
\draw[usual] (0,2) arc(-180:-90:2);
\draw[usual] (2,0) arc(-90:0:2)node[pos = 0.5, sloped]{\small $<$};
\draw[usual] (2,0) -- (2,2)node[pos = 0.5, sloped]{\small $<$};
\end{tikzpicture}
=
\begin{tikzpicture}[anchorbase, scale=0.4]
\draw[usual] (0,2) arc(-180:-90:2);
\draw[usual,dashed] (2,0) arc(-90:0:2)node[pos = 0.5, sloped]{\small $<$};
\draw[usual,dashed] (2,0) -- (2,2)node[pos = 0.5, sloped]{\small $<$};
\end{tikzpicture}
+
\begin{tikzpicture}[anchorbase, scale=0.4]
\draw[usual] (0,2) arc(-180:-90:2);
\draw[usual] (2,0) arc(-90:0:2);
\draw[usual,dashed] (2,0) -- (2,2)node[pos = 0.5, sloped]{\small $<$};
\end{tikzpicture}
+
\begin{tikzpicture}[anchorbase, scale=0.4]
\draw[usual] (0,2) arc(-180:-90:2);
\draw[usual,dashed] (2,0) arc(-90:0:2)node[pos = 0.5, sloped]{\small $<$};
\draw[usual] (2,0) -- (2,2);
\end{tikzpicture}
+
\begin{tikzpicture}[anchorbase, scale=0.4]
\draw[usual] (0,2) arc(-180:-90:2);
\draw[usual] (2,0) arc(-90:0:2);
\draw[usual] (2,0) -- (2,2);
\end{tikzpicture}\,.
$$
There are $5$ remaining connected oriented $(0,3)$-forests left to deal with.

By totality, we have:
\begin{equation}\label{eq:technical}
\begin{tikzpicture}[anchorbase, scale=0.4]
\draw[usual] (0,2) arc(-180:-90:2)node[pos = 0.5, sloped]{\small $<$};
\draw[usual] (2,0) arc(-90:0:2);
\draw[usual] (2,0) -- (2,2)node[pos = 0.5, sloped]{\small $>$};
\end{tikzpicture}
=
\begin{tikzpicture}[anchorbase, scale=0.4]
\draw[usual] (0,2) arc(-180:-90:2)node[pos = 0.5, sloped]{\small $<$};
\draw[usual] (2,0) arc(-90:0:2)node[pos = 0.5, sloped]{\small $<$};
\draw[usual] (2,0) -- (2,2)node[pos = 0.5, sloped]{\small $>$};
\end{tikzpicture}
=
\begin{tikzpicture}[anchorbase, scale=0.4]
\draw[usual] (0,2) arc(-180:-90:2)node[pos = 0.5, sloped]{\small $<$};
\draw[usual] (2,0) arc(-90:0:2)node[pos = 0.5, sloped]{\small $<$};
\draw[usual] (2,0) -- (2,2);
\end{tikzpicture}
+
\begin{tikzpicture}[anchorbase, scale=0.4]
\draw[usual] (0,2) arc(-180:0:2)node[pos = 0.5, sloped]{\small $<$};
\draw[usual] (2,2) -- (2,1);
\Int{2}{1};
\end{tikzpicture}
-
\begin{tikzpicture}[anchorbase, scale=0.4]
\draw[usual] (0,2) arc(-180:-90:2)node[pos = 0.5, sloped]{\small $<$};
\draw[usual] (2,0) arc(-90:0:2)node[pos = 0.5, sloped]{\small $<$};
\draw[usual] (2,0) -- (2,2)node[pos = 0.5, sloped]{\small $<$};
\end{tikzpicture}\,.
\end{equation}
As all the diagrams on the right are easily seen to be linear combinations of the elements in $\{\mathrm{P}(\varsigma)\}_{\varsigma\in\mathsf{PSS}(3)}$, so are the diagrams on the left.
Further, thanks to the subalgebra property and totality, we also have:
$$
\begin{tikzpicture}[anchorbase, scale=0.4]
\draw[usual] (0,2) arc(-180:-90:2)node[pos = 0.5, sloped]{\small $>$};
\draw[usual] (2,0) arc(-90:0:2)node[pos = 0.5, sloped]{\small $>$};
\draw[usual] (2,0) -- (2,2)node[pos = 0.5, sloped]{\small $<$};
\end{tikzpicture}
=
\begin{tikzpicture}[anchorbase, scale=0.4]
\draw[usual] (0,2) arc(-180:-90:2)node[pos = 0.5, sloped]{\small $>$};
\draw[usual] (2,0) arc(-90:0:2);
\draw[usual] (2,0) -- (2,2)node[pos = 0.5, sloped]{\small $<$};
\end{tikzpicture}
=
\begin{tikzpicture}[anchorbase, scale=0.4]
\draw[usual] (0,2) arc(-180:-90:2);
\draw[usual] (2,0) arc(-90:0:2);
\draw[usual] (2,0) -- (2,2)node[pos = 0.5, sloped]{\small $<$};
\end{tikzpicture}
+
\begin{tikzpicture}[anchorbase, scale=0.4]
\draw[usual] (2,0) -- (2,1);
\Int{2}{0};
\draw[usual] (4,1) arc(-180:0:1)node[pos = 0.5, sloped]{\small $<$};
\end{tikzpicture}
-
\begin{tikzpicture}[anchorbase, scale=0.4]
\draw[usual] (0,2) arc(-180:-90:2)node[pos = 0.5, sloped]{\small $<$};
\draw[usual] (2,0) arc(-90:0:2);
\draw[usual] (2,0) -- (2,2)node[pos = 0.5, sloped]{\small $<$};
\end{tikzpicture}\,.
$$
The first two $(0,3)$-forests on the right are manifestly linear combinations of elements of $\{\mathrm{P}(\varsigma)\}_{\varsigma\in\mathsf{PSS}(3)}$.
As for the third one, we have thanks to totality:
$$
\begin{tikzpicture}[anchorbase, scale=0.4]
\draw[usual] (0,2) arc(-180:-90:2)node[pos = 0.5, sloped]{\small $<$};
\draw[usual] (2,0) arc(-90:0:2);
\draw[usual] (2,0) -- (2,2)node[pos = 0.5, sloped]{\small $<$};
\end{tikzpicture}
=
\begin{tikzpicture}[anchorbase, scale=0.4]
\draw[usual] (0,2) arc(-180:-90:2)node[pos = 0.5, sloped]{\small $<$};
\draw[usual] (2,0) arc(-90:0:2);
\draw[usual] (2,0) -- (2,2);
\end{tikzpicture}
+
\begin{tikzpicture}[anchorbase, scale=0.4]
\draw[usual] (0,2) arc(-180:0:2)node[pos = 0.5, sloped]{\small $<$};
\draw[usual] (2,2) -- (2,1);
\Int{2}{1};
\end{tikzpicture}
-
\begin{tikzpicture}[anchorbase, scale=0.4]
\draw[usual] (0,2) arc(-180:-90:2)node[pos = 0.5, sloped]{\small $<$};
\draw[usual] (2,0) arc(-90:0:2);
\draw[usual] (2,0) -- (2,2)node[pos = 0.5, sloped]{\small $>$};
\end{tikzpicture}\,.
$$
All of the $(0,3)$-forests on the right are linear combinations of elements in $\{\mathrm{P}(\varsigma)\}_{\varsigma\in\mathsf{PSS}(3)}$.
Namely, for the first two, this is easy, whereas for the third, this follows from Equation \eqref{eq:technical} above.

The remaining $3$ connected oriented $(0,3)$-forests are handled similarly using totality. This concludes the proof.
\end{proof}

\begin{Remark}
    A variant of Lemma \ref{lem:spanningn=3} shows that the planar Delannoy categories satisfy the so-called `exchange relations' that are familiar in the study of planar algebras in subfactor theory \cite{MR1950890,Liu:exchange, LL:forest}. 
\end{Remark}

The general case of Proposition \ref{prop:Noahcomputerbasis} uses the following auxiliary definition.

\begin{Definition}
Let $\mathrm{F}$ be a partially oriented $(0,n)$-forest with $n\geq 2$.
We say that $\mathrm{F}$ is \emph{good} if either there is a leaf on the top boundary of $\mathrm{F}$ or one of the following two connected $(1,2)$-forests is attached to the vertices $k-1$ and $k$ on the top boundary:
$$
\begin{tikzpicture}[anchorbase, scale=0.5]
\draw[usual] (-1,1)node[yshift=1ex]{$k-1$} -- (0,0);
\draw[usual] (1,1)node[yshift=1ex]{$k$} -- (0,0)node[pos = 0.5, sloped]{\small $<$};
\draw[usual] (0,-1) -- (0,0)node[pos = 0.5,left]{$?$};
\end{tikzpicture}\,,
\quad\quad
\begin{tikzpicture}[anchorbase, scale=0.5]
\draw[usual] (-1,1)node[yshift=1ex]{$k-1$} -- (0,0);
\draw[usual] (1,1)node[yshift=1ex]{$k$} -- (0,0);
\draw[usual] (0,-1) -- (0,0)node[pos = 0.5,left]{$?$};
\end{tikzpicture}\,.
$$
Above `$?$' stands for any orientation, or lack thereof.
\end{Definition}

\begin{proof}[Proof of Proposition \ref{prop:Noahcomputerbasis}]
We prove this result by induction on $n$.
Thanks to Theorem \ref{thm:orientedforestsspan}, if $n=0$ or $1$, there is nothing more to be done.
The result for $n=2$ follows from totality, and the case $n=3$ is Lemma \ref{lem:spanningn=3}.
Let us therefore assume that $n\geq 3$, and suppose that we have already proven that $\{\mathrm{P}(\varsigma)\}_{\varsigma\in\mathsf{PSS}(n)}$ spans $\mathrm{Hom}^{\Pi}_H(\mathbbm{1},A^{\otimes n})$.

Let $\mathrm{F}$ be a connected partially oriented $(0,n+1)$-forest.
Thanks to Lemma \ref{lem:grafting} and our inductive hypothesis, it will suffice to check that $\mathrm{F}$ can be expressed as a linear combination of good partially oriented $(0,n+1)$-forests.
Namely, we can apply the following identity to the trivalent vertex on the top boundary whose existence is guaranteed by the fact that $\mathrm{F}$ is good:
$$\begin{tikzpicture}[anchorbase, scale=0.5]
\draw[usual] (-1,1) -- (0,0);
\draw[usual] (1,1) -- (0,0)node[pos = 0.5, sloped]{\small $<$};
\draw[usual] (0,-1) -- (0,0);
\end{tikzpicture}
=
\begin{tikzpicture}[anchorbase, scale=0.5]
\draw[usual] (-1,1) -- (0,0);
\draw[usual, dotted] (1,1) -- (0,0)node[pos = 0.5, sloped]{\small $<$};
\draw[usual] (0,-1) -- (0,0);
\end{tikzpicture}
+
\begin{tikzpicture}[anchorbase, scale=0.5]
\draw[usual] (-1,1) -- (0,0);
\draw[usual] (1,1) -- (0,0);
\draw[usual] (0,-1) -- (0,0);
\end{tikzpicture}\,.$$

If there is a leaf attached to the top boundary of $\mathrm{F}$, then we are done.
Now assume that there is a trivalent vertex between two adjacent vertices on the top boundary of $\mathrm{F}$.
Write $\mathrm{E}$ for the $(1,2)$-forest corresponding to this local configuration.
Using Lemma \ref{lem:spanningn=3}, we find that $\mathrm{E}$ is a linear combination of good $(1,2)$-forests together with the following type:
$$
\begin{tikzpicture}[anchorbase, scale=0.5]
\draw[usual] (-1,1) -- (0,0)node[pos = 0.5, sloped]{\small $<$};
\draw[usual] (1,1) -- (0,0);
\draw[usual] (0,-1) -- (0,0)node[pos = 0.5,right]{$?$};
\end{tikzpicture}\,.
$$
It will therefore suffice to analyse the cases when
\begin{equation}\label{eq:bdrydecomposition}
\mathrm{F} = (A^{\otimes (k-1)}\otimes\mathrm{B}\otimes A^{\otimes (n-k)})\circ\mathrm{G}\in\mathrm{Hom}^{\Pi}_H(\mathbbm{1},A^{\otimes (n+1)})\,,
\end{equation}
for some $1\leq k\leq n$, $\mathrm{G}\in\mathrm{Hom}^{\Pi}_H(\mathbbm{1},A^{\otimes n})$, and $\mathrm{B} := (p_+\otimes A)\circ\Delta$ is depicted by:
$$
\mathrm{B}:=
\begin{tikzpicture}[anchorbase, scale=0.5]
\draw[usual] (-1,1) -- (0,0)node[pos = 0.5, sloped]{\small $<$};
\draw[usual] (1,1) -- (0,0);
\draw[usual] (0,-1) -- (0,0);
\end{tikzpicture}\,.
$$

By induction, we can assume that $\mathrm{G}$ as in Equation \eqref{eq:bdrydecomposition} is of the form $\mathrm{P}(\tau)$ for some $\tau\in\mathsf{PSS}(n)$.
In particular, we may assume that $\mathrm{G}$ is good, and it will suffice to show that, under this hypothesis, $\mathrm{F}$ as given in Equation \eqref{eq:bdrydecomposition}, is good.
We have to distinguish a couple of cases.
Firstly, assume that $\mathrm{G}$ has a leaf on its top boundary.
If this leaf is not connected to $\mathrm{B}$, we are done.
Otherwise, we have:
$$
\begin{tikzpicture}[anchorbase, scale=0.5]
\draw[usual] (-1,1) -- (0,0)node[pos = 0.5, sloped]{\small $<$};
\draw[usual] (1,1) -- (0,0);
\draw[usual] (0,-1) -- (0,0);
\Int{0}{-1};
\end{tikzpicture}
=
\begin{tikzpicture}[anchorbase, scale=0.4]
\draw[usual] (0,1) arc(-180:0:1)node[pos = 0.5, sloped]{\small $<$};
\end{tikzpicture}
=
\begin{tikzpicture}[anchorbase, scale=0.5]
\draw[usual] (-1,1) -- (0,0);
\draw[usual] (1,1) -- (0,0)node[pos = 0.5, sloped]{\small $<$};
\draw[usual] (0,-1) -- (0,0);
\Int{0}{-1};
\end{tikzpicture}\,,
$$
so that we are also done.

Secondly, assume that $\mathrm{G}$ is good and has $\Delta$ on its top boundary.
If $\Delta$ is not connected to $\mathrm{B}$, we are immediately done.
Otherwise, we are contemplating one of the following two local configurations on the left, which can be re-expressed as good ones using coassociativity as shown on the right: 
$$
\begin{tikzpicture}[anchorbase, scale=0.5]
\draw[usual] (-1,1) -- (-2,0);
\draw[usual] (1,1) -- (0,0);
\draw[usual] (-3,1) --(-2,0)node[pos = 0.5, sloped]{\small $<$};
\draw[usual] (-2,0)-- (-1,-1);
\draw[usual] (0,0) -- (-1,-1);
\draw[usual] (-1,-2) -- (-1,-1)node[pos = 0.5,right]{$?$};
\end{tikzpicture}
=
\begin{tikzpicture}[anchorbase, scale=0.5]
\draw[usual] (-1,1) -- (0,0);
\draw[usual] (1,1) -- (0,0);
\draw[usual] (-3,1) --(-2,0)node[pos = 0.5, sloped]{\small $<$};
\draw[usual] (-2,0)-- (-1,-1);
\draw[usual] (0,0) -- (-1,-1);
\draw[usual] (-1,-2) -- (-1,-1)node[pos = 0.5,right]{$?$};
\end{tikzpicture}\,,$$
$$\begin{tikzpicture}[anchorbase, scale=0.5]
\draw[usual] (-1,1) -- (0,0)node[pos = 0.5, sloped]{\small $<$};
\draw[usual] (1,1) -- (0,0);
\draw[usual] (-3,1) --(-2,0);
\draw[usual] (-2,0)-- (-1,-1);
\draw[usual] (0,0) -- (-1,-1);
\draw[usual] (-1,-2) -- (-1,-1)node[pos = 0.5,right]{$?$};
\end{tikzpicture}
=
\begin{tikzpicture}[anchorbase, scale=0.5]
\draw[usual] (-1,1) -- (-2,0)node[pos = 0.5, sloped]{\small $>$};
\draw[usual] (1,1) -- (0,0);
\draw[usual] (-3,1) --(-2,0);
\draw[usual] (-2,0)-- (-1,-1);
\draw[usual] (0,0) -- (-1,-1);
\draw[usual] (-1,-2) -- (-1,-1)node[pos = 0.5,right]{$?$};
\end{tikzpicture}
=
\begin{tikzpicture}[anchorbase, scale=0.5]
\draw[usual] (-1,1) -- (-2,0);
\draw[usual] (1,1) -- (0,0);
\draw[usual] (-3,1) --(-2,0);
\draw[usual] (-2,0)-- (-1,-1);
\draw[usual] (0,0) -- (-1,-1);
\draw[usual] (-1,-2) -- (-1,-1)node[pos = 0.5,right]{$?$};
\end{tikzpicture}
-
\begin{tikzpicture}[anchorbase, scale=0.5]
\draw[usual] (-1,1) -- (-2,0)node[pos = 0.5, sloped]{\small $<$};
\draw[usual] (1,1) -- (0,0);
\draw[usual] (-3,1) --(-2,0);
\draw[usual] (-2,0)-- (-1,-1);
\draw[usual] (0,0) -- (-1,-1);
\draw[usual] (-1,-2) -- (-1,-1)node[pos = 0.5,right]{$?$};
\end{tikzpicture}
+
\begin{tikzpicture}[anchorbase, scale=0.5]
\draw[usual] (-1,1) -- (-1,0.2);
\Int{-1}{0.2};
\draw[usual] (1,1) -- (0,0);
\draw[usual] (-3,1) --(-2,0);
\draw[usual] (-2,0)-- (-1,-1);
\draw[usual] (0,0) -- (-1,-1);
\draw[usual] (-1,-2) -- (-1,-1)node[pos = 0.5,right]{$?$};
\end{tikzpicture}\,.
$$
This completes the second case.

Finally, we only have left to deal with the case when $\mathrm{G}$ is good and has a trivalent vertex of the form $(A\otimes p_-)\circ \Delta$ on its top boundary.
Once again, if this trivalent vertex is not connected to $\mathrm{B}$, we are immediately done.
Otherwise, we are in one of the following two local configurations on the left: 
$$
\begin{tikzpicture}[anchorbase, scale=0.5]
\draw[usual] (-1,1) -- (-2,0);
\draw[usual] (1,1) -- (0,0);
\draw[usual] (-3,1) --(-2,0)node[pos = 0.5, sloped]{\small $<$};
\draw[usual] (-2,0)-- (-1,-1);
\draw[usual] (0,0) -- (-1,-1)node[pos = 0.5, sloped]{\small $<$};
\draw[usual] (-1,-2) -- (-1,-1)node[pos = 0.5,right]{$?$};
\end{tikzpicture}
=
\begin{tikzpicture}[anchorbase, scale=0.5]
\draw[usual] (-1,1) -- (0,0);
\draw[usual] (1,1) -- (0,0)node[pos = 0.5, sloped]{\small $<$};
\draw[usual] (-3,1) --(-2,0)node[pos = 0.5, sloped]{\small $<$};
\draw[usual] (-2,0)-- (-1,-1);
\draw[usual] (0,0) -- (-1,-1);
\draw[usual] (-1,-2) -- (-1,-1)node[pos = 0.5,right]{$?$};
\end{tikzpicture}\,,
$$
\begin{align}
\begin{tikzpicture}[anchorbase, scale=0.5]
\draw[usual] (-1,1) -- (0,0)node[pos = 0.5, sloped]{\small $<$};
\draw[usual] (1,1) -- (0,0);
\draw[usual] (-3,1) --(-2,0);
\draw[usual] (-2,0)-- (-1,-1);
\draw[usual] (0,0) -- (-1,-1)node[pos = 0.5, sloped]{\small $<$};
\draw[usual] (-1,-2) -- (-1,-1)node[pos = 0.5,right]{$?$};
\end{tikzpicture}
&=
\begin{tikzpicture}[anchorbase, scale=0.5]
\draw[usual] (-1,1) -- (0,0)node[pos = 0.5, sloped]{\small $<$};
\draw[usual] (1,1) -- (0,0)node[pos = 0.5, sloped]{\small $<$};
\draw[usual] (-3,1) --(-2,0);
\draw[usual] (-2,0)-- (-1,-1);
\draw[usual] (0,0) -- (-1,-1)node[pos = 0.5, sloped]{\small $<$};
\draw[usual] (-1,-2) -- (-1,-1)node[pos = 0.5,right]{$?$};
\end{tikzpicture}
=
\begin{tikzpicture}[anchorbase, scale=0.5]
\draw[usual] (-1,1) -- (0,0)node[pos = 0.5, sloped]{\small $<$};
\draw[usual] (1,1) -- (0,0)node[pos = 0.5, sloped]{\small $<$};
\draw[usual] (-3,1) --(-2,0);
\draw[usual] (-2,0)-- (-1,-1);
\draw[usual] (0,0) -- (-1,-1);
\draw[usual] (-1,-2) -- (-1,-1)node[pos = 0.5,right]{$?$};
\end{tikzpicture}
-
\begin{tikzpicture}[anchorbase, scale=0.5]
\draw[usual] (-1,1) -- (0,0)node[pos = 0.5, sloped]{\small $<$};
\draw[usual] (1,1) -- (0,0)node[pos = 0.5, sloped]{\small $<$};
\draw[usual] (-3,1) --(-2,0);
\draw[usual] (-2,0)-- (-1,-1);
\draw[usual] (0,0) -- (-1,-1)node[pos = 0.5, sloped]{\small $>$};
\draw[usual] (-1,-2) -- (-1,-1)node[pos = 0.5,right]{$?$};
\end{tikzpicture}
+
\begin{tikzpicture}[anchorbase, scale=0.5]
\draw[usual] (-1,1) -- (0,0)node[pos = 0.5, sloped]{\small $<$};
\draw[usual] (1,1) -- (0,0)node[pos = 0.5, sloped]{\small $<$};
\draw[usual] (-3,1) --(-2,0);
\draw[usual] (-2,0)-- (-1,-1);
\draw[usual] (-1,-2) -- (-1,-1)node[pos = 0.5,right]{$?$};
\end{tikzpicture}\notag\\
&
=
\begin{tikzpicture}[anchorbase, scale=0.5]
\draw[usual] (-1,1) -- (-2,0)node[pos = 0.5, sloped]{\small $>$};
\draw[usual] (1,1) -- (0,0)node[pos = 0.5, sloped]{\small $<$};
\draw[usual] (-3,1) --(-2,0);
\draw[usual] (-2,0)-- (-1,-1);
\draw[usual] (0,0) -- (-1,-1);
\draw[usual] (-1,-2) -- (-1,-1)node[pos = 0.5,right]{$?$};
\end{tikzpicture}
-
\begin{tikzpicture}[anchorbase, scale=0.5]
\draw[usual] (-1,1) -- (0,0);
\draw[usual] (1,1) -- (0,0)node[pos = 0.5, sloped]{\small $<$};
\draw[usual] (-3,1) --(-2,0);
\draw[usual] (-2,0)-- (-1,-1);
\draw[usual] (0,0) -- (-1,-1)node[pos = 0.5, sloped]{\small $>$};
\draw[usual] (-1,-2) -- (-1,-1)node[pos = 0.5,right]{$?$};
\end{tikzpicture}
+
\begin{tikzpicture}[anchorbase, scale=0.5]
\draw[usual] (-1,1) -- (0,0)node[pos = 0.5, sloped]{\small $<$};
\draw[usual] (1,1) -- (0,0)node[pos = 0.5, sloped]{\small $<$};
\draw[usual] (-3,1) --(-2,0);
\draw[usual] (-2,0)-- (-1,-1);
\draw[usual] (-1,-2) -- (-1,-1)node[pos = 0.5,right]{$?$};
\end{tikzpicture}\,.\label{eq:technicaltree}
\end{align}
As demonstrated above, these two local configurations can be re-expressed as a linear combination of good ones using coassociativity, totality, and the subalgebra property.
For the first $(1,3)$-forest on the right in Equation \eqref{eq:technicaltree}, this requires an additional application of totality (as already used in the previous case).
This concludes the inductive step, and therefore the proof altogether.
\end{proof}

We now prove the main theorem of this section.

\begin{Theorem}\label{thm:planarbasis}
Over any integral domain $R$, the subset $\{\mathrm{P}(\varsigma)\}_{\varsigma\in\mathsf{PSS}(n)}$ of $\mathrm{Hom}^{\Pi}_H(\mathbbm{1},A^{\otimes n})$ is a basis.
\end{Theorem}

Thanks to Proposition \ref{prop:Noahcomputerbasis}, it will suffice to show that $\{\mathrm{P}(\varsigma)\}_{\varsigma\in\mathsf{PSS}(n)}$ consists of linearly independent elements.
Up to taking the base change from $R$ to its field of fractions $\mathbbm{k}$, we may assume that we are working over a field. 

We can therefore make use of the canonical pivotal monoidal functor $\Phi_i:\Perm^{\Pi}(H,\mu_i)\rightarrow\Perm(H,\mu_i)$ introduced in Corollary \ref{cor:canonicalfunctor}.

\begin{Proposition}\label{prop:subbasis}
Assume that $R=\mathbbm{k}$ is a field.
The set $\{\mathrm{P}(\varsigma)\}_{\varsigma\in\mathsf{PSS}(n)}$ is mapped through $\Phi_i$ to a set of linearly independent elements. 
\end{Proposition}
\begin{proof}
Thanks to Corollary \ref{cor:nonstandardDelannoy}, it will be enough to show that the canonical pivotal monoidal functor $\Phi_i:\Perm^{\Pi}(H,\mu_i)\rightarrow\Perm(H,\mu_i)$ sends the element $\mathrm{P}(\varsigma)\in\mathrm{Hom}^\Pi_H(\mathbbm{1},A^{\otimes n})$ corresponding to the planar separated standard order $\varsigma$ on $[n]$ from Construction \ref{con:planarstandard} to the corresponding element $\mathsf{b}_\varsigma\in\mathrm{Hom}_H(\mathbbm{1},A^{\otimes n})$.  But, by construction, $\Phi_i(\Delta) = \Delta$, $\Phi_i(u)=u$, and $\Phi_i((A\otimes \varphi_-)\circ\Delta) = (A\otimes \varphi_-)\circ\Delta$.
Translating these diagrams into order schemes immediately gives the desired result. 
\end{proof}

\noindent As a consequence, the next result follows at once:

\begin{Corollary}
Assume that $R=\mathbbm{k}$ is a field.
The canonical pivotal monoidal functor $\Phi_i:\Perm^{\Pi}(H,\mu_i)\rightarrow\Perm(H,\mu_i)$ is faithful.
\end{Corollary}

\begin{Remark}\label{rem:nobraiding}
The planar Delannoy categories do not admit any braiding.
In order to see this, it is convenient to work in the Karoubian envelope $\Perm^{\Pi}(H,\mu_i)^{\kar}$ of the $i$-th planar Delannoy category.
In particular, there are objects $M^{\Pi}_{\pm}$ in $\Perm^{\Pi}(H,\mu_i)^{\kar}$ corresponding to the idempotents $p_{\pm}:A\rightarrow A$.
Let us also use $M_{\pm}:=\Phi_i(M^{\Pi}_{\pm})$ to denote the corresponding objects in the Karoubian envelope of the $i$-th (symmetric) Delannoy category $\Perm(H,\mu_i)^{\kar}$.
One can check that the following two vector subspaces have different dimensions:
$$\Phi_i\left(\mathrm{Hom}^{\Pi}_{H}(M^{\Pi}_{+}\otimes M^{\Pi}_{-},M^{\Pi}_{+}\otimes M^{\Pi}_{-})\right)\subseteq \mathrm{Hom}_{H}(M_{+}\otimes M_{-},M_{+}\otimes M_{-})\,,$$
$$
\Phi_i\left(\mathrm{Hom}^{\Pi}_{H}(M^{\Pi}_{+}\otimes M^{\Pi}_{-},M^{\Pi}_{-}\otimes M^{\Pi}_{+})\right)\subseteq \mathrm{Hom}_{H}(M_{+}\otimes M_{-},M_{-}\otimes M_{+})\,.
$$
This implies that $\Perm^{\Pi}(H,\mu_i)^{\kar}$ cannot admit a braiding.
\end{Remark}

\subsection{Dimension Formula}\label{sec:dimension}

Thanks to Theorem \ref{thm:planarbasis}, the dimension of the $\mathrm{Hom}$-spaces of the planar Delannoy categories coincide with the cardinality of the sets $\mathsf{PSS}(n)$ of planar separated standard order schemes on $[n]$. We now compute the cardinality of these sets.

\begin{Proposition} \label{prop:Catalan2}
The cardinality of $\mathsf{PSS}(n)$ is given by the generalized Catalan numbers $C(2; n)$, see \cite[A064062]{OEIS}. In formulas, we have:
$$|\mathsf{PSS}(n)|=\sum_{k=0}^n \frac{k}{n}\binom{2n-k-1}{n-k}2^{n-k}\,.$$
\end{Proposition}

We need two facts to perform this calculation.
Firstly, let $\mathsf{A}(m)$ be a sequence of finite sets indexed by $m\geq 0$.
We think of an element of $\mathsf{A}(m)$ as a possible label for the finite set $[m]$.
An $\mathsf{A}$-structured non-crossing partition of $[n]$ is a non-crossing partition of $[n]$ for which every part of size $m\geq 1$ is labeled by an element in $\mathsf{A}(m)$.
We use $\mathsf{ANC}(n)$ to denote the set of $\mathsf{A}$-structured non-crossing partitions on $[n]$.
There is a useful relation between the corresponding generating functions.
More precisely, let us write $f(x) = 1 + \sum_{n\geq 1}|\mathsf{ANC}(n)|\cdot x^n$ for the ordinary generating function for $\mathsf{A}$-structured non-crossing partitions, and $g(x) = \sum_{m\geq 0}|\mathsf{A}(m)|\cdot x^m$ for the ordinary generating function for $\mathsf{A}(m)$.
By \cite[Theorem 10.23]{Speicher}, the following relation between power series holds:
\begin{equation}\label{eq:Speicherfunctionalequation}
f(x) = 1 - g(0) + g(xf(x))\,.
\end{equation}
\noindent This can be seen directly by expanding the right-hand side and using that a non-crossing partition consists of its first part together with a non-crossing partition on each of the intervals between elements of the first part.
Note that, if $|\mathsf{A}(m)|=1$ for all $m\geq 0$, then $g(x)= 1/(1-x)$, and the above equality becomes $f(x) = 1 + x f^2(x)$.
This is the recursive relation for the generating function for the Catalan numbers $C_n = |\mathsf{NC}(n)|$.

Secondly, every non-crossing partition $\pi$ of $[n]$ has a \emph{Kreweras complement} $\pi^c$, see, e.g., \cite[Definition 9.21]{Speicher}.
In more detail, consider additional numbers $\{1',\ldots,n'\}$, as well as the total order $1\leq 1'\leq \ldots \leq n\leq n'$ on the set $\{1,1',\ldots,n,n'\}$.
Given a non-crossing partition $\pi$ of $[n]$, its Kreweras complement is the coarsest non-crossing partition $\pi^c$ of $\{1',\ldots,n'\}\cong [n]$ such that $\pi\cup\pi^c$ is a non-crossing partition of $\{1,1',\ldots,n,n'\}$.
A `planar' structure on a non-crossing partition, can often be rephrased in terms of a labeling on each part of its Kreweras complement, and thus these are counted by Speicher's functional equation \eqref{eq:Speicherfunctionalequation}.

\begin{Lemma}
There is a bijection between planar separated standard order schemes $\varsigma = (\sim,\preccurlyeq)$ on $[n]$ and non-crossing partitions $\pi$ of $[n]$ equipped with a labeling of the parts of its Kreweras complement $\pi^c$ by increasing non-crossing forests whose vertices are indexed by the elements of the part.
\end{Lemma}
\begin{proof}
We fix the equivalence relation $\sim$ and let $\pi$ be the corresponding partition.
Let $\varsigma = (\sim,\preccurlyeq)$ be a planar separated standard order scheme on $[n]$.
Observe that if $i,j\in [n]$ are such that $\overline{i}$ is a predecessor of $\overline{j}$ in the partial order $\preccurlyeq$ on $[n]/\sim$, then $i'$ and $j'$ lie in the same part of $\pi^c$.
Then, consider the graph whose vertices are labeled by the elements of $\{1',\ldots,n'\}$ and in which there is an edge between $i'$ and $j'$ if and only if $\overline{i}$ is a predecessor of $\overline{j}$.
This is a forest because $\varsigma$ is separated.
Moreover, it is increasing because $\varsigma$ is standard and non-crossing because $\varsigma$ is planar.
Moreover, by the above observation, every connected component of this forest has labels in a unique part of $\pi^c$.
This construction can be reversed, thereby establishing the desired result.
\end{proof}

\begin{proof}[Proof of Proposition \ref{prop:Catalan2}]
We have just seen that there is a bijection between $\mathsf{PSS}(n)$ and non-crossing partitions of $[n]$ where each part is endowed with an increasing non-crossing forest.
But increasing non-crossing forests are in bijection with non-crossing partitions where each part is endowed with the structure of an increasing non-crossing tree.
Further, increasing non-crossing trees are in bijection (using depth-first ordering) with plane trees which are counted by Catalan numbers $C_{k-1}$ by \cite[Exercise 6.19(e)]{Stanley2}.

Altogether, we aim to count non-crossing partitions, each of whose parts is endowed with a non-crossing partition, each of whose parts is endowed with a plane tree. By Equation \eqref{eq:Speicherfunctionalequation}, we get the following identities between generating functions, where $h$ is the generating function for plane trees (with $h(0)=0$), $g$ for increasing non-crossing forests, and $f$ for $\mathsf{PSS}(n)$:

\[f(x) = g(xf(x))\,, \quad g(x) = 1 + h(xg(x))\,, \quad h = x+h^2\,.\]

\noindent In particular, note that the third equality is simply a shift of the recursive identity satisfied by the Catalan numbers.
Now, since $h(xg) = xg + h(xg)^2$, and $h(xg) = g-1$, we see $g-1 = xg + (g-1)^2$ and thus $g^2 +(x-3)g + 2 = 0$. Similarly we now have $g(xf)^2 + (xf-3)g(xf) + 2  = 0$ and $g(xf) = f$, so $f^2 + (xf-3)f + 2 =0$ and thus $(1+x)f^2 -3 f +2 = 0$. Solving using $f(0)=1$, we obtain:

\[f = \frac{3-\sqrt{1-8x}}{2+2x}\,,\]

\noindent which is the generating function for the generalized Catalan numbers $C(2;n)$, see \cite[A064062]{OEIS}.
\end{proof}

\begin{Remark}\label{rem:moderategrowth}
The symmetric Delannoy categories have super-exponential growth, see \cite[Remark 8.5]{HS:oligomorphic}.
On the other hand, the planar Delannoy categories have exponential growth given that $$C(2;n)\sim \frac{2^{3n+1}}{9\sqrt{\pi n^3}}\,.$$
\end{Remark}

\section{Fiber Functors}\label{sec:fiber}

Throughout this ultimate section, we assume that $R=\mathbbm{k}$ is a field.
We examine the question of which planar Delannoy categories admit monoidal functors to the category of finite-dimensional vector spaces, we call such functors fiber functors (and do not assume faithfulness). More generally, we study functors from the planar Delannoy categories to arbitrary multifusion categories over $\mathbbm{k}$. 

These questions are non-trivial in the planar case, because unlike the symmetric Delannoy categories, the planar Delannoy categories have moderate growth, see Remark \ref{rem:moderategrowth}.
By comparison, over $\mathbb{C}$, Deligne's interpolation category $\Perm(S_t)$ for $t \notin \mathbb{Z}_{\geq 0}$, admits no fiber functor to a tensor category of moderate growth, while its planar subcategory $\Perm^{\Pi}(S_t)$ admits (non-pivotal) fiber functors to $\mathrm{Vec}$ whenever $t = (q+q^{-1})^2$ for some $q\in\mathbb{C}^{\times}$.
Explicit examples of such fiber functors come from the standard fiber functor
for $SU(2)_q$ (see also \cite{Bichon}).
More precisely, these correspond to the special Frobenius algebra $M_2$ of $2$-by-$2$-matrices with Frobenius trace $\varepsilon(-) = (q+q^{-1})\,\mathrm{Tr}(D\cdot -)$ with $D$ the diagonal matrix $(q,q^{-1})$.

\subsection{Absence of Fiber Functors in Types 1, 2, and 3}

Following \cite{EGNO}, a multifusion category is a finite semisimple $\mathbbm{k}$-linear monoidal category that has duals. In particular, the monoidal unit is not assumed to be a simple object.
We will prove the following result.

\begin{Theorem}\label{thm:notensorfunctorMULTI}
Assume that $\mathbbm{k}$ is a field of characteristic zero.
Then, there is no monoidal functor from the first, second, or third planar Delannoy category to any multifusion category.
\end{Theorem}

\begin{Corollary}\label{cor:notensorfunctorVEC}
Assume that $\mathbbm{k}$ is a field of characteristic zero.
Then, there is no fiber functor from the first, second, or third planar Delannoy category to the category of finite-dimensional vector spaces.
\end{Corollary}

We shall make many reductions.
We begin by the following observation.

\begin{Lemma}
There is a monoidal functor
$$\Psi:\Perm^{\Pi}(H,\mu_2)\rightarrow\Perm^{\Pi}(H,\mu_1)^{\kar}\,,$$
from the second planar Delannoy category to the Karoubi envelope of the first planar Delannoy category.
\end{Lemma}
\begin{proof}
Let $A$ denote the universal Kriz algebra of type $1$ in $\Perm^{\Pi}(H,\mu_1)$.
This is also the universal Delannic algebra of type $1$.
Then, $A\oplus \mathbbm{1}$
is a Delannic algebra of type $2$ thanks to Lemma \ref{lem:lexicographicsum}, and provides the desired monoidal functor.
\end{proof}

\noindent Given that $\Perm^{\Pi}(H,\mu_2)\simeq\Perm^{\Pi}(H,\mu_3)$, it will therefore suffice to prove Theorem \ref{thm:notensorfunctorMULTI} for the second planar Delannoy category $\Perm^{\Pi}(H,\mu_2)$.

Furthermore, observe that, by base change, we may assume without loss of generality that $\mathbbm{k}$ is algebraically closed.
Let $\mathcal{C}$ be a multifusion category.
Thanks to the discussion in \cite[Section 7.23]{EGNO}, there exists a tensor functor
$$\mathcal{C}\rightarrow E\text{-}\mathrm{bimod}_{\mathbbm{k}}\text{-}E\,,$$
for some finite semisimple commutative $\mathbbm{k}$-algebra $E = \oplus_{j=1}^q \mathbbm{k}$.
Consequently, if there exists a monoidal functor $\Perm^{\Pi}(H,\mu_2)\rightarrow\mathcal{C}$, then there also exists a monoidal functor $\Perm^{\Pi}(H,\mu_2)\rightarrow E\text{-}\mathrm{bimod}_{\mathbbm{k}}\text{-}E$.

Towards a contradiction, let $$F:\Perm^{\Pi}(H,\mu_2)\rightarrow E\text{-}\mathrm{bimod}_{\mathbbm{k}}\text{-}E$$
be a monoidal functor.
It follows that $B := F(A)$ is a special Frobenius algebra of dimension $0$ in the multifusion category $E\text{-}\mathrm{bimod}_{\mathbbm{k}}\text{-}E$.
In particular, we have that $B$ is a $\mathbbm{k}$-algebra equipped with an algebra homomorphism $\iota:E\hookrightarrow B$ as well as a morphism of $E$-$E$-bimodules
\begin{equation}\label{eq:multicharacter}
\varphi: B \twoheadrightarrow E\quad\textrm{such that}\quad \varphi\circ\iota = 0\,.
\end{equation}
Moreover, given that $E$ is canonically a special Frobenius algebra with functional $\tau:E\rightarrow\mathbbm{k}$ determined by $$\tau(e_1,\ldots,e_q)=e_1+\ldots+e_q\,,$$
the underlying $\mathbbm{k}$-algebra of $B$ inherits a special Frobenius structure with functional $\epsilon:=\tau\circ\varphi:B\rightarrow\mathbbm{k}$.

It follows from the above discussion that the underlying $\mathbbm{k}$-algebra of $B$ is a special Frobenius algebra of dimension $0$.
In particular, this $\mathbbm{k}$-algebra is finite semisimple, so that there is an isomorphism of $\mathbbm{k}$-algebras
$$B\cong \bigoplus_{i=1}^n\mathrm{End}(V_i)\,,$$
for some finite-dimensional vector spaces $V_1,\ldots,V_n$. We also write $V:=\oplus_iV_i$.
In addition, the Frobenius functional $\epsilon=\tau\circ\varphi:B\rightarrow\mathbbm{k}$ can be expressed as
\begin{equation}\label{eq:Froebniusfunctional}
\epsilon(b) = \sum_{i=1}^n\mathrm{Tr}_{V_i}(c_i\cdot b)\quad\textrm{for some}\quad c_i\in\mathrm{GL}(V_i)\,.
\end{equation}
Given that $B$ is special Frobenius, we must have $\mathrm{Tr}_{V_i}(c^{-1}_i) = 1$ for $i=1,\ldots,n$, see, e.g.\ \cite[Proposition 3.3]{MR:Frobenius}. Writing $c:=(c_1,\ldots,c_n)\in B$, we therefore have
\begin{equation}\label{eq:contradiction}
\mathrm{Tr}_V(c^{-1}) = n\,.
\end{equation}

We need to analyze the structure of the Kriz algebra $B=F(A)$ a little more closely.
We collect the relevant properties in the next result.

\begin{Lemma}
Let $B$ be a Kriz algebra of type $2$ in a multifusion category $\mathcal{C}$.
Write $B_{\pm}\subset B$ for the subobjects corresponding to the idempotents $p_{\pm}$.
Then, the subobject $B_-\subset B$ is a subalgebra of $B$ that lies in the kernel of the counit $\varepsilon:B\rightarrow\mathbbm{1}$.
Moreover, there is an isomorphism $B\cong B_+\oplus B_-$ in $\mathcal{C}$.
\end{Lemma}
\begin{proof}
Thanks to the subalgebra property, it will suffice to show that $B_-$ contains the unit of $B$.
But, by definition, we have $p_{\mp}\circ u = \kappa_{\pm}^2\cdot u$.
We therefore find that $p_-\circ u = u$, so that $B_-$ is a unital subalgebra, and $\varepsilon\circ p_- =0$, so that $B_-$ lies in the kernel of the counit $\varepsilon$.

For the second part, observe that $p_-$ and $p_+ - (u\circ\varepsilon)$ are orthogonal idempotents on $A$ by Equation \eqref{eq:Krizbivalentintegration}.
By totality, it will therefore suffice to check that $p_+ - (u\circ\varepsilon)$ is isomorphic as an idempotent to $p_+$.
This follows from the next two equalities:
$$p_+\circ \big(p_+ - (u\circ\varepsilon)\big) = p_+\,,\quad \big(p_+ - (u\circ\varepsilon)\big)\circ p_+=p_+ - (u\circ\varepsilon)\,.$$
\end{proof}

\noindent As a consequence of the above lemma, we find that $B_-$ is a unital subalgebra of $B$ lying in the kernel of the counit.
Moreover, given that $B_+$ and $B_-$ are dual to each other, we also find that
$$\mathrm{dim}(B_-) = \mathrm{dim}(B)/2\,.$$
By the above discussion, see in particular Equation \eqref{eq:contradiction}, in order to conclude the proof of Theorem \ref{thm:notensorfunctorMULTI}, it will be enough to establish the next statement:

\begin{Proposition}\label{prop:nonexistence}
Let $\mathbbm{k}$ be an algebraically closed field.
Let also $B= \oplus_{i=1}^n\mathrm{End}(V_i)$ be a finite semisimple algebra with Frobenius functional $\epsilon (-) = \mathrm{Tr}_V(c\cdot -):B\rightarrow\mathbbm{k}$ determined by an invertible element $c\in B$.
If there exists a (unital) subalgebra $B_-$ of $B$ that lies in the kernel of $\epsilon$ and has dimension $\mathrm{dim}(B_-) = \mathrm{dim}(B)/2$, then we have $\mathrm{Tr}_V(c^{-1}) = 0$.
\end{Proposition}

We begin by recording the following observation.

\begin{Lemma}\label{lem:technical}
The element $c\in B$ corresponding to the Frobenius functional $\epsilon$ as in Equation \eqref{eq:Froebniusfunctional} normalizes $B_-$.
\end{Lemma}
\begin{proof}
For any $a,b\in B_-$, we have $$\mathrm{Tr}_V(c\cdot a\cdot b)=\epsilon(a\cdot b) = 0=\epsilon(b\cdot a)=\mathrm{Tr}_V(c\cdot b\cdot a) =\mathrm{Tr}_V(b\cdot a\cdot c)$$ as both $a\cdot b,\,b\cdot a\in B_-$.
Thus, if $K\subset B$ denotes the orthogonal complement of $B_-\subset B$ with respect to the standard trace $\mathrm{Tr}_V$ on $B$, the above equalities show that $c\cdot B_-\subseteq K$ and $B_-\cdot c\subseteq K$.
But $\mathrm{dim}(B_-)=\mathrm{dim}(B)/2$, so that, by non-degeneracy of $\mathrm{Tr}_V$, we have $\mathrm{dim}(K)=\mathrm{dim}(B)/2$, and therefore $c\cdot B_-= K=B_-\cdot c$.
It follows immediately that $c\cdot B_-\cdot c^{-1} = B_-$, that is, $c$ normalizes $B_-$.
\end{proof}

The proof of Proposition \ref{prop:nonexistence} will rely on a technical result.
In order to state it, we must first introduce some notation.
Thanks to the previous lemma, the automorphism $\sigma$ of $B$ given by $b\mapsto c\cdot b\cdot c^{-1}$ preserves $B_-$.
The automorphism $\sigma$ also preserves the radical $\mathfrak{n}$ of the $\mathbbm{k}$-algebra $B_-$, and therefore descends to an automorphism of the quotient $\mathbbm{k}$-algebra $S:=B_-/\mathfrak{n}$.
In particular, the action of $\sigma$ partitions simple $S$-modules into orbits $\mathcal{O}$.
For any orbit $O\in\mathcal{O}$, let $\ell_O$ denote the cardinality of the orbit $O$, and let $d_O$ denote the dimension of a simple $S$-module in the orbit $O$.

Let us consider the following filtration on the $B_-$-module $V=\oplus_iV_i$:
\begin{equation}\label{eq:filtrationV}
V\supseteq \mathfrak{n} V \supseteq \mathfrak{n}^2V\supseteq \ldots \supseteq 0\,.
\end{equation}
Given that $V$ is a faithful $B_-$-module, the associated graded $\mathrm{gr}V$ is a faithful $S$-module.
For any orbit $O\in\mathcal{O}$, we write $m_O$ for the multiplicity in $\mathrm{gr}V$ of any simple $S$-module in $O$.
We have to show that the multiplicity $m_O$ is well-defined.
As $c\in B$ normalizes $B_-$, the left action of $c$ on $V$ preserves the above filtration.
Further, the induced action of $c$ on $\mathrm{gr}V$ induces an isomorphism of $S$-modules between $\mathrm{gr}V$ and $_{\sigma}(\mathrm{gr}V)$, the $S$-module obtained by twisting the action via $\sigma$. Well-definedness of $m_O$ follows readily.
For use below, let us also record that, as $\mathrm{gr}V$ is a faithful $S$-module, we have $m_O\geq 1$ for every orbit $O\in\mathcal{O}$.

\begin{Lemma}
We have:
\begin{equation}\label{eq:technicalheart}
0\leq\sum_{O\in\mathcal{O}}\ell_Od^2_O(2-\ell_Om_O)\,.
\end{equation}
\end{Lemma}
\begin{proof}
Consider the following descending filtration on the $B_-$-module $V_i$:
\begin{equation}\label{eq:filtrationVi}
V_i\supseteq \mathfrak{n} V_i \supseteq \mathfrak{n}^2V_i\supseteq \ldots \supseteq 0\,.
\end{equation}
For any $k\geq 0$ and $i=1,\ldots,n$, we set
$$t^k_i:=\mathrm{dim}\left(\mathfrak{n}^kV_i/\mathfrak{n}^{k+1}V_i\right)\,.$$
We claim that
\begin{equation}\label{eq:technicaldimension}
\mathrm{dim}\,\mathfrak{n}\leq \sum_{i=1}^n\sum_{k<l}t^k_it^l_i = \frac{1}{2}\sum_{i=1}^n\Big((\mathrm{dim} V_i)^2 - \sum_{k}(t^k_i)^2\Big)\,.
\end{equation}
Namely, we have that $V$ is a faithful $B_-$-module, so that $B_-$ embeds faithfully into $\oplus_{i=1}^n\mathrm{End}(V_i)$. Moreover, the action of $\mathfrak{n}$ on $V_i$ strictly increases the filtration degree. It follows that $\mathfrak{n}$ maps to the subalgebra of $\mathrm{End}(V_i)$ consisting of block strictly upper triangular matrices. This proves the claim.

We shall need another inequality.
Let $m_{O,i}^k$ denote the multiplicity of a simple $S$-module within the orbit $O\in\mathcal{O}$ in the $S$-module $\mathfrak{n}^kV_i/\mathfrak{n}^{k+1}V_i$.
Well-definedness of $m_{O,i}^k$ follows by an argument analogous to that used for $m_{O}$.
We therefore have $t_i^k= \sum_O\ell_Od_Om_{O,i}^k$, from which it follows that
\begin{equation}\label{eq:technicaldimension2}
\sum_{i=1}^n\sum_{k}(t^k_i)^2 \geq \sum_{i=1}^n\sum_{k}\sum_{O\in\mathcal{O}}(\ell_Od_O)^2m_{O,i}^k= \sum_{O\in\mathcal{O}}(\ell_Od_O)^2m_O\,.
\end{equation}
Additionally, there are equalities as follows:
$$\mathrm{dim}\,B_- = \mathrm{dim}\,S + \mathrm{dim}\,\mathfrak{n}\quad\mathrm{and}\quad \mathrm{dim}\,S = \sum_{O\in\mathcal{O}}\ell_Od_O^2\,.$$
Combining these with the inequalities of Equations \eqref{eq:technicaldimension} and \eqref{eq:technicaldimension2}, we find:
\begin{align*}
\mathrm{dim}\,B_- &= \mathrm{dim}\,S + \mathrm{dim}\,\mathfrak{n}\\
&\leq \sum_{O\in\mathcal{O}}\ell_Od_O^2 + \frac{1}{2}\sum_{i=1}^n\Big((\mathrm{dim} V_i)^2 - \sum_{k}(t^k_i)^2\Big)\\
&\leq \sum_{O\in\mathcal{O}}\big(\ell_Od_O^2-\frac{1}{2}(\ell_Od_O)^2m_O\big) + \frac{1}{2}\sum_{i=1}^n(\mathrm{dim} V_i)^2\\
&=\sum_{O\in\mathcal{O}}\big(\ell_Od_O^2-\frac{1}{2}(\ell_Od_O)^2m_O\big) + \frac{1}{2}\mathrm{dim}\,B\,.
\end{align*}
Recalling that $\mathrm{dim}(B_-)=\mathrm{dim}(B)/2$, it is clear that we have obtained the desired inequality, concluding the proof.
\end{proof}

We begin by analyzing the trace of $c$ on the isotypical component corresponding to an orbit of size $1$.

\begin{Lemma}\label{lem:technicaltrace}
Let $O\in\mathcal{O}$ be an orbit of size $1$ with corresponding simple $S$-module $M$.
Let $U$ denote the isotypical component of $M$ in $\mathrm{gr} V$.
Then, for all $s\in S$, we have
$$\mathrm{Tr}_U(c\cdot s) = 0\,.$$
\end{Lemma}
\begin{proof}
Note that $U$ is stable under the action of $c$ on $V$ as the orbit $O$ has size $1$.
Let $e_M$ denote the central idempotent corresponding to the simple $S$-module $M$.
In particular, we have $U = e_M\cdot \mathrm{gr} V$ but also
$$\mathrm{Tr}_U(c\cdot s) = \mathrm{Tr}_{\mathrm{gr} V}(c\cdot s\cdot e_M)\,.$$
Let now $\overline{e_M}\in B_-$ denote a lift of $e_M\in S$, and $\overline{s}\in B_-$ denote a lift of $s\in S$.
The actions of $\overline{e_M}$ and $\overline{s}$ on $V$ preserve the filtration, so that
$$\mathrm{Tr}_{\mathrm{gr} V}(c\cdot s\cdot e_M) = \mathrm{Tr}_{V}(c\cdot \overline{s}\cdot \overline{e_M})\,.$$
Finally, it follows from Equation \eqref{eq:Froebniusfunctional}, and our assumption that $B_-$ lies in the kernel of $\epsilon$, that
$$\mathrm{Tr}_{V}(c\cdot \overline{s}\cdot \overline{e_M})= \epsilon(\overline{s}\cdot\overline{e_M}) = 0\,.$$
Putting the above equalities together concludes the proof.
\end{proof}

\begin{proof}[Proof of Proposition \ref{prop:nonexistence}]
In order to compute $\mathrm{Tr}_V(c^{-1})$, it will be enough to compute the trace of $c^{-1}$ on $\mathrm{gr} V$.
To this end, we will consider the decomposition of $\mathrm{gr} V$ induced by the orbits $O\in\mathcal{O}$.

We begin by considering orbits of size $1$.
Such an orbit corresponds to a simple $S$-module $M$ that is fixed under the action of $\sigma$.
In other words, we have that $M$ is the simple $S$-module corresponding to a simple factor $R:=\mathrm{End}(M)$ of $S$ that is stable under the action of $\sigma$.
By the Skolem-Noether theorem, there exists an invertible element $s\in R$ such that
\begin{equation}\label{eq:SkolemNoether}
\sigma(r) = s\cdot r \cdot s^{-1}\quad \textrm{for all}\quad r\in \mathrm{End}(M)\,.
\end{equation}
Let us now consider $U$, the isotypic component of the simple $S$-module $M$ in $\mathrm{gr} V$.
As $S$-modules, we have $U\cong M\otimes W$, where $W$ is a finite-dimensional vector space of dimension $m_M$.
Given that $M$ is fixed under $\sigma$, the action of $c\in B$ on $\mathrm{gr} V$ can be restricted to $U$.
Moreover, it follows from Equation \eqref{eq:SkolemNoether} that the linear isomorphism $u\mapsto s^{-1}\cdot c\cdot u$ of $U$ commutes with the left action of $R$ on $U$.
Given that the commutant of $R=\mathrm{End}(M)$ in $\mathrm{End}(U)$ is $\mathrm{End}(W)$, we find that there exists $g\in \mathrm{GL}(W)$ such that
$$c\cdot r\cdot u = (\left(s\cdot r)\otimes g\right)\cdot u\quad \textrm{for all}\quad r\in R\,,\  u\in U\,.$$
Thus, for every $r\in R$, we have
$$\mathrm{Tr}_U(c\cdot r) = \mathrm{Tr}_M(s\cdot r)\cdot\mathrm{Tr}_W(g)\,.$$
It follows from Lemma \ref{lem:technicaltrace} that the left hand-side vanishes for all $r\in R$.
But the functional $\mathrm{Tr}_M(s\cdot -)$ is non-zero, so that we must have $\mathrm{Tr}_W(g)=0$.
Given that $g$ is invertible and has zero trace, it follows that $\mathrm{dim}(W)=m_M\geq 2$.

As a consequence of the discussion of the preceding paragraph, we find that there are no orbits that both have size $1$ and multiplicity $1$ in $\mathrm{gr} V$.
Any orbit $O$ therefore satisfies $\ell_Om_O\geq 2$, and must contribute non-positively to the right hand-side of Equation \eqref{eq:technicalheart}.
Thus, in order for the inequality in Equation \eqref{eq:technicalheart} to be respected, we must have that $\ell_Om_O = 2$ for any orbit $O$.

We are finally ready to compute the trace of $c^{-1}$ on $\mathrm{gr} V$. Firstly, assume that $\ell_O = 1$ and $m_O = 2$.
Then, the orbit $O$ consists of a unique simple $S$-module $M$. As above, we write $U$ for its isotypical component in $\mathrm{gr} V$. Under the isomorphism $U\cong M\otimes W$, we have seen that the restriction of the action of $c$ to $U$ is identified with $s\otimes g$ with $s\in S$ invertible and $g\in \mathrm{GL}(W)$ satisfying $\mathrm{Tr}_W(g)=0$.
Moreover, by assumption $m_O=2$, in other words, $W$ has dimension $2$, so that we also have $\mathrm{Tr}_W(g^{-1})=0$, whence
$$\mathrm{Tr}_U(c^{-1}) = \mathrm{Tr}_M(s^{-1})\mathrm{Tr}_W(g^{-1}) = 0\,.$$
Finally, if $\ell_O=2$ and $m_O=1$, then the action of $c^{-1}$ permutes the two simple $S$-module in the orbit. It follows that the trace of $c^{-1}$ on the isotypical components in this orbit must vanish. This concludes the proof.
\end{proof}

We expect that Theorem \ref{thm:notensorfunctorMULTI} can be generalized to fields of arbitrary characteristic. We leave this problem as an open question for the interested reader. 

\begin{Question}
Assume that $R=\mathbbm{k}$ is a field of positive characteristic.
Does there exist a monoidal functor from $\Perm^{\Pi}(H,\mu_1)$ to the category of finite-dimensional vector spaces?
\end{Question}

\begin{Remark}
We note that Proposition \ref{prop:nonexistence} applies in all characteristics, and thereby provides some constraints on $n$, the number of simple summands of the finite semisimple $\mathbbm{k}$-algebra $B$ that would correspond to a putative monoidal functor $\Perm^{\Pi}(H,\mu_1)\rightarrow\mathrm{Vec}$. More precisely, we must have that $n\equiv -1\mod p$, where $p$ denotes the characteristic of $\mathbbm{k}$.
Namely, this follows by applying Proposition \ref{prop:nonexistence} to $B\oplus\mathbbm{1}$.
In particular, so as to address the above question when $p\neq 2$, it would, for instance, suffice to show that $B$ must be simple.
\end{Remark}

\subsection{Kriz Algebras of Type 4 in Vector Spaces}\label{suc:Kriz4}

We show that the planar fourth Delannoy category has many (non-pivotal) fiber functors to the category of finite-dimensional vector spaces.
Throughout we shall assume that $R=\mathbbm{k}$ is a field for convenience, but virtually all of our constructions make sense integrally.

\begin{Construction}\label{con:standardfiber}
Let $n\geq 1$ be a positive natural number, and write $N=2n+1$.
Consider the $\mathbbm{k}$-algebra $M_N$ of $N$-by-$N$-matrices.

We shall equip $M_N$ with the structure of a Frobenius algebra.
In order to do so, let $d$ be the following diagonal $N$-by-$N$ matrix:
$$d:=\mathrm{diag}(+1,-1,+1,\ldots,+1,-1,+1)\,.$$
We consider the Frobenius functional $\epsilon:M_N\rightarrow \mathbbm{k}$ determined by
$$\epsilon(a) := \mathrm{Tr}(d\cdot a)\  \textrm{for all}\ a\in M_N\,.$$
The above Frobenius structure on $M_N$ is special as $\mathrm{Tr}(d^{-1}) = \mathrm{Tr}(d) = +1$.
The corresponding comultiplication $\Delta$ is given on elementary matrices by:
$$\Delta(E_{ij}) = \sum_{k=1}^{2n+1} E_{ik}\otimes \left(d\cdot E_{kj}\right)\,.$$

Additionally, we equip $M_N$ with two distinguished subalgebras:
Let $M_N^+$ denote the subalgebra of $M_N$ whose elements are upper triangular matrices $(t_{ij})_{1\leq i,j\leq N}$ such that
$$t_{11} = t_{22},\, \ldots, \, t_{(2n-1),(2n-1)} = t_{2n,2n}\,.$$
A basis for $M_N^+$ is given by the elementary matrices $E_{ij}$ with $i<j$ together with the identity matrix $I$ and the following matrices: 
\begin{equation}\label{eq:basisMplus}
E^+_1:=E_{11}+E_{22},\,\ldots,\, E^+_{2n-1}:=E_{(2n-1),(2n-1)} + E_{2n,2n}\,.
\end{equation}
Let also $M_N^-$ denote the subalgebra of $M_N$ whose elements are lower triangular matrices $(t_{ij})_{1\leq i,j\leq N}$ such that
$$t_{22} = t_{33},\, \ldots, \, t_{2n,2n} = t_{(2n+1),(2n+1)}\,.$$
A basis for $M_N^-$ is given by $E_{ij}$ with $i>j$ together with the identity matrix $I$ and the following matrices:
\begin{equation}\label{eq:basisMminus}
E_2^-:=E_{22}+E_{33},\,\ldots,\, E_{2n}^-:=E_{2n,2n} + E_{(2n+1),(2n+1)}\,.
\end{equation}
We write $p_+$ and $p_-$ for the idempotent endomorphisms of $M_N$ given by the projections onto $M_N^+$ and $M_N^-$ determined by the above bases.
\end{Construction}

\begin{Theorem}\label{thm:fourthfiberfunctors}
Let $N\geq 1$ be an odd positive integer.
The special Frobenius algebra $(M_N,\epsilon)$ in $\mathrm{Vec}$ equipped with the idempotents $p_+$ and $p_-$ is a Kriz algebra of type $4$.
\end{Theorem}
\begin{proof}
We have to show that the idempotents $p_+$ and $p_-$ are swapped by duality, that they satisfy the totality axiom, the subalgebra property, are uniform, and satisfy the lollipop axiom.

Firstly, given that $M_N^+$ and $M_N^-$ are subalgebras, the subalgebra property is immediate.
We move on to establishing uniformity.
Manifestly, the only matrix in our basis of $M_N^+$ that has non-zero evaluation under the Frobenius functional is the identity matrix. In this case, we have $\epsilon(I) = \mathrm{Tr}(d)=+1$.
This shows that $\epsilon\circ p_+ =\epsilon$. The equality $\epsilon\circ p_- = \epsilon$ follows from a similar argument.
Moreover, the totality axiom follows immediately from the definitions of $p_+$ and $p_-$.
In order to check the symmetry axiom, note that, by direct inspection, we have
$$\epsilon\circ m\circ (p_{\pm}\otimes p_{\pm}) = \epsilon\otimes\epsilon\,.$$
Combining the above equalities with the totality axiom, we find that
$$\epsilon\circ m\circ (p_{\pm}\otimes \mathrm{id}) = \epsilon\circ m\circ (p_{\pm}\otimes p_{\mp}) = \epsilon\circ m\circ (\mathrm{id}\otimes p_{\mp})\,.$$
This establishes the symmetry axiom.

Finally, it remains to check the lollipop equations.
In order to do so, we must understand how the projections $p_{\pm}$ act on the diagonal matrices $E_{ii}$.
In other words, we must write $E_{ii}$ as a linear combination of $I$ and the diagonal matrices in Equations \eqref{eq:basisMplus} and \eqref{eq:basisMminus}.
A quick computation returns $$E_{2i+1,2i+1} = I - \sum_{j=0}^{i-1}E_{2j+1}^+ - \sum_{j=i+1}^{n}E_{2j}^-\,,\quad\mathrm{if}\ 0\leq i\leq n\,,$$
$$E_{2i,2i} = \sum_{j=0}^{i-1}E_{2j+1}^+ + \sum_{j=i}^{n}E_{2j}^- - I\,,\quad\mathrm{if}\ 1\leq i\leq n\,.$$
Let us now compute
\begin{align*}
(p_+\otimes\mathrm{id})\circ \Delta (E_{ij})&=(p_+\otimes\mathrm{id})\Big(\sum_{k=1}^{2n+1} E_{ik}\otimes \left(d\cdot E_{kj}\right)\Big) \\ &= p_+(E_{ii})\otimes (d\cdot E_{ij}) + \sum_{k=i+1}^{2n+1} E_{ik}\otimes \left(d\cdot E_{kj}\right)\,.
\end{align*}
On the one hand, if $i\neq j$, then, for any $i<k$, we have:
$$\epsilon\circ m (E_{ik}\otimes \left(d\cdot E_{kj}\right)) = \epsilon(\pm E_{ij}) = 0\,,\quad \epsilon\circ m(p_+(E_{ii})\otimes (d\cdot E_{ij})) = \epsilon(\pm E_{ij})=0\,,$$
so that $\epsilon\circ m(p_+\otimes\mathrm{id})\circ \Delta (E_{ij}) =0$ if $i\neq j$.
On the other hand, if $i=j$, then, for any $i<k$, we have:
$$\epsilon\circ m (E_{ik}\otimes \left(d\cdot E_{ki}\right)) = \epsilon(E_{ik}\cdot d\cdot E_{ki}) = \mathrm{Tr}(d\cdot E_{ik}\cdot d\cdot E_{ki}) = (-1)^{(i+1)+(k+1)}\,.$$
Furthermore, we have:
$$\epsilon\circ m(p_+(E_{ii})\otimes (d\cdot E_{ii})) = \mathrm{Tr}(d\cdot p_+(E_{ii})\cdot d\cdot E_{ii})=
\begin{cases}
+1&\textrm{if } i \textrm{ is odd}\,,\\
0&\textrm{if } i \textrm{ is even}\,.
\end{cases}
$$
But, for any $1\leq i\leq 2n+1$, we have:
$$\sum_{k=i+1}^{2n+1}(-1)^{(i+1)+(k+1)} =
\begin{cases}
0&\textrm{if } i \textrm{ is odd}\,,\\
-1&\textrm{if } i \textrm{ is even}\,.
\end{cases}$$
Altogether, we find that
$$\epsilon\circ m(p_+\otimes\mathrm{id})\circ\Delta(E_{ii}) = (-1)^{i+1}=
\epsilon(E_{ii})\,.
$$
This concludes our demonstration of the lollipop equation, and thence the proof of the theorem.
\end{proof}

\begin{Remark}
Let $N$ be an odd positive integer and write $K_N$ for the Kriz algebra constructed above.
As $\mathrm{Vec}$ is symmetric, we can consider the lexicographic product of the non-commutative Delannic algebras $K_L$ and $K_N$ for any two odd positive integers $L$ and $N$.
It is not difficult to check that 
$$K_L\otimes K_N \cong K_{LN}$$
as non-commutative Kriz algebras.
\end{Remark}

\begin{Corollary}
Let $n\geq 1$ be a positive integer.
There is a (non-pivotal) $\mathbbm{k}$-linear monoidal functor
$$F_n:\Perm^{\Pi}(H,\mu_4)\rightarrow\mathrm{Vec}$$
sending the universal Kriz algebra of type $4$ to $(M_N,\epsilon)$.
Moreover, the fiber functors $F_n$ associated to distinct $n$'s are distinct.
\end{Corollary}

\begin{Remark}
The monoidal functors $F_n$ all have non-trivial kernels.
In future work, we will analyze these in detail. More generally, we will study the two-sided ideals in $\Perm^{\Pi}(H,\mu_4)$.
\end{Remark}

\begin{Remark}
Suppose that $\mathbbm{k}$ has characteristic distinct from $2$.
    The monoidal functor $\Perm^{\Pi}(H,\mu_4)\rightarrow\mathrm{Vec}$ is not pivotal because the Frobenius algebra $(M_N,\epsilon)$ is not symmetric, i.e.\ it does not satisfy $\epsilon(A\cdot B)=\epsilon(B\cdot A)$ for all $A,B\in M_N$.
    Nevertheless, this fiber functor does factor through a pivotal functor to a pivotal fusion category.
    More precisely, let us write $\mathrm{SVec}$ for the symmetric fusion category of super vector spaces.
    The symmetric structure on $\mathrm{SVec}$ induces a pivotal structure for which the odd line, $\mathbbm{k}^{0|1}$, has dimension $-1\in\mathbbm{k}$.
    We claim that there is a pivotal monoidal functor $\Perm^{\Pi}(H,\mu_4)\rightarrow\mathrm{SVec}$.
    More precisely, consider the object of length $N=2n+1$
    $$V_n = \mathbbm{k}^{1|0}\oplus \mathbbm{k}^{0|1}\oplus\ldots\oplus \mathbbm{k}^{0|1}\oplus \mathbbm{k}^{1|0}\in\mathrm{SVec}\,,$$
    given by an alternating sum of the even line $\mathbbm{k}^{1|0}$ and the odd line $\mathbbm{k}^{0|1}$.
    The corresponding special Frobenius algebra $\underline{\mathrm{End}}(V_n) = V_n\otimes V_n^*\in\mathrm{SVec}$ is symmetric.
    Applying the (non-pivotal) forgetful functor $\mathrm{SVec} \rightarrow \mathrm{Vec}$ sends $\underline{\mathrm{End}}(V_n)$ to $(M_{N}, \epsilon)$.
    Moreover, the Kriz algebra structure on $(M_{N}, \epsilon)$ is easily seen to lift to $\underline{\mathrm{End}}(V_n)$.
    The associated monoidal functor $\Perm^{\Pi}(H,\mu_4)\rightarrow\mathrm{SVec}$ is pivotal because the Frobenius structure on $\underline{\mathrm{End}}(V_n)$ is symmetric.
\end{Remark}

\begin{Remark}
    Using the ideas from the previous section, it is not too difficult to see that, over an algebraically closed field of characteristic zero, any Kriz algebra of type $4$ in $\mathrm{Vec}$ must have underlying algebra $M_{2n+1}$ and trace (conjugate to) the above $\epsilon$.
    However, classifying Kriz algebra structures on $M_{2n+1}$ seems to be a difficult problem even for $M_3$.
    Since we have no general results in this direction, we simply give one other example:
    Over an arbitrary field $\mathbbm{k}$, we obtain a Kriz algebra of type 4 by equipping $A = (M_3,\epsilon)$ with $p_\pm$ the projections onto 
    \[A^+ = \left\{\begin{pmatrix}
        a & x & y \\
        0 & b & z \\
        0 & z & b \\
    \end{pmatrix}, a,b,x,y,z \in \mathbbm{k} \right\}; \quad A^- = \left\{\begin{pmatrix}
        b & 0 & 0 \\
        x & b & 0 \\
        y & z & a \\
    \end{pmatrix}, a,b,x,y,z \in \mathbbm{k} \right\}\,.\]
\end{Remark}

\bibliographystyle{alpha}
\bibliography{bibliography.bib}

\end{document}